\documentclass{article}
\usepackage{PRIMEarxiv}

\usepackage[T1]{fontenc}
\usepackage[utf8]{inputenc}
\usepackage{amsmath,amssymb,amsfonts,amsthm,mathtools}
\usepackage{bm}
\usepackage[svgnames]{xcolor}

\newcommand{\R}{\mathbb{R}}

\theoremstyle{definition}

\newcounter{remark}[section]
\renewcommand{\theremark}{\thesection.\arabic{remark}}

\newenvironment{remark}{
	\refstepcounter{remark}
	\noindent\hspace{0.5cm}%
	\begin{minipage}{\dimexpr\textwidth-0.5cm}
		\vskip+8pt
		\textbf{Remark~\theremark.}}{
	\end{minipage}
}

\newcommand{\bitem}{\begin{itemize}}
	\newcommand{\eitem}{\end{itemize}}

\newcommand{\be}{\begin{eqnarray}}
	\newcommand{\ee}{\end{eqnarray}}
\newcommand{\bes}{\begin{eqnarray*}}
	\newcommand{\ees}{\end{eqnarray*}}
\newcommand{\beqn}{\begin{equation}}
	\newcommand{\eeqn}{\end{equation}}
\newcommand{\beqns}{\begin{equation*}}
	\newcommand{\eeqns}{\end{equation*}}

\definecolor{background}{cmyk}{1,1,0,0}

\usepackage{physics}

\usepackage{graphicx}
\usepackage{subcaption}
\usepackage[section]{placeins}
\usepackage{needspace}
\usepackage{booktabs}
\usepackage{enumitem}
\usepackage{algorithm}
\usepackage{algpseudocode}
\usepackage[normalem]{ulem}
\usepackage{microtype}
\usepackage[compress]{cite}
\usepackage{url}
\usepackage{hyperref}
\BeforeBeginEnvironment{abstract}{\Needspace{6\baselineskip}}
\newcommand{\manuscripttitle}{A Mass-Conserving Random Feature Method with Augmented Moving Interfaces for Hyperbolic Conservation Laws}
\hypersetup{
	colorlinks=true,
	linkcolor=blue,
	citecolor=blue,
	urlcolor=blue,
	pdftitle={\manuscripttitle},
	pdfauthor={Siyuan Lang, Zhiyue Zhang, Bao-Shan Wang, Wai Sun Don}
}

\title{\manuscripttitle}

\author{
	\textbf{Siyuan Lang}\thanks{School of Mathematical Sciences, Ministry of Education Key Laboratory for NSLSCS, Nanjing, China.\newline E-Mail: \texttt{2679040392@qq.com}.} \And
	\textbf{Zhiyue Zhang}\thanks{Corresponding author: School of Mathematical Sciences, Ministry of Education Key Laboratory for NSLSCS, Nanjing, China.\newline E-Mail: \texttt{zhangzhiyue@njnu.edu.cn}.} \And
	\textbf{Bao-Shan Wang}\thanks{School of Mathematical Sciences \& Laboratory of Marine Mathematics, Ocean University of China, Qingdao, China.\newline E-Mail: \texttt{wbs@ouc.edu.cn}.}
	\And
	\textbf{Wai Sun Don}\thanks{Co-corresponding author: Department of Mathematics, Hong Kong Baptist University, Kowloon Tong, Hong Kong.\newline E-Mail: \texttt{donwaisun@outlook.com}.}
}

\date{\today}

\begin{document}
	\maketitle
	\vspace{-1.5\baselineskip}
	
	%========================================================================================
	\begin{abstract}
		Hyperbolic conservation laws often admit piecewise-smooth entropy solutions whose smooth branches lend themselves to local approximation.
		A fundamental difficulty lies in the fact that the discontinuities separating these branches can develop in finite time even from smooth initial data, with their formation times and subsequent trajectories generally unknown \emph{a priori}.
		In this work, we develop an augmented moving-interface random feature method (AMI-RFM) that exploits this piecewise-smooth structure in the construction of the trial space.
		The central idea is to introduce a generalized moving interface with a smooth solution branch on each side. A jump occurs precisely where the two one-sided traces differ.
		Such an interface can precede shock formation in time and extend beyond the tips of an open shock front in space.
		We treat the interface geometry as an augmented unknown and approximate it jointly with the piecewise-smooth solution using random features.
		For scalar conservation laws, we define a consistent velocity law that continuously extends the Rankine--Hugoniot speed to the characteristic speed as the jump vanishes.
		This allows shocks to develop within an existing partition without prespecifying their formation times or locations.
		When a collision eliminates a subdomain, we further introduce the collision time as an augmented unknown to determine when the partition must be updated.
		Whenever the problem data determine the target mass, we embed discrete global mass conservation directly into the trial space through a common time-dependent correction that preserves every interface jump.
		The resulting coupled nonlinear least-squares problem is solved using a damped Gauss--Newton method.
		Numerical experiments on one-dimensional scalar conservation laws, the compressible Euler equations, and two-dimensional Burgers problems demonstrate the method's accuracy in resolving complex wave structures and tracking moving interfaces.
		Independent high-order quadrature further confirms the high accuracy of the corresponding integral conservation balances.
	\end{abstract}
	
	
	%========================================================================================
	
	%========================================================================================
	\section{Introduction}
	\label{sec:Introduction}
	
	Hyperbolic conservation laws describe the propagation of pressure waves in compressible gases~\cite{leveque2002} and the advance of saturation fronts as water displaces oil in porous media~\cite{BLeqt}.
	A nonlinear wave can steepen into a shock even from smooth initial data~\cite{dafermos2016}. In general, the time and location of shock formation are part of the solution.
	For piecewise-smooth entropy solutions, local approximations can exploit the regularity of each branch, but the regions occupied by the branches evolve with the solution.
	The shock position determines the extent of the solution branch on each side. The one-sided traces in turn determine the shock speed through the Rankine--Hugoniot condition.
	
	Classical mesh-based methods capture or track shocks.
	Conservative finite difference~\cite{laxwendroff1960,SOD1978}, finite volume~\cite{leveque2002}, and discontinuous Galerkin (DG) methods~\cite{cockburn1989} capture shocks using numerical fluxes, often with nonlinear stabilization.
	In finite volume methods, slope-limited MUSCL reconstruction~\cite{vanleer1979} extends the piecewise-constant approximation of the Godunov scheme~\cite{godunov1959}. Approximate Riemann solvers compute the numerical flux from the reconstructed states on either side of each cell interface~\cite{roe1981,harten1983hll,osher1983}.
	Essentially non-oscillatory (ENO) schemes select locally smooth stencils~\cite{harten1987}, while weighted ENO (WENO) schemes blend candidate reconstructions according to their smoothness~\cite{Shu20,liu1994,jiangshu1996}.
	For example, the fifth-order WENO-ZQ scheme combines a quartic polynomial with two linear polynomials~\cite{zhu2016wenozq}.
	Other refinements improve accuracy near critical points~\cite{henrick2005,2008WENOZ}, introduce scale-invariant weights~\cite{LiPeng23}, or extend stencils downwind for even-order accuracy~\cite{gu2026weno}.
	In Runge--Kutta DG methods, WENO limiters suppress oscillations near discontinuities~\cite{qiu2005limiters}, and polynomial rescaling can enforce a scalar maximum principle~\cite{Zhang2010}.
	For linear advection, local error estimates for DG methods hold away from transported jumps~\cite{xu2022localdg}.

	Shock-capturing schemes handle complex wave interactions but can spread discontinuities over several cells.
	Subcell resolution sharpens discontinuities in ENO schemes~\cite{1989ENO} and reduces the smearing of contact waves in central-upwind schemes~\cite{kurganovxin2023}.
	Adaptive meshes concentrate points near steep gradients, with conservative interpolation preserving mass during redistribution~\cite{tang2003adaptive}.
	For the compressible Euler equations, Lagrangian ENO schemes conserve mass, momentum, and total energy on meshes that move with the fluid~\cite{cheng2007lagrangian}.
	Explicit front tracking follows individual discontinuities across the mesh using conservative cut-cell updates~\cite{levequeshyue1995,glimm2003front}.
	Implicit shock tracking with space--time DG aligns element faces with shocks by solving jointly for the mesh and solution~\cite{naudet2024tracking}.
	Managing cut cells, mesh distortion, and changes in topology remains challenging.
	
	Neural networks can represent PDE solutions globally or on separate subdomains.
	Physics-informed neural networks (PINNs)~\cite{raissi2019} minimize PDE and data residuals but can suffer from imbalanced loss gradients~\cite{wang2021understanding} and degraded convergence at high wave speeds~\cite{krishnapriyan2021characterizing}.
	Extended PINNs~\cite{jagtap2020xpin} assign separate networks to space--time subdomains.
	Collocation methods based on extreme learning machines (ELMs)~\cite{huang2006elm,dwivedi2020physics,dong2021local} and the random feature method (RFM)~\cite{chen2022rfm} fix randomly initialized hidden parameters and solve for the output coefficients by least squares.
	For problems with prescribed interfaces, separate subdomain networks~\cite{zhu2023physics}, local RFM expansions~\cite{chi2024random}, and hybrid FEM--RFM discretizations on unfitted meshes~\cite{lang2026hybrid} represent solution or derivative jumps.
	For Stefan problems, the phase boundary is itself unknown. Neural and fixed-feature solvers couple its motion to the temperature field through the heat equations and the Stefan condition~\cite{wang2021deep,ren2025physics,lang2026thermo}.
	
	For hyperbolic conservation laws, neural networks can supply components of mesh-based schemes or approximate the solution directly.
	In the first approach, networks adjust WENO reconstruction coefficients~\cite{stevens2020weno}, substencil weights~\cite{bezgin2022weno3nn}, or smoothness indicators~\cite{kossaczka2021wenods,kossaczka2024wenods}.
	Entropy-stable TeCNO schemes require the reconstruction to satisfy a sign property~\cite{fjordholm2012tecno}. Deep sign-preserving WENO learns to select weights from a set that guarantees this property and third-order accuracy~\cite{charles2025weno}.
	When the physical flux is unknown, a conservative form network can learn the numerical flux directly from data~\cite{chen2024cfn}.

	In the second approach, PINNs have been tested on Euler shocks and contact discontinuities~\cite{mao2020conservativepinns}.
	Globally smooth networks trained on strong-form residuals can struggle to resolve sharp shocks~\cite{fuks2020limitations}, motivating regularization by adaptive artificial viscosity~\cite{coutinho2023viscosity}.
	Conservative PINNs~\cite{jagtap2020cpinn} couple networks across prescribed subdomains through interface fluxes. Control-volume PINNs~\cite{patel2022cvpinn} enforce space--time flux balances through residuals, while weak PINNs~\cite{deryck2024wpinns} use entropy residuals with learned test functions.
	For scalar conservation laws, the least-squares neural network method trains ReLU networks on prescribed space--time blocks. It evaluates the residual using conservative finite volume schemes~\cite{cai2022lsnn} or a discrete space--time divergence operator~\cite{cai2023divergence}.
	These formulations represent the solution globally or on fixed subdomains whose boundaries need not follow moving discontinuities.
	Other neural solvers track moving interfaces explicitly.
	One approach couples local networks through the Rankine--Hugoniot condition and extends the candidate shock trajectory back into the smooth regime~\cite{lorin2024ndnn}.
	Another maps subdomains bounded by characteristic curves to regular reference domains~\cite{chen2025coordinate}.
	
	The physical discontinuities alone need not define a partition for local approximation.
	In one dimension, the trajectory of a shock that forms from smooth data begins only at the breaking time.
	In two dimensions, an open shock front can end inside the domain without dividing it into two subdomains.
	Where a computational interface extends into a smooth region, the two traces of the exact solution coincide.
	The Rankine--Hugoniot condition then reduces to an identity and leaves the interface speed undetermined.
	Even for distinct traces, the scalar Rankine--Hugoniot residual is the product of the trace jump and the speed mismatch, so a small jump can mask a large speed error.
	For an exact piecewise-smooth solution, the Rankine--Hugoniot condition ensures that the flux difference across each interface cancels the contribution of its motion to the global mass balance.
	Enforcing the branch equations and interface conditions at finitely many collocation points does not guarantee this cancellation or the resulting global mass balance.
	When the total mass is known, it fixes the spatial mean of the solution without specifying the interface positions or jump strengths.
	
	In this work, we develop an augmented moving-interface random feature method (AMI-RFM) for hyperbolic conservation laws.
	We solve for the unknown interface geometry and, whenever the problem data determine the target mass, build the discrete global mass balance into the trial space.
	We represent the solution on each side of a generalized interface by a separate smooth branch. A jump occurs precisely where the two one-sided traces differ.
	The interface can therefore precede shock formation in time or extend beyond the tips of an open shock front in space.
	On each time window, we treat the entire space--time trajectory of the generalized interface as an augmented unknown and approximate it jointly with the smooth solution branches using separate random feature expansions.
	First, for scalar conservation laws, our consistent velocity law depends continuously on the two traces.
	It gives the Rankine--Hugoniot speed when they differ and the characteristic speed when they coincide.
	The residual measures the velocity mismatch directly, so the constraint on the interface speed remains effective as the jump vanishes.
	Along an interface initialized in a smooth compression region, the traces can separate without a change in the interface equation or the partition. No shock formation time is prescribed.
	Second, when a collision eliminates a subdomain, we introduce the collision time as an additional unknown and use the gap between the approaching interfaces at that time as a contact residual.
	A damped Gauss--Newton method solves jointly for the solution branches, interface trajectories, and collision time.
	We update the partition at the computed time of contact.
	Third, a common time-dependent correction to all branches sets the discrete spatial mean to its prescribed value while preserving every jump in the scalar solution.
	The resulting mass balance holds under the chosen quadrature for arbitrary field coefficients on any ordered partition.
	For the one-dimensional Euler equations with known boundary fluxes, we extend this construction to the discrete global balances of mass, momentum, and total energy.
	
	Section~\ref{sec:problem} formulates the one-dimensional scalar conservation law.
	Section~\ref{sec:method} presents the moving-interface formulation, the mass-preserving representation, the damped Gauss--Newton solver, and the partition updates.
	Section~\ref{sec:experiments} presents one-dimensional tests for the Burgers, Buckley--Leverett, and nonlocal Lighthill--Whitham--Richards equations, followed by the Sod, Lax, and Shu--Osher tests for the compressible Euler equations.
	It then extends the method to the two-dimensional Burgers equation.
	Section~\ref{sec:conclusion} concludes the paper.
	
	\section{Mathematical formulation}
	\label{sec:problem}
	
	Let $\Omega=(x_a,x_b)\subset\R$ and $T>0$. We consider the one-dimensional
	scalar conservation law
	\begin{equation}
		\partial_t Q(x,t)+\partial_x f(Q(x,t))=0,
		\qquad (x,t)\in\Omega\times(0,T],
		\label{eq:pde}
	\end{equation}
	with initial condition
	\begin{equation}
		Q(x,0)=Q_0(x), \qquad x\in\Omega.
		\label{eq:ic}
	\end{equation}
	The flux $f$ is continuously differentiable on an interval containing
	the range of $Q$ and may be nonconvex. For periodic problems, we extend
	$Q_0$ periodically with period $L=x_b-x_a$ and seek an $L$-periodic
	solution on $\R\times(0,T]$ satisfying
	\begin{equation}
		Q(x+L,t)=Q(x,t) \qquad \text{for almost every } (x,t)\in\R\times(0,T].
		\label{eq:bc}
	\end{equation}
	For nonperiodic problems, boundary data constrain incoming waves through
	the entropy boundary condition~\cite{dafermos2016}.
	In any smooth region, \eqref{eq:pde} reduces to $\partial_t Q+f'(Q)\partial_x Q=0$.
	Along a characteristic curve $x=X(t)$, we have
	\[
	\dot X(t)=f'\bigl(Q(X(t),t)\bigr),\qquad
	\frac{\mathrm{d}}{\mathrm{d}t}Q(X(t),t)=0.
	\]
	Thus, the characteristic issuing from $X(0)=\xi$ follows
	$X(t)=\xi+t f'(Q_0(\xi))$ as long as the solution remains smooth in its
	neighborhood.
	Where $f'(Q_0(\xi))$ decreases with $\xi$, neighboring characteristics
	converge. This compression can produce a shock in finite time even from
	smooth initial data, and in general the formation time $t_b$ and location
	of such a shock are part of the solution.
	
	To allow for discontinuities, we interpret \eqref{eq:pde} in the weak sense.
	Let $\varphi$ be a $C^1$ test function that vanishes near $t=T$; we take
	$\varphi$ to be $L$-periodic in $x$ for periodic problems and to vanish
	near the endpoints of $\Omega$ otherwise. A weak solution satisfies
	\[
	\int_0^T\!\int_\Omega
	\bigl(Q\,\partial_t\varphi+f(Q)\,\partial_x\varphi\bigr)
	\,\mathrm{d}x\,\mathrm{d}t
	+\int_\Omega Q_0(x)\varphi(x,0)\,\mathrm{d}x=0.
	\]
	Weak solutions need not be unique. Among them we seek the entropy
	solution, which satisfies
	\[
	\partial_t\eta(Q)+\partial_x\psi(Q)\le 0,
	\qquad \psi'(q)=\eta'(q)f'(q),
	\]
	in the sense of distributions for every smooth convex entropy $\eta$
	and its associated entropy flux $\psi$~\cite{dafermos2016,leveque2002}.
	
	In this work, we consider piecewise-smooth entropy solutions.
	Let $x=s(t)$ be a $C^1$ curve with a smooth solution branch on each side.
	We denote the one-sided traces of $Q$ along this curve by
	\[
	Q^-(t)=\lim_{x\uparrow s(t)}Q(x,t),\qquad
	Q^+(t)=\lim_{x\downarrow s(t)}Q(x,t).
	\]
	For any quantity $g$ with one-sided traces, write $[g]:=g^- - g^+$.
	Choosing a test function localized around $x=s(t)$ and integrating the
	weak formulation by parts on each side, where \eqref{eq:pde} holds
	classically, yields the Rankine--Hugoniot condition
	\begin{equation}
		\dot s(t)\bigl(Q^-(t)-Q^+(t)\bigr)
		=f(Q^-(t))-f(Q^+(t)).
		\label{eq:rh}
	\end{equation}
	For distinct traces, \eqref{eq:rh} fixes the propagation speed, while
	the entropy inequality determines whether the jump is admissible.
	When the traces coincide, \eqref{eq:rh} reduces to $0=0$ and leaves
	$\dot s(t)$ undetermined. Consequently, tracking a moving interface
	across smooth-to-shock transitions---or along continuous characteristic
	edges of rarefaction fans, where the solution is continuous but its
	derivatives may jump---requires a velocity law that remains well defined
	in the smooth regime.
	
	To obtain the global conservation law, define the total mass and its
	initial value by
	\begin{equation}
		M(t)=\int_{x_a}^{x_b}Q(x,t)\,\mathrm{d}x,\qquad
		M_0=\int_{x_a}^{x_b}Q_0(x)\,\mathrm{d}x.
		\label{eq:mass_definition}
	\end{equation}
	We apply the Leibniz rule on each smooth subdomain and sum the resulting
	identities. By \eqref{eq:rh}, the flux difference across each internal
	curve cancels the contribution from its motion. The total mass therefore
	satisfies, for almost every $t$,
	\begin{equation}
		\frac{\mathrm{d}M}{\mathrm{d}t}=F_a(t)-F_b(t),\qquad
		F_a(t)=f\bigl(Q(x_a^+,t)\bigr),\quad
		F_b(t)=f\bigl(Q(x_b^-,t)\bigr).
		\label{eq:mass_balance}
	\end{equation}
	For periodic solutions, the two boundary fluxes agree almost everywhere
	in time and $M(t)=M_0$.
	
	In the next section, we construct a moving-interface method that couples
	piecewise-smooth approximations to generalized interface trajectories via
	a consistent velocity law extending \eqref{eq:rh} and embeds the global
	mass balance \eqref{eq:mass_balance} directly into the trial space;
	extensions to one-dimensional hyperbolic systems and two-dimensional scalar
	problems are presented in Subsections~\ref{sec:exp_euler} and~\ref{sec:2D extension}.
	
	\section{Methodology}
	\label{sec:method}
	\begin{figure}[h!]
		\centering
		\includegraphics[width=\linewidth,trim=6bp 6bp 6bp 16bp,clip]{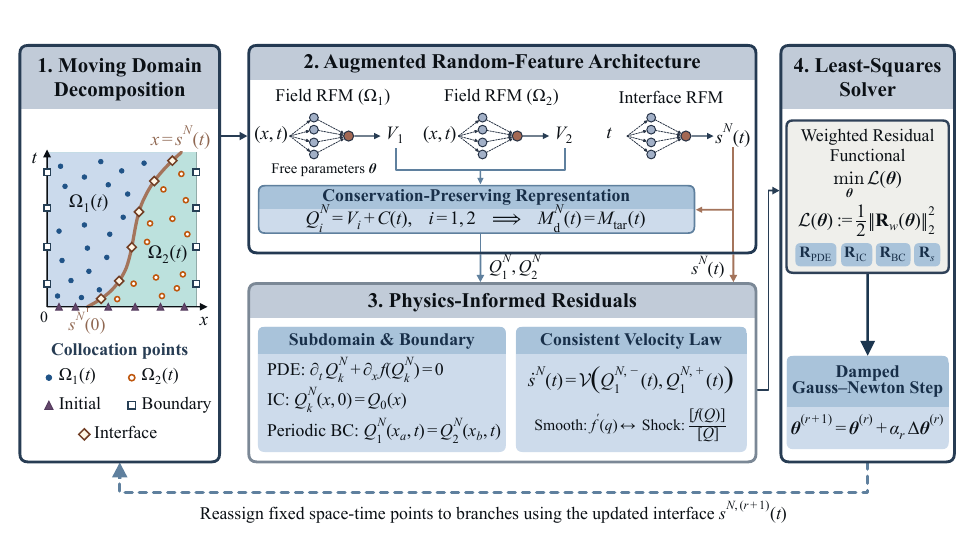}
		\caption{One damped Gauss--Newton iteration of AMI-RFM.}
		\label{fig:method_overview}
	\end{figure}
	
	In Section~\ref{sec:augmented_interface}, we treat the trajectory of a
	generalized interface $x=s(t)$ as an augmented unknown. The interface
	position determines where each smooth solution branch is defined. In
	turn, the one-sided traces of the two branches determine the interface
	speed through a consistent velocity law that applies both before and
	after shock formation.
	
	To approximate this coupled system, we use fixed random features for
	the uncorrected branches and interface trajectories
	(Section~\ref{sec:conservation_representation}). If the data determine the target mass,
	we impose it as a hard constraint in the trial space. A common correction
	enforces this balance under the chosen quadrature for any choice of
	field coefficients on any ordered partition.
	
	The PDE, initial, boundary, and interface residuals then define a
	nonlinear least-squares problem (Section~\ref{sec:optimization}).
	A damped Gauss--Newton step updates the field and interface parameters
	jointly.
	Figure~\ref{fig:method_overview} illustrates the first window with one
	interface, periodic boundary conditions, and a prescribed end time.
	The figure uses $i$ for the subdomain index $k$ and omits the
	superscript $N$ on $\Omega_1^N(t)$ and $\Omega_2^N(t)$.
	
	When a collision eliminates a subdomain, however, the end time of the
	stage is itself unknown. In Section~\ref{sec:topology_updates}, we use
	time-homotopy continuation to identify the approaching pair. We then
	solve jointly for the collision time, solution branches, and interface
	trajectories before updating the partition.
	
	\subsection{Augmented Moving-Interface Formulation}
	\label{sec:augmented_interface}
	
	We first consider a single generalized moving interface $x=s(t)$ with
	$x_a<s(t)<x_b$ for $t\in[0,T]$. At each time $t$, it partitions $\Omega$
	into two evolving subdomains,
	\begin{equation}
		\Omega_1(t)=(x_a,s(t)),
		\qquad
		\Omega_2(t)=(s(t),x_b).
		\label{eq:moving_subdomains}
	\end{equation}
	We define $Q$ piecewise on the two subdomains by
	\begin{equation}
		Q(x,t)=
		\begin{cases}
			Q_1(x,t), & x\in\Omega_1(t),\\[2mm]
			Q_2(x,t), & x\in\Omega_2(t).
		\end{cases}
		\label{eq:piecewise_solution}
	\end{equation}
	The smooth branches $Q_1$ and $Q_2$ supply the one-sided traces $Q^-(t)$
	and $Q^+(t)$ along $x=s(t)$, respectively. Together with the initial and
	boundary conditions of Section~\ref{sec:problem}, we formulate the coupled
	augmented system for $(Q_1,Q_2,s)$,
	\begin{equation}
		\begin{cases}
			\displaystyle
			\partial_t Q_1+\partial_x f(Q_1)=0,
			& x\in\Omega_1(t),\quad t\in(0,T],\\[2mm]
			\displaystyle
			\partial_t Q_2+\partial_x f(Q_2)=0,
			& x\in\Omega_2(t),\quad t\in(0,T],\\[2mm]
			\displaystyle
			\dot{s}(t)
			=
			\mathcal{V}\!\left(
			Q^-(t),Q^+(t)
			\right),
			& t\in(0,T].
		\end{cases}
		\label{eq:augmented_system}
	\end{equation}
	To extend the shock speed in \eqref{eq:rh} continuously to coincident
	traces, we define the consistent velocity law along the generalized
	interface by
	\begin{equation}
		\mathcal{V}(q_1,q_2)
		:=
		\int_0^1
		f'\bigl((1-\xi)q_1+\xi q_2\bigr)\,\mathrm{d}\xi.
		\label{eq:unified_interface_speed}
	\end{equation}
	By the fundamental theorem of calculus,
	\begin{equation}
		\mathcal{V}(q_1,q_2)
		=
		\begin{cases}
			f'(q_1), & q_1=q_2,\\[2mm]
			\displaystyle\frac{f(q_1)-f(q_2)}{q_1-q_2}, & q_1\ne q_2.
		\end{cases}
		\label{eq:secant_interface_speed}
	\end{equation}
	For the linear flux $f(Q)=cQ$, the consistent velocity law reduces to
	$\dot{s}=c$ for arbitrary one-sided traces. The interface therefore
	follows a characteristic regardless of whether it carries a discontinuity.
	In this case, the interface trajectory can be determined independently
	of the solution branches.
	For Burgers' equation with $f(Q)=Q^2/2$,
	\eqref{eq:unified_interface_speed} gives
	$\mathcal{V}(q_1,q_2)=(q_1+q_2)/2$, which is exactly the
	Rankine--Hugoniot speed for $q_1\ne q_2$. When $q_1\approx q_2$,
	we have $\mathcal{V}(q_1,q_2)\approx f'(q_1)\approx f'(q_2)$.
	Here, we write $\approx$ because the traces of the two separately
	approximated branches may differ slightly even where the exact solution
	is smooth.
	
	For smooth initial data, we treat the initial position $s_0$ of the
	generalized interface as an unknown. The initial guess
	$s_0^{(0)}$ lies in a compression interval where $\partial_x f'(Q_0(x))<0$
	(Section~\ref{sec:problem}). We optimize $s_0$ jointly with the
	field and interface coefficients, constraining $s_0$ to the closure
	of this interval (Section~\ref{sec:conservation_representation}).
	
	The interface follows the characteristic issuing from $s_0$ while the
	solution is smooth across it and moves at the Rankine--Hugoniot speed
	when the traces differ. Here, we impose no trace continuity constraint
	along this interface, so the same formulation allows a jump to develop
	without prescribing the breaking time $t_b$ or the shock formation location.
	We refer to this entire space--time curve $x=s(t)$ as a
	\emph{generalized moving interface}. Its initial characteristic segment
	and any subsequent shock segment obey the same velocity law, given
	equivalently by \eqref{eq:unified_interface_speed} and
	\eqref{eq:secant_interface_speed}.
	
	The initial distribution of characteristic speeds determines how rapidly
	neighboring characteristics converge.
	Characteristics issuing from different points in the compression
	interval may reach the same shock at different times. An interface
	that meets an existing shock need not have passed through its point of
	formation. Appendix~\ref{app:initial_interface} reports numerical results
	for several initial guesses $s_0^{(0)}$.
	
	We denote the numerical approximations to $(Q_1,Q_2,s)$ by
	\begin{equation}
		\bigl(Q_1^N(x,t),Q_2^N(x,t),s^N(t)\bigr), \qquad s^N(0)=s_0.
		\label{eq:augmented_representation}
	\end{equation}
	
	The same augmented moving-interface formulation extends directly to
	multiple generalized interfaces $s_1(t),\ldots,s_m(t)$. On each open time
	interval with a fixed topology, the interfaces remain strictly ordered,
	\begin{equation}
		x_a < s_1(t) < \cdots < s_m(t) < x_b,
		\label{eq:multiple_interface_ordering}
	\end{equation}
	and partition $\Omega$ into $m+1$ time-dependent subdomains, each
	associated with a smooth solution branch $Q_k$, $k=1,\ldots,m+1$. The
	coupled unknowns are therefore
	\begin{equation}
		\bigl(Q_1,\ldots,Q_{m+1},s_1,\ldots,s_m\bigr).
		\label{eq:multiple_augmented_unknown}
	\end{equation}
	Let $Q_\ell^-(t)$ and $Q_\ell^+(t)$ denote the left and right traces of
	$Q_\ell$ and $Q_{\ell+1}$ along $s_\ell(t)$, respectively. These two
	traces determine the speed of each interface through the same consistent
	velocity law
	$\dot{s}_\ell(t)=\mathcal{V}(Q_\ell^-(t),Q_\ell^+(t))$,
	$\ell=1,\ldots,m$.
	
\begin{figure}[!t]
		\centering
		\includegraphics[width=\linewidth]{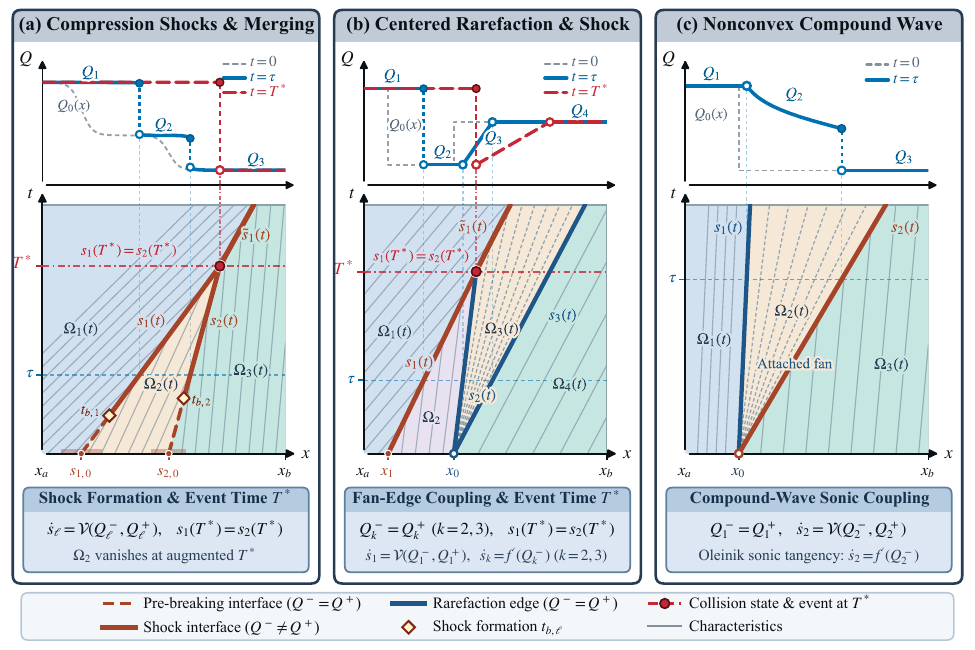}
		\caption{Generalized moving interfaces in three wave configurations.}
		\label{fig:wave_structures}
	\end{figure}

	Figure~\ref{fig:wave_structures} illustrates how the wave structure
	determines the conditions imposed on the one-sided traces at each
	interface. In each panel, $\tau$ denotes an intermediate time.
	In panel~(a), the two pale red bands along the $x$-axis
	highlight regions of strong initial compression. The two generalized
	interfaces start at $s_{\ell,0}=s_\ell(0)$, $\ell=1,2$, one in each
	region. Under \eqref{eq:unified_interface_speed}, the speed of each
	interface changes continuously from the characteristic speed to the
	Rankine--Hugoniot speed as $t$ passes through the breaking time $t_{b,\ell}$.
	All three subdomains persist through both breaking times. We update
	the partition only when the two shocks merge at the collision time
	$T^*$ (Section~\ref{sec:topology_updates}).
	
	In Figure~\ref{fig:wave_structures}(b), the initial discontinuity at
	$x_1$ generates the shock $s_1$, whereas the jump at $x_0>x_1$
	resolves into a centered rarefaction fan bounded by $s_2$ and $s_3$.
	Because $s_2(0)=s_3(0)=x_0$, the fan has zero initial width and the
	initial data do not directly constrain the interior branch $Q_3$. We
	therefore couple $Q_3$ to $Q_2$ and $Q_4$ by imposing trace continuity
	along both fan edges, which precludes non-entropic expansion shocks;
	prior to the shock--fan interaction, \eqref{eq:unified_interface_speed}
	then reduces to the characteristic edge speeds, yielding
	\[
	Q_\ell^-(t)=Q_\ell^+(t), \qquad
	\dot{s}_\ell(t)=f'\bigl(Q_\ell^-(t)\bigr), \qquad \ell=2,3.
	\]
	The interface index $\ell$ is denoted by $k$ in panel~(b).
	In panels~(a) and~(b) of Figure~\ref{fig:wave_structures}, the interfaces
	meet at time $T^*$, when $s_1(T^*)=s_2(T^*)$ and the intervening
	subdomain $\Omega_2(t)$
	vanishes. The outgoing shock is denoted by $\widetilde s_1(t)$. Sections~\ref{sec:optimization} and~\ref{sec:topology_updates} detail how $T^*$ is determined jointly with the solution and how the domain decomposition is updated.
	
	For a nonconvex flux, a single initial discontinuity can resolve into a
	compound wave consisting of a shock attached to a rarefaction
	fan~\cite{dafermos2016}. In Figure~\ref{fig:wave_structures}(c), the fan
	occupies $\Omega_2(t)$: we impose trace continuity $Q_1^-(t)=Q_1^+(t)$
	at its free left edge $s_1$, whereas its right edge $s_2$ is a shock.
	By the Oleinik entropy criterion, the attached shock is sonic with
	respect to the rarefaction side, so its speed satisfies the sonic
	tangency condition
	\[
	\dot{s}_2(t)=\mathcal{V}\bigl(Q_2^-(t),Q_2^+(t)\bigr)
	=f'\bigl(Q_2^-(t)\bigr),
	\]
	where $Q_2^-(t)$ denotes the one-sided trace on the rarefaction side of
	$s_2$. If the rarefaction fan lies to the right of the shock, the sonic
	tangency condition applies to the right one-sided trace along the shock
	interface instead.
	
	\subsection{Conservation-Preserving Representation}
	\label{sec:conservation_representation}
	
	We incorporate the global mass balance \eqref{eq:mass_balance} directly
	into the trial space whenever the target mass is known \emph{a priori},
	that is, independent of the unknown solution $Q$. Given the initial mass
	$M_0$ and prescribed boundary fluxes $F_a(t)$ and $F_b(t)$,
	\eqref{eq:mass_balance} determines the target mass
	\begin{equation}
		M_{\mathrm{tar}}(t)=M_0+
		\int_0^t \bigl[F_a(\tau)-F_b(\tau)\bigr]\,\mathrm{d}\tau.
		\label{eq:target_mass}
	\end{equation}
	In particular, for periodic boundary conditions, $F_a(t)=F_b(t)$ and
	$M_{\mathrm{tar}}(t)=M_0$ for all $t\in[0,T]$.
	
	To construct the numerical approximation \eqref{eq:augmented_representation},
	we parameterize the moving interface $s^N$ and the uncorrected solution
	branches $V_1,V_2$ via RFM~\cite{chen2022rfm}. The field and interface
	networks in Figure~\ref{fig:method_overview} use the sinusoidal features
	\begin{equation}
		\phi_{k,j}(x,t)=\sin\bigl(\bm{w}_{k,j}\cdot(x,t)+b_{k,j}\bigr),
		\qquad
		\psi_j(t)=\sin(w_j t+b_j).
		\label{eq:sinusoidal_features}
	\end{equation}
	As in ELMs~\cite{huang2006elm}, we randomly initialize the hidden-layer
	weights $\bm{w}_{k,j},w_j$ and biases $b_{k,j},b_j$ and hold them fixed.
	A stage with fixed topology may span several time windows. On a window
	starting at $t_0$, we use $N_k$ field features on subdomain $k$ and
	$N_s$ temporal features $\psi_{\ell,j}$ of the form in~\eqref{eq:sinusoidal_features}
	on interface $\ell$. For $m$ interfaces, we write
	\[
	\begin{aligned}
		V_k(x,t)&=\sum_{j=1}^{N_k}c_{k,j}\phi_{k,j}(x,t),
		\qquad k=1,\ldots,m+1,\\
		s_\ell^N(t)&=s_\ell^N(t_0)+\sum_{j=1}^{N_s}a_{\ell,j}
			\bigl(\psi_{\ell,j}(t)-\psi_{\ell,j}(t_0)\bigr),
			\qquad \ell=1,\ldots,m.
	\end{aligned}
	\]
	The basis differences vanish at $t_0$. On the first window, $s_\ell^N(0)=s_{\ell,0}$.
		Each subsequent window inherits the terminal positions of the surviving
		interfaces. A new interface starts at the computed contact position.
		For a single interface we omit $\ell$ and write $s^N(0)=s_0$.
	For an interface issuing from an initial discontinuity, the jump location
	specifies $s_0$. For smooth initial data, we optimize $s_0$ jointly
	with the output coefficients $c_{k,j}$ and $a_j$ subject to the
	interval constraint in Section~\ref{sec:augmented_interface}.
	For comparison, Appendix~\ref{app:initial_interface} also reports results
	with $s_0$ held fixed at its initial guess.
	
	For a centered rarefaction fan
	issuing from a discontinuity at $(x_0,t_0)$, the fan subdomain has zero
	width at $t=t_0$ and $\partial_x Q$ scales as $\mathcal{O}((t-t_0)^{-1})$
	as $t\downarrow t_0$. On this subdomain, we therefore replace $x$ by the
	similarity coordinate $\xi=(x-x_0)/(t-t_0)$ in the feature input and
	augment the sinusoidal basis with the linear function
	$\phi_{\mathrm{lin}}(\xi)=\xi$, retaining explicit time dependence in
	$(\xi,t)$ when subsequent wave interactions and topology updates break
	self-similarity.
	
	To enforce the global mass balance \eqref{eq:target_mass} directly in
	the trial space while preserving the trace jump across $s^N(t)$, we add
	a spatially uniform, time-dependent correction $C(t)$ to both $V_1$ and
	$V_2$, defining the conservation-preserving solution branches on each
	subdomain by
	\begin{equation}
		Q_k^N(x,t)=V_k(x,t)+C(t),\qquad k=1,2.
		\label{eq:corrected_piecewise_solution}
	\end{equation}
	Because this uniform correction shifts the total mass by
	$(x_b-x_a)C(t)$, requiring the total mass to equal $M_{\mathrm{tar}}(t)$
	uniquely determines
	\begin{equation}
		C(t)=\frac{1}{x_b-x_a}
		\left[
		M_{\mathrm{tar}}(t)
		-\int_{x_a}^{s^N(t)} V_1(x,t)\,\mathrm{d}x
		-\int_{s^N(t)}^{x_b} V_2(x,t)\,\mathrm{d}x
		\right].
		\label{eq:common_mass_correction}
	\end{equation}
	Substituting \eqref{eq:common_mass_correction} into
	\eqref{eq:corrected_piecewise_solution} yields
	\begin{equation}
		\int_{x_a}^{s^N(t)} Q_1^N(x,t)\,\mathrm{d}x
		+\int_{s^N(t)}^{x_b} Q_2^N(x,t)\,\mathrm{d}x
		=M_{\mathrm{tar}}(t),
		\label{eq:exact_mass_conservation}
	\end{equation}
	which holds identically for any choice of the field coefficients $c_{k,j}$ and any
	interior interface position $s^N(t)\in(x_a,x_b)$. Because $C(t)$ is
	independent of $x$, it preserves the jump across $s^N(t)$. In particular,
	equal traces remain equal. Since
	$C(t)$ depends on time, all field coefficients, and $s^N(t)$, the
	corrected traces enter the consistent velocity law
	\eqref{eq:unified_interface_speed}, while the time derivative $\dot{C}(t)$
	enters $\partial_t Q_k^N$ in the PDE residual on every subdomain.
	
	Let $\Omega_k^N(t)$, $k=1,\ldots,m+1$, denote the numerical subdomains
	determined by the $m$ ordered interfaces $s_\ell^N(t)$. Since
	$\sum_{k=1}^{m+1}|\Omega_k^N(t)|=x_b-x_a$, the common mass correction
	generalizes directly to
	\begin{equation}
		C(t)=\frac{1}{x_b-x_a}
		\left[
		M_{\mathrm{tar}}(t)
		-\sum_{k=1}^{m+1}\int_{\Omega_k^N(t)} V_k(x,t)\,\mathrm{d}x
		\right],
		\qquad
		Q_k^N(x,t)=V_k(x,t)+C(t),\quad k=1,\ldots,m+1.
		\label{eq:multi_mass_correction}
	\end{equation}
	The piecewise numerical solution is $Q^N(x,t)=Q_k^N(x,t)$ for $x\in\Omega_k^N(t)$.
	Summing the subdomain integrals immediately yields the exact algebraic
	conservation identity
	\[
	M^N(t):=\sum_{k=1}^{m+1}\int_{\Omega_k^N(t)} Q_k^N(x,t)\,\mathrm{d}x
	=\sum_{k=1}^{m+1}\int_{\Omega_k^N(t)} \bigl[V_k(x,t)+C(t)\bigr]\,\mathrm{d}x
	=M_{\mathrm{tar}}(t).
	\]
	
	For the discrete correction, we approximate the subdomain integrals in
	\eqref{eq:multi_mass_correction} by Gauss--Legendre quadrature on each
	moving subdomain. Let $n_q$ be the number of nodes per subdomain.
	For a function $v$ on $\Omega_k^N(t)$, define the quadrature operator
	\[
	\mathcal{Q}_k^t[v]:=\sum_{q=1}^{n_q}\omega_{k,q}(t)\,v\bigl(x_{k,q}(t)\bigr),
	\]
	where the mapped quadrature nodes $x_{k,q}(t)\in\Omega_k^N(t)$ and
	weights $\omega_{k,q}(t)$ integrate constants exactly, so that
	$\mathcal{Q}_k^t[1]=\sum_{q=1}^{n_q}\omega_{k,q}(t)=|\Omega_k^N(t)|$.
	Replacing the integrals in \eqref{eq:multi_mass_correction} by
	$\mathcal{Q}_k^t$ yields the discrete mass correction
	\begin{equation}
		C_{\mathrm{d}}(t)=\frac{1}{x_b-x_a}
		\left[
		M_{\mathrm{tar}}(t)
		-\sum_{k=1}^{m+1}\mathcal{Q}_k^t\bigl[V_k(\cdot,t)\bigr]
		\right],
		\qquad
		Q_k^N(x,t)=V_k(x,t)+C_{\mathrm{d}}(t),
		\label{eq:discrete_mass_correction}
	\end{equation}
	where we still write $C(t)$ in place of $C_{\mathrm{d}}(t)$ when no
	ambiguity arises. Applying the same quadrature rule to the corrected
	branches gives the discrete total mass
	\[
	M_{\mathrm{d}}^N(t)
	:=\sum_{k=1}^{m+1}\mathcal{Q}_k^t\bigl[Q_k^N(\cdot,t)\bigr]
	=\sum_{k=1}^{m+1}\mathcal{Q}_k^t\bigl[V_k(\cdot,t)\bigr]
	+C_{\mathrm{d}}(t)\sum_{k=1}^{m+1}|\Omega_k^N(t)|
	=M_{\mathrm{tar}}(t).
	\]
	In exact arithmetic, this identity holds for any RFM coefficients and
	any ordered partition. The trial space thus enforces discrete mass
	conservation without a penalty term in the least-squares objective.
	For the solution corrected by~\eqref{eq:discrete_mass_correction}, let
		$M_{\mathrm{c}}^N(t):=\int_\Omega Q^N(x,t)\,\mathrm{d}x$ denote its continuous mass.
		Since the quadrature integrates the common shift exactly, we have
	\begin{equation}
		\left|M_{\mathrm{c}}^N(t)-M_{\mathrm{tar}}(t)\right|
		=\left|\sum_{k=1}^{m+1}\left(
		\int_{\Omega_k^N(t)} V_k(x,t)\,\mathrm{d}x
		-\mathcal{Q}_k^t[V_k(\cdot,t)]\right)\right|.
		\label{eq:continuous_mass_quadrature}
	\end{equation}
	For example, the phase of a feature $\sin(w_x x+w_t t+b)$ varies by
	$|w_x|\,|\Omega_k^N(t)|$ across subdomain $k$. The quadrature must
	resolve this variation locally. Since the signed errors can cancel,
	the number of subdomains alone does not determine the continuous mass error.
	
	\subsection{Nonlinear Least-Squares Formulation and Damped Gauss--Newton Solver}
	\label{sec:optimization}
	
	We formulate a nonlinear least-squares problem to determine the RFM
	coefficients of the solution branches $Q_k^N$ and moving interfaces $s_\ell^N$.
	
	Consider a time window $I=(t_0,t_1]$ with $m$ ordered
	generalized interfaces $s_1^N(t),\ldots,s_m^N(t)$ and $m+1$ smooth solution
	branches $Q_1^N,\ldots,Q_{m+1}^N$. For $t\in I$ and $x\in\Omega_k^N(t)$, the
	PDE residual on subdomain $k$ is defined by
	\begin{equation}
		\mathcal{R}_{\mathrm{PDE}}^k(x,t)
		:=
		\partial_t Q_k^N(x,t)
		+
		\partial_x f(Q_k^N(x,t)),
		\qquad k=1,\ldots,m+1.
		\label{eq:rpde}
	\end{equation}
	On the first window ($t_0=0$), the prescribed data $Q_0$ give the initial
	residual
	\begin{equation}
		\mathcal{R}_{\mathrm{IC}}^k(x)
		:=
		Q_k^N(x,0)-Q_0(x),
		\qquad
		x\in\Omega_k^N(0).
		\label{eq:ric}
	\end{equation}
	The initial data for subsequent windows are specified in
	Section~\ref{sec:topology_updates}.
	
	Let $\mathcal{R}_{\mathrm{BC}}(t)$ collect the residuals of the
	prescribed boundary conditions. For periodic boundary conditions with
	$x_a<s_1^N(t)<\cdots<s_m^N(t)<x_b$, this takes the form
	\begin{equation}
		\mathcal{R}_{\mathrm{BC}}(t)
		:=
		Q_1^N(x_a,t)-Q_{m+1}^N(x_b,t),
		\label{eq:rbc}
	\end{equation}
	matching the two branches that meet across the periodic boundary (see
	Remark~\ref{rem:periodic_circle}).
	
	Along each generalized interface $x=s_\ell^N(t)$, $\ell=1,\ldots,m$, let
	\begin{equation}
		Q_\ell^{N,-}(t):=Q_\ell^N\bigl(s_\ell^N(t),t\bigr),
		\qquad
		Q_\ell^{N,+}(t):=Q_{\ell+1}^N\bigl(s_\ell^N(t),t\bigr),
		\label{eq:interface_traces}
	\end{equation}
	denote the left and right traces of $Q^N$, respectively. Using the
	consistent velocity law \eqref{eq:unified_interface_speed}, we define
	the interface propagation residual by
	\begin{equation}
		\mathcal{R}_{s}^\ell(t)
		:=
		\dot{s}_\ell^N(t)
		-
		\mathcal{V}\bigl(Q_\ell^{N,-}(t),Q_\ell^{N,+}(t)\bigr),
		\qquad \ell=1,\ldots,m.
		\label{eq:rs}
	\end{equation}
	Let $\mathcal{F}$ index the continuous edges of centered rarefaction fans
		and $\mathcal{S}$ the sonic shocks attached to such fans in compound
		waves (Section~\ref{sec:augmented_interface}). An attached shock belongs
		only to $\mathcal{S}$, so $\mathcal{F}\cap\mathcal{S}=\varnothing$. We
	supplement \eqref{eq:rs} with the trace-continuity residual
	$\mathcal{R}_{\mathrm{c}}^\ell(t):=Q_\ell^{N,-}(t)-Q_\ell^{N,+}(t)$ for
	$\ell\in\mathcal{F}$ and the sonic-tangency residual
	$\mathcal{R}_{\mathrm{tan}}^\ell(t):=\dot{s}_\ell^N(t)-f'\bigl(Q_{\ell,\mathrm{fan}}^N(t)\bigr)$
	for $\ell\in\mathcal{S}$, where $Q_{\ell,\mathrm{fan}}^N(t)$ denotes the
	trace on the rarefaction side of $s_\ell^N(t)$.
	If a collision ends the window at an unknown time $T^*$, we define the
		contact residual for the approaching pair $(i,i+1)$, $1\le i<m$, by
	\begin{equation}
		\mathcal{R}_{\mathrm{event},i}(t)
		:=s_{i+1}^N(t)-s_i^N(t).
		\label{eq:revent}
	\end{equation}
	For the periodic pair $(m,1)$, we use the unwrapped positions and set
		$\mathcal{R}_{\mathrm{event},m}(t):=s_1^N(t)+L-s_m^N(t)$.
	For this pair, the interface index $i+1$ wraps to $1$ in the traces
	and derivatives below. The shift by $L$ affects only the gap.
	
	Let $\bm{\theta}$ collect all free parameters of the RFM
	representations of the solution branches and moving interfaces. With
	positive residual weights, the continuous least-squares objective is
	\begin{equation}
		\begin{aligned}
			J(\bm{\theta};t_1)
			={}&\frac{w_{\mathrm{PDE}}}{2}\sum_{k=1}^{m+1}
			\int_I\!\int_{\Omega_k^N(t)}|\mathcal{R}_{\mathrm{PDE}}^k(x,t)|^2\,\mathrm{d}x\,\mathrm{d}t
			+\frac{w_{\mathrm{IC}}}{2}\sum_{k=1}^{m+1}
			\int_{\Omega_k^N(t_0)}|\mathcal{R}_{\mathrm{IC}}^k(x)|^2\,\mathrm{d}x\\
			&+\frac{w_{\mathrm{BC}}}{2}\int_I\|\mathcal{R}_{\mathrm{BC}}(t)\|^2\,\mathrm{d}t
			+\frac{w_s}{2}\sum_{\ell=1}^{m}\int_I|\mathcal{R}_{s}^{\ell}(t)|^2\,\mathrm{d}t\\
			&+\frac{w_{\mathrm{c}}}{2}\sum_{\ell\in\mathcal{F}}
			\int_I|\mathcal{R}_{\mathrm{c}}^\ell(t)|^2\,\mathrm{d}t
			+\frac{w_{\mathrm{tan}}}{2}\sum_{\ell\in\mathcal{S}}
			\int_I|\mathcal{R}_{\mathrm{tan}}^\ell(t)|^2\,\mathrm{d}t .
		\end{aligned}
		\label{eq:continuous_least_squares}
	\end{equation}
	For a prescribed end time $t_1$, we minimize $J(\bm{\theta};t_1)$ over
	$\bm{\theta}$. On a window ending in a collision, $t_1=T^*$ is treated as
	an augmented unknown, and we minimize
	$J(\bm{\theta};t_1)+\tfrac12 w_{\mathrm{event}}|\mathcal{R}_{\mathrm{event},i}(t_1)|^2$
	jointly over $(\bm{\theta},t_1)$ subject to $t_0<t_1$.
	
	To discretize \eqref{eq:continuous_least_squares} on each window, we
	draw fixed sets of interior space--time collocation points $(x_j,t_j)$ in physical
	coordinates together with temporal collocation points for the boundary
	and interface conditions, as well as initial collocation points on each
	nonempty subdomain $\Omega_k^N(t_0)$. The unknown vector is
	$\bm{z}=\bm{\theta}$ when $t_1$ is prescribed and
	$\bm{z}=(\bm{\theta},t_1)$ when $t_1$ is treated as an unknown.
	At iterate $r$, let $t_1^{(r)}$ denote the current end time, which is
	constant when prescribed. The current interfaces $s_\ell^{N,(r)}(t)$
	partition $\Omega$ into subdomains $\Omega_k^{N,(r)}(t)$, and the active
	interior points assigned to branch $k$ are indexed by
	\begin{equation}
		\mathcal{I}_k^{(r)}
		=\{j:t_0<t_j<t_1^{(r)},\ x_j\in\Omega_k^{N,(r)}(t_j)\},
		\qquad k=1,\ldots,m+1.
		\label{eq:pde_collocation}
	\end{equation}
	Boundary and interface residuals are similarly evaluated at temporal
	collocation points $t\in(t_0,t_1^{(r)})$, with
	interface traces evaluated at the current interface positions
	$s_\ell^{N,(r)}(t)$.
	
	For $j\in\mathcal{I}_k^{(r)}$, the corresponding entry of
	$\mathbf{R}_{\mathrm{PDE}}^k$ is $\sqrt{\omega_j^{\mathrm{PDE}}}\,\mathcal{R}_{\mathrm{PDE}}^k(x_j,t_j)$.
	Under uniform sampling on a fixed physical background, each weight
	$\omega_j^{\mathrm{PDE}}=(\sum_{k=1}^{m+1}|\mathcal{I}_k^{(r)}|)^{-1}$
	is the reciprocal of the total number of active interior points.
	We similarly scale the other sampled residuals by the square roots of
	their sampling weights.
	
	Applying the block weights $w_{\mathrm{PDE}},w_{\mathrm{IC}},\ldots$ gives the stacked residual vector
	\begin{equation}
		\mathbf{R}_w(\bm{z})=
		\begin{bmatrix}
			\bigl(\sqrt{w_{\mathrm{PDE}}}\,\mathbf{R}_{\mathrm{PDE}}^k\bigr)_{k=1}^{m+1}\\[2pt]
			\bigl(\sqrt{w_{\mathrm{IC}}}\,\mathbf{R}_{\mathrm{IC}}^k\bigr)_{k=1}^{m+1}\\[2pt]
			\sqrt{w_{\mathrm{BC}}}\,\mathbf{R}_{\mathrm{BC}}\\[2pt]
			\bigl(\sqrt{w_s}\,\mathbf{R}_s^\ell\bigr)_{\ell=1}^{m}\\[2pt]
			\bigl(\sqrt{w_{\mathrm{c}}}\,\mathbf{R}_{\mathrm{c}}^\ell\bigr)_{\ell\in\mathcal{F}}\\[2pt]
			\bigl(\sqrt{w_{\mathrm{tan}}}\,\mathbf{R}_{\mathrm{tan}}^\ell\bigr)_{\ell\in\mathcal{S}}\\[2pt]
			\sqrt{w_{\mathrm{event}}}\,\mathcal{R}_{\mathrm{event},i}(t_1)
		\end{bmatrix},
		\label{eq:global_residual}
	\end{equation}
	where the last row is included only on a collision-augmented window. The
	resulting discrete nonlinear least-squares problem is
	\begin{equation}
		\min_{\bm{z}}\mathcal{L}(\bm{z}),\qquad
		\mathcal{L}(\bm{z})=\tfrac12\|\mathbf{R}_w(\bm{z})\|_2^2 .
		\label{eq:nls}
	\end{equation}
	
	At each iterate $\bm{z}^{(r)}$, we assemble the analytic Jacobian
	$\mathbf{J}^{(r)}=D_{\bm{z}}\mathbf{R}_w(\bm{z}^{(r)})$ with the active
	sample sets and their subdomain assignments held fixed. The derivatives
	account for the RFM fields, the traces evaluated along the moving
	interfaces, and---when the conservation-preserving representation of
	Section~\ref{sec:conservation_representation} is active---the common
	mass correction $C(t)$ in \eqref{eq:discrete_mass_correction}. With
	trajectories written in physical time as $s_\ell^N(t;\bm{\theta})$, the
	contact row of $\mathbf{J}^{(r)}$ on a collision-augmented window reads
	\begin{equation}
		\sqrt{w_{\mathrm{event}}}
		\left[
		D_{\bm{\theta}}\bigl(s_{i+1}^N-s_i^N\bigr),\quad
		\dot{s}_{i+1}^N-\dot{s}_i^N
		\right]_{t=t_1^{(r)},\,\bm{\theta}=\bm{\theta}^{(r)}} .
		\label{eq:event_residual_derivatives}
	\end{equation}
	The final entry is the weighted relative velocity of the colliding
	pair. If the basis parameterization depends explicitly on $t_1$, the
	Jacobian also includes the corresponding partial derivatives in the
	$t_1$ column.
	
	To improve numerical stability, we use column scaling and truncated
	SVD~\cite{nocedal2006} in the damped Gauss--Newton solver for
	\eqref{eq:nls}. Let $\mathbf{D}^{(r)}$ denote the positive diagonal
	scaling formed from the column norms of $\mathbf{J}^{(r)}$ and set
	$\mathbf A^{(r)}=\mathbf J^{(r)}(\mathbf D^{(r)})^{-1}$.
	For a relative cutoff $\varepsilon_r$, let
	$(\mathbf A^{(r)})_{\varepsilon_r}^{\dagger}$ denote the truncated
	pseudoinverse obtained by inverting only the singular values
	$\sigma_j>\varepsilon_r\sigma_{\max}$ of $\mathbf A^{(r)}$.
	The scaled step, search direction, and update are
	\begin{equation}
		\begin{aligned}
			\Delta\tilde{\bm{z}}^{(r)}
			&=-(\mathbf A^{(r)})_{\varepsilon_r}^{\dagger}\mathbf R_w(\bm z^{(r)}),\\
			\Delta\bm{z}^{(r)}
			&=(\mathbf{D}^{(r)})^{-1}\Delta\tilde{\bm{z}}^{(r)},
			\qquad
			\bm{z}^{(r+1)}=\bm{z}^{(r)}+\alpha_r\Delta\bm{z}^{(r)},
		\end{aligned}
		\label{eq:gn_ls}
	\end{equation}
	where an Armijo line search selects $\alpha_r\in(0,1]$. The objective
	is evaluated on the partition of each trial iterate. We require $t_1>t_0$
	and $s_1^N(t)<\cdots<s_m^N(t)$ for $t_0<t<t_1$.
	As illustrated in Figure~\ref{fig:method_overview}, the damped
	Gauss--Newton step updates the field and interface parameters jointly.

	\subsection{Collision-Time Augmentation and Topology Updates}
	\label{sec:topology_updates}
	
	When multiple moving interfaces interact, the collision times, the
	interacting pairs, and the chronological order of events are generally
	unknown \emph{a priori}. A stage has fixed topology and ends at the
	next collision or at the final time $T$. Each stage consists of one or
	more time windows. For a window starting at $t_0$, we prescribe an
	upper limit $t_0<\bar T\le T$. A collision at $T^*\le\bar T$ ends both
	the window and the stage.
		
		Within a window, time-homotopy continuation keeps the start time $t_0$
		fixed and increases the trial end time through
		$t_0<\tau_1<\cdots<\tau_J=\bar T$. At each continuation step, we fix
		$t_1=\tau_j$ and solve \eqref{eq:nls} for $\bm{z}=\bm{\theta}$ on
		$[t_0,\tau_j]$, initializing the RFM
	coefficients for $j\ge 2$ from the numerical solution on
	$[t_0,\tau_{j-1}]$. Keeping $t_0$ fixed allows both the solution
	branches and the interface trajectories on $[t_0,\tau_j]$ to adjust
	globally before a topology update is performed. To detect an approaching
	interaction, we monitor each adjacent interface gap and its rate of
	change,
	\[
	G_i(t):=s_{i+1}^N(t)-s_i^N(t),
	\qquad
	\dot{G}_i(t):=\dot{s}_{i+1}^N(t)-\dot{s}_i^N(t),
	\qquad i=1,\ldots,m-1,
	\]
	and, for periodic problems, $G_m(t):=s_1^N(t)+L-s_m^N(t)$ and
		$\dot G_m(t)=\dot s_1^N(t)-\dot s_m^N(t)$
		(Remark~\ref{rem:periodic_circle}). An expanding rarefaction fan has
	$\dot{G}_i>0$. Among approaching pairs ($\dot{G}_i<0$), we use the
	current gaps and the predicted trajectories over $[\tau_j,\tau_{j+1}]$
	to identify the earliest contact and initialize its time $T^*$.
	
	\begin{remark}
		\label{rem:periodic_circle}
		For periodic problems, we identify the interval $[x_a,x_b)$ with the
		unit circle via $x\mapsto(\cos\vartheta,\sin\vartheta)$, where
		$\vartheta=2\pi(x-x_a)/L\in[0,2\pi)$ and $L=x_b-x_a$. An interface
		crossing $x_b$ continues smoothly at $x_a$ along the same trajectory
		and retains its left and right solution branches. No topology update
		is needed. Collisions across the periodic boundary are handled
		uniformly via the periodic image $s_1^N(t)+L$.
	\end{remark}
	
	Once a candidate pair $(i,i+1)$ is selected, we retain the
	pre-collision topology, treat $t_1=T^*$ as an augmented unknown in
	$\bm{z}=(\bm{\theta},t_1)$, and activate only the single contact
	residual $\mathcal{R}_{\mathrm{event},i}(t_1)=G_i(t_1)$ in
	\eqref{eq:global_residual}, solving \eqref{eq:nls} by the damped
	Gauss--Newton method \eqref{eq:gn_ls}. At a first transverse collision,
	all gaps are positive on $(t_0,T^*)$ and the colliding pair satisfies
	$G_i(T^*)=0$ and $\dot{G}_i(T^*)<0$.
	
	At a collision, we remove the vanishing subdomain ($\Omega_2$ in
	Figure~\ref{fig:wave_structures}(a) and~(b)) and the unknown $T^*$.
	We initialize the outgoing wave at the contact point using the interaction
	type and the exterior traces $Q_i^{N,-}(T^*)$ and $Q_{i+1}^{N,+}(T^*)$.
	Otherwise, the topology is unchanged. In either case, the terminal
	solution on the surviving subdomains supplies the initial data for the
	next window in~\eqref{eq:ric}. When mass conservation is enforced, these
	data include the common correction, and we recompute $C(t)$ on the new
	window to preserve $M_{\mathrm{tar}}(t)$.
	
	Algorithm~\ref{alg:ami_rfm} summarizes the method for one-dimensional
	scalar conservation laws. A shock can form along an existing interface
	without ending the stage.
	
	\begin{algorithm}[H]
		\caption{AMI-RFM with collision-time augmentation}
		\label{alg:ami_rfm}
		\algrenewcommand\algorithmicrequire{\textbf{Input}}
		\algrenewcommand\algorithmicensure{\textbf{Output}}
		\begin{algorithmic}[1]
			\Require Flux $f$, initial data $Q_0$, boundary data, initial wave decomposition, and final time $T$.
			\Ensure Solution $Q^N$, interface trajectories $s_\ell^N$, and collision times on $[0,T]$.
			\State Set $t_0\gets 0$ and initialize the generalized interfaces as in Section~\ref{sec:augmented_interface}.
			\State Include $s_{\ell,0}$ in $\bm{\theta}$ for each interface starting in a smooth compression interval.
			\While{$t_0<T$}
			\State Choose a window limit $\bar T\le T$ and trial end times $t_0<\tau_1<\cdots<\tau_J=\bar T$.
			\State Fix the random features and collocation points for this window and initialize $\bm{\theta}$.
			\State If the data determine $M_{\mathrm{tar}}$, apply \eqref{eq:discrete_mass_correction} at every evaluation. Otherwise set $Q_k^N=V_k$.
			\State Use \eqref{eq:rs} on every interface and add the trace conditions for fan edges and sonic shocks.
			\For{$j=1,\ldots,J$}
			\State Fix $t_1=\tau_j$. For $j>1$, use the preceding solution on $[t_0,\tau_{j-1}]$ as the initial guess.
			\State Solve \eqref{eq:nls} on $[t_0,\tau_j]$ for $\bm{z}=\bm{\theta}$ by the damped Gauss--Newton iteration \eqref{eq:gn_ls}.
			\State \textbf{if} $j=J$ \textbf{then break}
			\State Evaluate $G_i$ and $\dot G_i$ for all adjacent pairs, including periodic neighbors.
			\State Among pairs with $\dot G_i<0$, predict the earliest contact in $[\tau_j,\tau_{j+1}]$.
			\If{a first contact is predicted for pair $(i,i+1)$}
			\State Retain the current topology and initialize $t_1$ at the predicted contact time.
			\State Include the contact residual $G_i(t_1)$ for this pair alone in \eqref{eq:global_residual}.
			\State Solve \eqref{eq:nls} jointly for $\bm{z}=(\bm{\theta},t_1)$ by \eqref{eq:gn_ls} and record $T^*\gets t_1$.
			\State \textbf{break}
			\EndIf
			\EndFor
			\State Store $Q^N$ and the interface trajectories on $[t_0,t_1]$.
			\If{the window ends in a collision}
			\State Remove the vanishing subdomain and initialize the outgoing wave from the exterior traces.
			\EndIf
				\State Pass the terminal profile and interface positions to the next window, if any.
			\State Set $t_0\gets t_1$.
			\EndWhile
		\end{algorithmic}
	\end{algorithm}
	
	\section{Numerical Experiments}
	\label{sec:experiments}
	
	In this section, we evaluate AMI-RFM on one-dimensional scalar
	conservation laws---including the Burgers, nonconvex Buckley--Leverett,
	and nonlocal Lighthill--Whitham--Richards equations---as well as the
	one-dimensional compressible Euler equations and two-dimensional
	Burgers problems.
	
	Let $Q^N$ denote the piecewise numerical solution constructed in
	Section~\ref{sec:method}, and let $Q_{\mathrm{ref}}$ denote the exact
	or high-resolution reference solution on a spatial domain $\Omega$ of
	measure $|\Omega|$. At each output time $t$, we measure global accuracy
	by the domain-normalized $L^1$ and $L^2$ errors
	\begin{equation}
		E_1(t)=\frac{1}{|\Omega|}\int_\Omega
		\bigl|Q^N(x,t)-Q_{\mathrm{ref}}(x,t)\bigr|\,\mathrm{d}x,\qquad
		E_2(t)=\left(\frac{1}{|\Omega|}\int_\Omega
		\bigl|Q^N(x,t)-Q_{\mathrm{ref}}(x,t)\bigr|^2\,\mathrm{d}x\right)^{1/2},
		\label{eq:error_metrics}
	\end{equation}
	and, whenever the corresponding reference norm is nonzero, the relative
	$L^1$ and $L^2$ errors
	\begin{equation}
		E_{1,\mathrm{rel}}(t)=\frac{\displaystyle\int_\Omega
			\bigl|Q^N(x,t)-Q_{\mathrm{ref}}(x,t)\bigr|\,\mathrm{d}x}
		{\displaystyle\int_\Omega \bigl|Q_{\mathrm{ref}}(x,t)\bigr|\,\mathrm{d}x},
		\qquad
		E_{2,\mathrm{rel}}(t)=\left(\frac{\displaystyle\int_\Omega
			\bigl|Q^N(x,t)-Q_{\mathrm{ref}}(x,t)\bigr|^2\,\mathrm{d}x}
		{\displaystyle\int_\Omega \bigl|Q_{\mathrm{ref}}(x,t)\bigr|^2\,\mathrm{d}x}\right)^{1/2}.
		\label{eq:relative_error_metrics}
	\end{equation}
	These integrals are evaluated either by composite Gauss--Legendre
	quadrature partitioned across both the numerical and exact wave fronts or
	by uniform-grid averages
	$E_1(t)\approx N_{\mathrm{test}}^{-1}\sum_{j=1}^{N_{\mathrm{test}}}|e_j(t)|$
	and
	$E_2(t)\approx\bigl(N_{\mathrm{test}}^{-1}\sum_{j=1}^{N_{\mathrm{test}}}|e_j(t)|^2\bigr)^{1/2}$
	with $e_j(t):=Q^N(x_j,t)-Q_{\mathrm{ref}}(x_j,t)$.
	For cell averages on a uniform mesh, we replace $e_j(t)$ by
	$\bar e_j(t):=\bar Q_j^N(t)-\bar Q_{j,\mathrm{ref}}(t)$, where the bars
	denote averages over cell $j$. We use the corresponding reference values
	in the relative errors. For systems, we evaluate each component separately.
	We omit the time argument when it is clear from context.
	In one-dimensional pointwise error plots, we supplement the uniform
	evaluation grid with one-sided points adjacent to the numerical and
	reference fronts to show the narrow error peaks caused by shock displacement.
	
	For each global balance, let $B_{\mathrm{tar}}(t)$ denote the prescribed
	total. We take $B=M$ for scalar conservation laws and consider mass,
	momentum, and total energy separately for the Euler equations.
	We compute the discrete total $B_{\mathrm{d}}^N(t)$ with the quadrature
	rule used for the correction. To estimate the continuous total
	$B_{\mathrm{c}}^N(t)$, we hold the interfaces and the correction fixed
	and integrate the conserved density on each physical subdomain with an
	independent, higher-order Gauss--Legendre rule. We use the same two rules
	for solutions trained without the correction.
	
	For $\nu\in\{\mathrm{d},\mathrm{c}\}$, let
	$e_\nu^B(t)=|B_\nu^N(t)-B_{\mathrm{tar}}(t)|$.
	We report the maximum absolute error and, for a nonzero target norm,
	the relative $L^2$ error in time,
	\[
	E_{\infty,\nu}^B=\max_i e_\nu^B(t_i),\qquad
	E_{2,\mathrm{rel},\nu}^B
	=\frac{\|e_\nu^B\|_{L^2(0,T)}}{\|B_{\mathrm{tar}}\|_{L^2(0,T)}}.
	\]
	We use the composite trapezoidal rule for time integration.
	For periodic scalar problems, $B_{\mathrm{tar}}(t)=M_0$ and
	$\|B_{\mathrm{tar}}\|_{L^2(0,T)}=|M_0|\sqrt{T}$.
	
	In one-dimensional scalar problems, the default sinusoidal expansions
	use $N_k=50$ field features per subdomain and $N_s=20$ temporal features
	per moving interface. For $\psi_j$ in~\eqref{eq:sinusoidal_features},
	we sample $w_j\sim\mathcal{U}[-2\pi,2\pi]$ and $b_j\sim\mathcal{U}[-\pi,\pi]$.
	We evaluate $C(t)$ by $20$-point Gauss--Legendre quadrature on each
	subdomain. The default residual weights are $w_{\mathrm{PDE}}=1$,
	$w_{\mathrm{IC}}=w_{\mathrm{BC}}=w_s=w_{\mathrm{c}}=w_{\mathrm{tan}}=100$,
	and $w_{\mathrm{event}}=10^6$.
	In the one-dimensional experiments, the reported numbers of PDE collocation points are totals across all subdomains.
	
	For the Buckley--Leverett (BL) problem with smooth initial data, the
	nonlocal Lighthill--Whitham--Richards (LWR) problem, and the Shu--Osher
	problem, we compute reference solutions at $h=10^{-4}$ using fifth-order
	WENO-Z spatial reconstruction~\cite{2008WENOZ} and third-order
	SSP Runge--Kutta time integration with $\mathrm{CFL}=0.35$.
	The periodic finite-volume schemes use the exact Godunov
	flux on $N_{\mathrm{ref}}=20{,}000$ cells for the smooth BL problem and an
	upwind flux on $N_{\mathrm{ref}}=10{,}000$
	cells for nonlocal LWR. For the LWR flux, we integrate the product of the linear kernel and a centered quartic reconstruction exactly on each downstream cell. For Shu--Osher, we use a conservative finite-difference scheme with
	global Lax--Friedrichs flux splitting on $N_{\mathrm{ref}}=100{,}000$ grid
	points.
	
	A stage is a maximal time interval with fixed interface topology.
	For error reporting, we retain the labels of surviving trajectories across
	topology updates. These labels may differ from the local interface indices.
	For a shock or characteristic tracked by $s_\ell^N$, we compare
	the numerical and reference trajectories in the unwrapped spatial
	coordinate at $n$ uniformly spaced times $t_i$ within their common
	interval of existence, defining the pointwise position error
	$e_\ell^s(t_i):=s_\ell^N(t_i)-s_{\ell,\mathrm{ref}}(t_i)$.
		We denote a computed collision time by $T^*$ and its reference value by
		$T_{\mathrm{ref}}^*>0$. For successive collisions, $T_i^*$ and $T_{i,\mathrm{ref}}^*$
		refer to the $i$th event in chronological order. We report the maximum
		trajectory error and the absolute and relative collision timing errors
	\begin{equation}
		E_\ell^s:=\max_{1\le i\le n}\bigl|e_\ell^s(t_i)\bigr|,\qquad
		e_{T^*}:=\bigl|T^*-T_{\mathrm{ref}}^*\bigr|,\qquad
		e_{T^*,\mathrm{rel}}:=\frac{\bigl|T^*-T_{\mathrm{ref}}^*\bigr|}{T_{\mathrm{ref}}^*}.
		\label{eq:trajectory_timing_errors}
	\end{equation}
	
	\subsection{Burgers' equation}
	\label{sec:exp_burgers_hat}
	
	We consider three periodic problems for the one-dimensional inviscid Burgers' equation
	\[
	\partial_t Q+\partial_x\!\left(\frac{Q^2}{2}\right)=0.
	\]
	
	\subsubsection*{Case~\thesubsection{}a. Periodic square wave}
	
	We use a periodic square wave to test how accurately AMI-RFM predicts the two successive collisions of a shock with the edges of a rarefaction fan and tracks the shock after the second collision.
	On $[-1,1)$, we prescribe the initial and boundary conditions
	\[
	Q(x,0)=\mathbf{1}_{(-1/2,\,0)}(x),\qquad Q(-1,t)=Q(1,t).
	\]
	The upward jump at $x=-1/2$ generates a centered rarefaction fan with left and right edges
	$s_1$ and $s_2$, and the downward jump at $x=0$ generates the shock $s_3$.
	The benchmark computation in \cite[Sec.~6.1]{krzysik2025pint} ends at
	$T=4$, when the shock reaches the stationary left edge of the fan after
	crossing the periodic boundary. We continue on the updated partition until $T=5$.
	In the unwrapped continuous spatial coordinate, the exact fan edges are
	$s_{1,\mathrm{ref}}(t)=-1/2$ for $0\le t\le4$ and
	$s_{2,\mathrm{ref}}(t)=-1/2+t$ for $0\le t\le1$.
	The exact shock trajectory is
	\[
	s_{3,\mathrm{ref}}(t)=
	\begin{cases}
		t/2,          & 0\le t\le 1,\\
		\sqrt{t}-1/2, & 1<t\le 4,\\
		t/4+1/2,      & 4<t\le 5.
	\end{cases}
	\]
	On the period $s_{3,\mathrm{ref}}(t)-2\le x<s_{3,\mathrm{ref}}(t)$,
	the exact profile for $t>0$ is
	$Q_{\mathrm{ref}}(x,t)=\min\{1,\max\{0,(x+1/2)/t\}\}$.
	
	We use the default one-dimensional parameterization, which is specified
	at the beginning of Section~\ref{sec:experiments}.
	We fix $600$ PDE collocation points in the physical space--time domain
	during the first stage and use $100$ collocation points per nonempty
	initial branch and per moving interface.
	The rarefaction branch uses the basis described in
	Section~\ref{sec:conservation_representation} throughout all three stages.
	All branch coefficients, interface trajectories, and collision times are determined jointly from the nonlinear least-squares system.
	
	During the first stage, three parameterized interfaces $s_1^N(t)<s_2^N(t)<s_3^N(t)$ partition $[-1,1)$ into four subdomains: $\Omega_1^N(t)=(-1,s_1^N(t))$, the centered rarefaction fan $\Omega_2^N(t)=(s_1^N(t),s_2^N(t))$, the unit plateau $\Omega_3^N(t)=(s_2^N(t),s_3^N(t))$, and $\Omega_4^N(t)=(s_3^N(t),1)$, where $\Omega_1^N(t)$ and $\Omega_4^N(t)$ form a single zero-state subdomain connected across the periodic boundary (see Remark~\ref{rem:periodic_circle}).
	At the first collision $t=T_1^*$, $s_2^N$ meets $s_3^N$ and $\Omega_3^N(t)$ vanishes.
	After crossing the periodic boundary, $s_3^N$ meets the periodic image of $s_1^N$ at the second collision $t=T_2^*$. This collision eliminates the zero-state subdomain $\Omega_1^N(t)\cup\Omega_4^N(t)$ and leaves the rarefaction branch bounded by successive periodic copies of $s_3^N$ on $(T_2^*,5]$. For each collision, we treat the event time as an
	augmented unknown in \eqref{eq:global_residual} following
	Sections~\ref{sec:optimization} and~\ref{sec:topology_updates}, with contact conditions
	$s_2^N(T_1^*)=s_3^N(T_1^*)$ and $s_3^N(T_2^*)=s_1^N(T_2^*)+2$,
	respectively.
	Table~\ref{tab:burgers_square_errors} reports $E_1(t)$ and $E_2(t)$ at
	$N_{\mathrm{test}}=4096$ uniformly spaced cell midpoints and the collision timing errors in~\eqref{eq:trajectory_timing_errors}.
	For the comparison at $t=4$, we use the discrete $L^1$ and $L^\infty$ errors
	reported in~\cite[Fig.~SM10]{krzysik2025pint} for third-order
	WENO reconstruction with a local Lax--Friedrichs flux.
	We integrate the AMI-RFM solution over the same $1024$ uniform cells
	($h=2/1024$), splitting the integral at the numerical shock.
	
\begin{figure}[htb!]
		\centering
		\makebox[\linewidth][c]{%
			\begin{minipage}[t]{0.327\linewidth}\centering
				\strut Solution profiles\par
				\includegraphics[width=\linewidth]{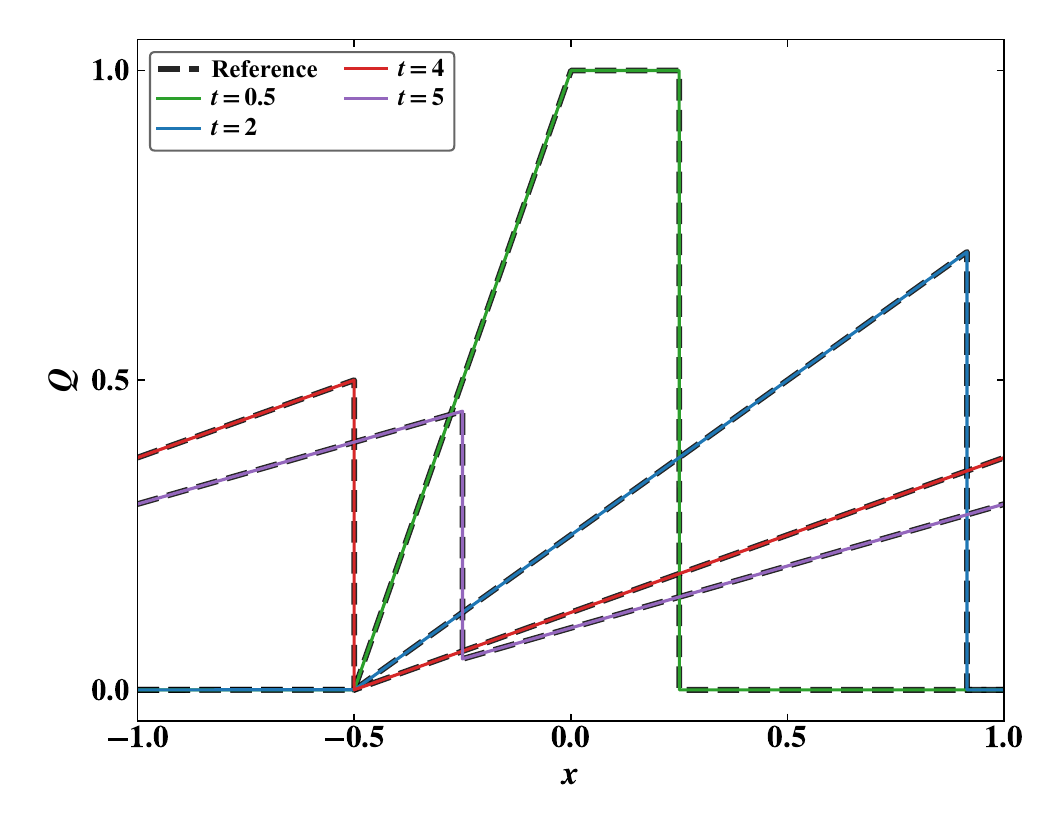}
			\end{minipage}\hfill%
			\begin{minipage}[t]{0.327\linewidth}\centering
				\strut Pointwise error\par
				\includegraphics[width=\linewidth]{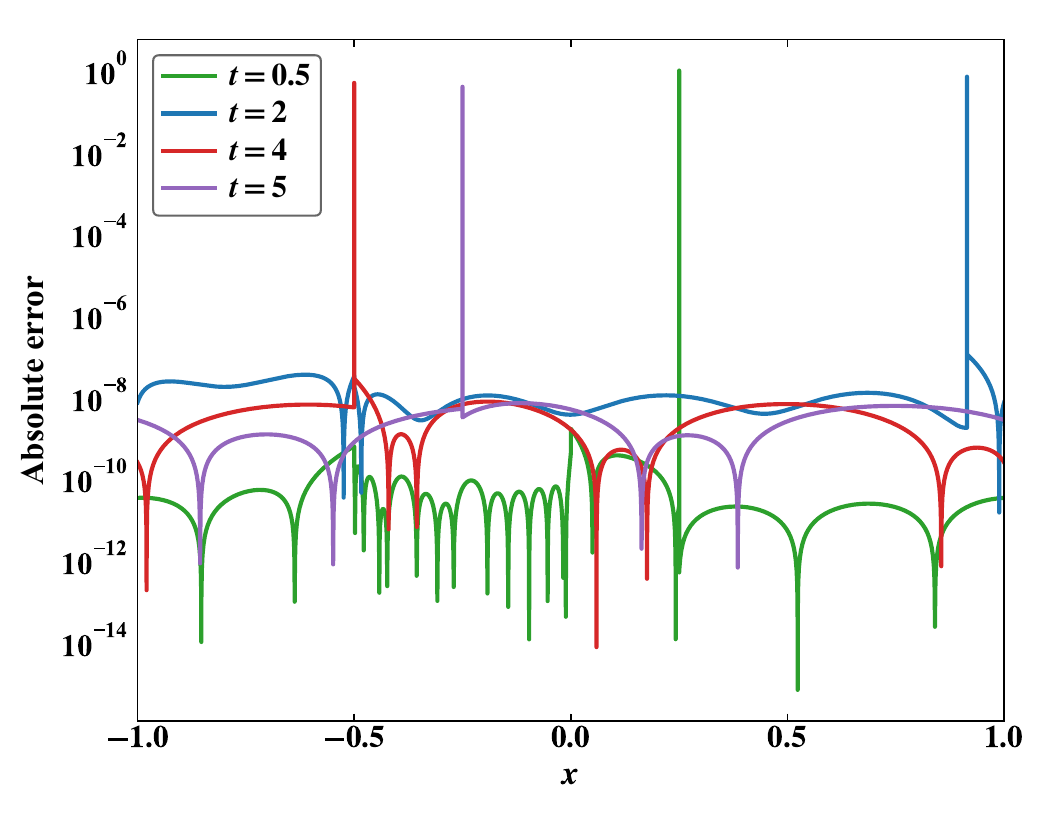}
			\end{minipage}\hfill%
			\begin{minipage}[t]{0.327\linewidth}\centering
				\strut Interface trajectories\par
				\includegraphics[width=\linewidth]{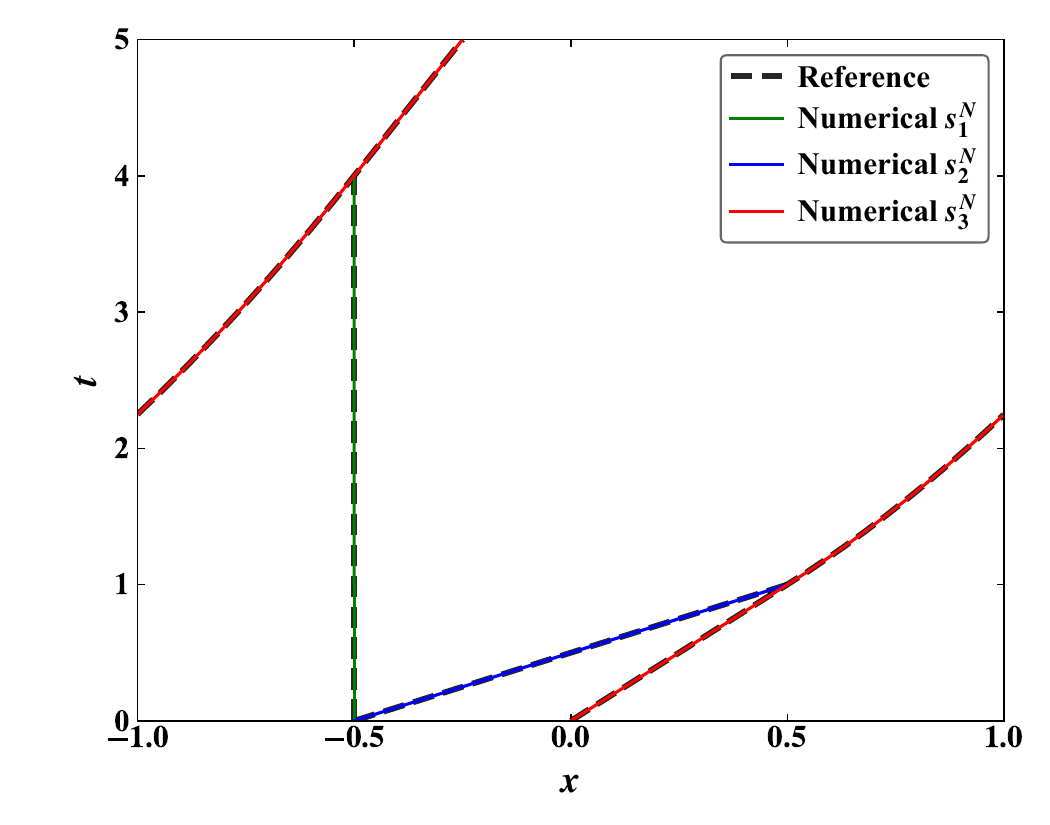}
			\end{minipage}%
		}
		\caption{Case~\thesubsection{}a. Periodic Burgers square wave compared with the exact solution.}
		\label{fig:burgers_hat_results}
	\end{figure}

	At $t=0.5$, the shock and the rarefaction fan are still separated
	(Figure~\ref{fig:burgers_hat_results}). At $t=2$, the shock has entered the fan.
	From $t=4$ to $t=5$, the profile is linear between successive periodic copies
	of the shock.
	The right panel tracks the right and left fan edges up to the first and
	second collisions, respectively, and the shock through $t=5$.
	Table~\ref{tab:burgers_position} reports $E_\ell^s$ at uniformly spaced times
	on each interval, with $401$ samples per fan edge and $501$ for the shock,
	including $101$ on $[4,5]$.
	
	\begin{table}[htb!]
		\centering
		\caption{Case~\thesubsection{}a. Solution errors and collision timing errors.}
		\label{tab:burgers_square_errors}
		\small
		\setlength{\tabcolsep}{6pt}
		\begin{tabular*}{0.70\linewidth}{@{\extracolsep{\fill}\hspace{\tabcolsep}}lrr}
			\toprule
			$t$ & $E_1(t)$ & $E_2(t)$ \\
			\midrule
			$0.5$ & $7.89\times10^{-11}$ & $1.78\times10^{-10}$ \\
			$2$   & $1.29\times10^{-8}$  & $1.76\times10^{-8}$  \\
			$4$   & $3.80\times10^{-9}$  & $5.02\times10^{-9}$  \\
			$5$   & $2.98\times10^{-9}$  & $3.72\times10^{-9}$  \\
		\end{tabular*}\par\nointerlineskip
		\begin{tabular*}{0.70\linewidth}{@{\extracolsep{\fill}\hspace{\tabcolsep}}lrrrr}
			\midrule
			Collision & $T^*$ & $T_{\mathrm{ref}}^*$ & $e_{T^*}$ & $e_{T^*,\mathrm{rel}}$ \\
			\midrule
			First  & $0.999999996879$ & $1$ & $3.12\times10^{-9}$ & $3.12\times10^{-9}$ \\
			Second & $3.999999516073$ & $4$ & $4.84\times10^{-7}$ & $1.21\times10^{-7}$ \\
		\end{tabular*}\par\nointerlineskip
		\begin{tabular*}{0.70\linewidth}{@{\extracolsep{\fill}\hspace{\tabcolsep}}lrr}
			\midrule
			Cell averages on $1024$ uniform cells & $h\sum_j|\bar e_j|$ & $\max_j|\bar e_j|$ \\
			\midrule
			Third-order WENO~\cite{krzysik2025pint} & $9\times10^{-4}$ & $2\times10^{-1}$ \\
			AMI-RFM ($t=4$) & $1.48\times10^{-8}$ & $3.70\times10^{-6}$ \\
			\bottomrule
		\end{tabular*}
	\end{table}
	
	\begin{table}[htb!]
		\centering
		\caption{Case~\thesubsection{}a. Maximum interface position errors.}
		\label{tab:burgers_position}
		\small
		\setlength{\tabcolsep}{6pt}
		\begin{tabular}{llr}
			\toprule
			Interface & Time interval & $E_\ell^s$ \\
			\midrule
			Left fan edge $s_1^N$  & $[0,T_2^*]$ & $1.06\times10^{-7}$ \\
			Right fan edge $s_2^N$ & $[0,T_1^*]$ & $1.58\times10^{-9}$ \\
			Shock $s_3^N$          & $[0,5]$     & $5.49\times10^{-8}$ \\
			Shock $s_3^N$ after the second collision & $[4,5]$ & $1.45\times10^{-8}$ \\
			\bottomrule
		\end{tabular}
	\end{table}
	
	\FloatBarrier
	\subsubsection*{Case~\thesubsection{}b. Rectangular pulses and sinusoidal waves}
	
	We examine how accurately AMI-RFM tracks generalized interfaces as shocks and rarefaction fans interact with sinusoidal waves of different frequencies.
	Particular attention is given to two collisions that occur simultaneously in the reference solution.
	We use the initial profile introduced for Burgers' equation
	on closed curves in \cite[Eq.~(37), Examples~2 and~5]{Yinghua21}.
	On the periodic interval $[0,1)$, the initial and boundary conditions are
	\begin{equation*}
		Q(x,0)=
		\begin{cases}
			\sin\bigl(G(\eta,4)\pi\eta\bigr), & 1<|\eta|<4,\\
			3, & 0.25<|\eta+0.25|<0.75,\\
			G(\eta,2), & 0.25<|\eta-0.25|<0.75,
		\end{cases}
		\qquad
		Q(0,t)=Q(1,t),\quad t\in[0,0.08],
	\end{equation*}
	where $\eta(x)=-4+8x\in[-4,4]$ and
	$G(\eta,z)=1+(z-1)\mathbf{1}_{\{\eta>0\}}$.
	
\begin{figure}[htb!]
		\centering
		\makebox[\linewidth][c]{%
			\begin{minipage}[t]{0.327\linewidth}\centering
				\strut Solution profiles\par
				\includegraphics[width=\linewidth]{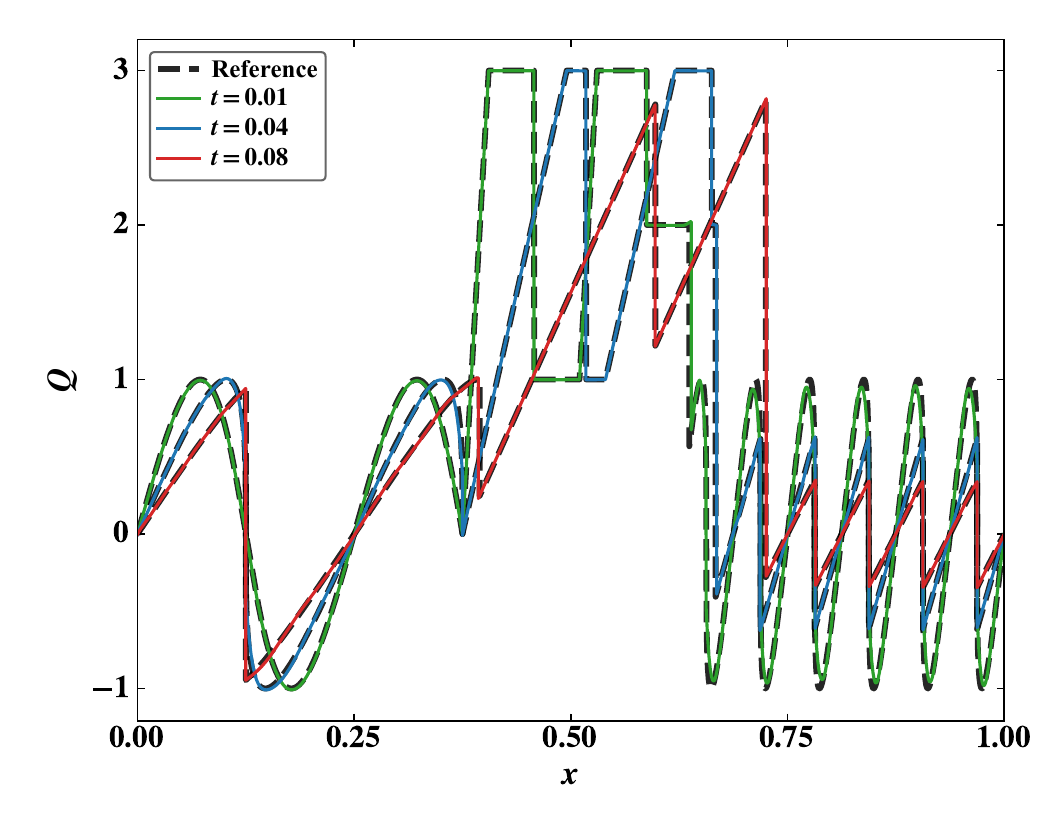}
			\end{minipage}\hfill%
			\begin{minipage}[t]{0.327\linewidth}\centering
				\strut Pointwise error\par
				\includegraphics[width=\linewidth]{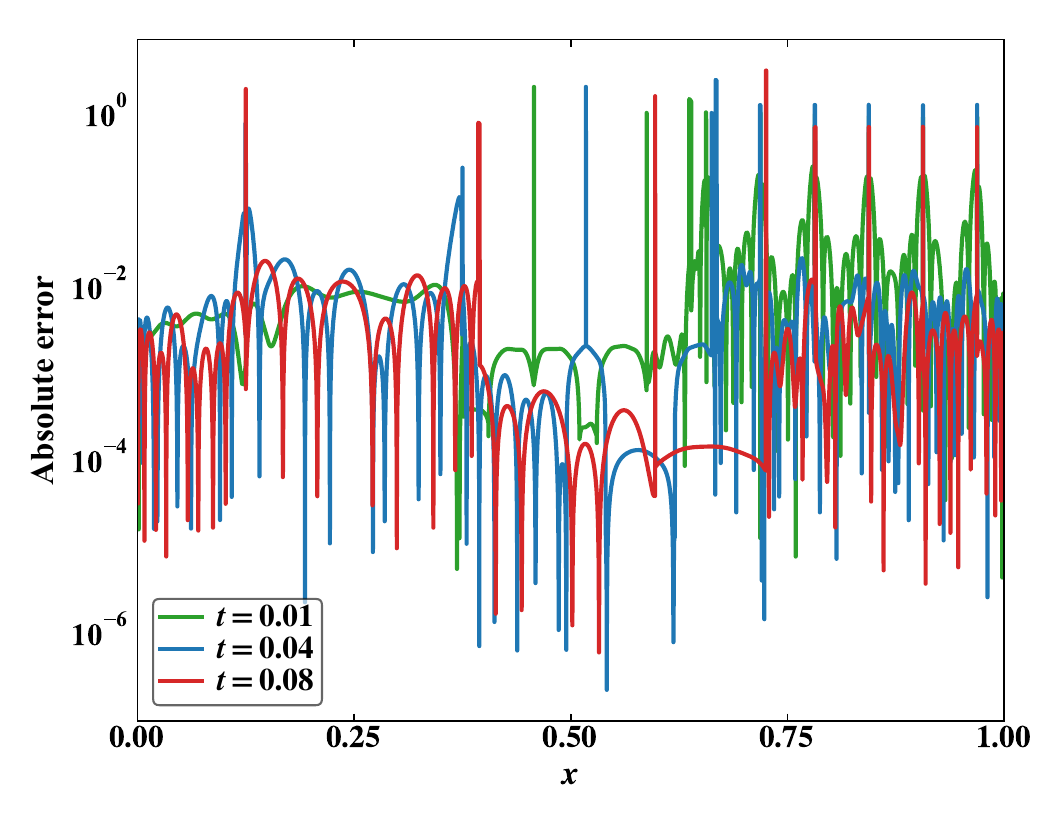}
			\end{minipage}\hfill%
			\begin{minipage}[t]{0.327\linewidth}\centering
				\strut Interface trajectories\par
				\includegraphics[width=\linewidth]{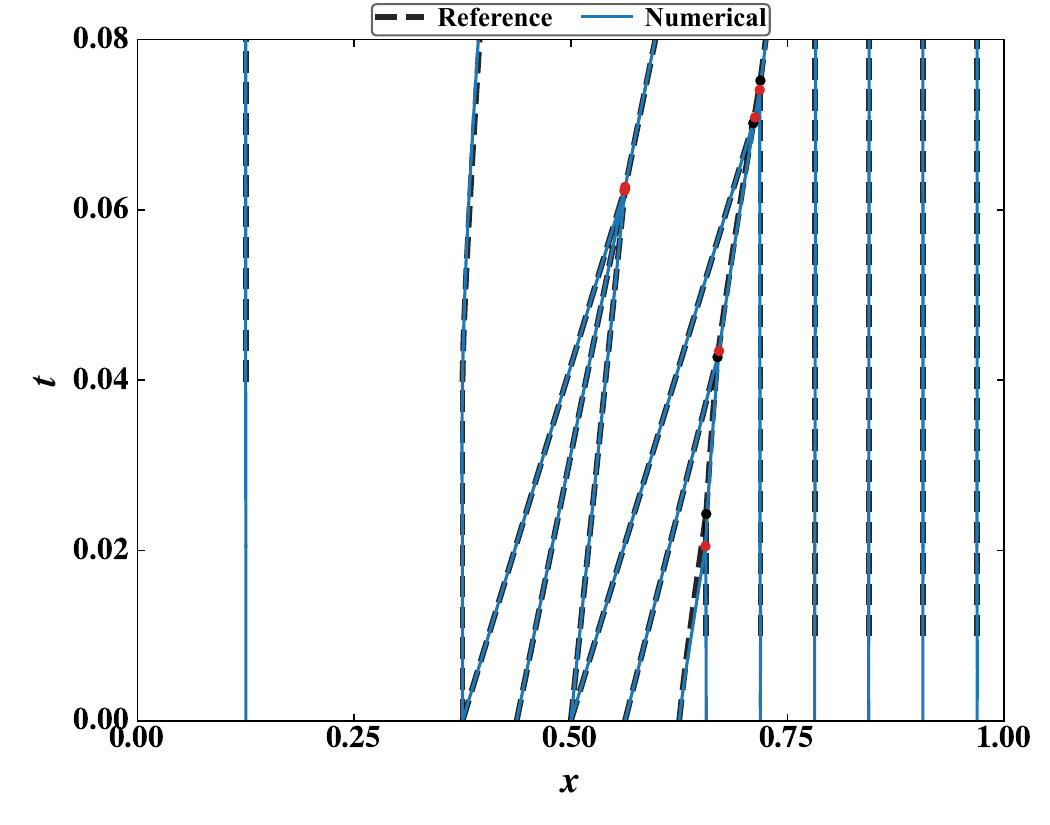}
			\end{minipage}%
		}
		\caption{Case~\thesubsection{}b. Collision points for pulses and sinusoids are marked in red (AMI-RFM) and black (Hopf--Lax).}
		\label{fig:burgers_multi_results}
	\end{figure}

	The right sinusoidal wave has four times the spatial frequency of the left wave. The jumps between constant states generate shocks and centered rarefaction fans.
	The right panel of Figure~\ref{fig:burgers_multi_results} displays the evolving domain partition.
	In the right panels of Figures~\ref{fig:burgers_hat_results}--\ref{fig:burgers_chirp_results}, the solid curves represent all computed generalized interfaces, while the black dashed curves indicate the reference shock trajectories and rarefaction fan edges.
	The characteristic extensions of generalized interfaces prior to shock formation are shown only for the numerical solution.

	During the initial stage, $14$ generalized interfaces partition $[0,1)$ into $15$ subdomains.
	The interfaces comprise four rarefaction edges from the upward jumps at $x=0.375$ and $0.5$, three shocks from the downward jumps at $x=0.4375$, $0.5625$, and $0.625$, and seven generalized interfaces initialized inside the sinusoidal compression intervals (one on the left and six on the right).
	Each subdomain employs $50$ sinusoidal space--time features. We draw base spatial and temporal frequencies from $[-4\pi,4\pi]$ and $[-\pi,\pi]$, respectively. 
	Red markers indicate computed collisions. The third and fourth markers nearly overlap near $(x,t)=(0.562,0.0625)$.
	In the reference solution, two rarefaction edges and an intervening shock meet simultaneously at $T_{3,\mathrm{ref}}^*=T_{4,\mathrm{ref}}^*=0.0625$.
	The two computed collisions are separated by $T_4^*-T_3^*\approx 4.39\times10^{-4}$.
	The six computed collisions divide the evolution into seven stages.
	At $t=0.08$, $8$ interfaces and $9$ subdomains remain.
	
	We compute both the reference profiles $Q_{\mathrm{ref}}$ and the shock trajectories
	from the periodic Hopf--Lax formula. For each $t>0$, we locate shocks at
	the points $x$ where the Hopf--Lax functional has distinct global minimizers.
	For the shock $s_\ell^N$ issuing from $x=0.625$, we obtain $E_\ell^s=4.48\times10^{-3}$ up to the first computed collision at $(x,t)\approx(0.65536,0.02051)$.
	The timing error is $e_{T^*}=3.78\times10^{-3}$ for this collision ($T_{1,\mathrm{ref}}^*\approx 0.02430$) and ranges from $1.96\times10^{-4}$ to $1.09\times10^{-3}$ for the remaining five.
	The first computed contact occurs earlier than in the reference solution.
	In the high-frequency compression region, where we do not impose trace
	continuity before wave breaking, errors in the mean of the two numerical
	traces may contribute to this timing difference by perturbing the interface speed.
	The left panel of Figure~\ref{fig:burgers_multi_results} compares the numerical and reference profiles at $t=0.01$, $0.04$, and $0.08$. Evaluated on $N_{\mathrm{test}}=8192$ uniform midpoints, the errors are $E_1=2.26\times10^{-2}$ and $E_2=9.03\times10^{-2}$ ($E_{2,\mathrm{rel}}=6.75\times10^{-2}$) at $t=0.01$, $E_1=1.12\times10^{-2}$ and $E_2=9.55\times10^{-2}$ ($E_{2,\mathrm{rel}}=7.64\times10^{-2}$) at $t=0.04$, and $E_1=7.80\times10^{-3}$ and $E_2=9.21\times10^{-2}$ ($E_{2,\mathrm{rel}}=8.17\times10^{-2}$) at $t=0.08$.
	As shown in the middle panel, the largest pointwise errors are confined to narrow intervals where slight shock-position offsets produce $\mathcal{O}(1)$ jump differences.
	
	\FloatBarrier
	\subsubsection*{Case~\thesubsection{}c. Chirp-type initial data}
	
	This example tests whether AMI-RFM can resolve oscillations of increasing spatial frequency and maintain global mass conservation through repeated changes in interface topology.
	On the periodic interval $[-3,18)$, we prescribe the chirp-type initial data
	\begin{equation*}
		Q(x,0)=
		\begin{cases}
			\sin^2(x)+\sin(x^2), & 0\le x\le14,\\
			0, & \text{otherwise},
		\end{cases}
		\qquad
		Q(-3,t)=Q(18,t),\quad t\in[0,1.5].
	\end{equation*}
	The oscillations of $\sin(x^2)$ become more rapid toward $x=14$. Together with $\sin^2(x)$, they create multiple compression and expansion zones in which shocks form, interact, and merge.
	
	Initially, $34$ generalized interfaces partition $[-3,18)$ into $35$ subdomains.
	We place $31$ interfaces inside the compression intervals on $[0,14]$ and the other three at $x=0$, $14$, and $15$.
	The $11$ computed collisions divide the evolution into $12$ stages.
	At $t=1.5$, $23$ interfaces and $24$ subdomains remain.
	
\begin{figure}[htb!]
		\centering
		\makebox[\linewidth][c]{%
			\begin{minipage}[t]{0.327\linewidth}\centering
				\strut Solution profiles\par
				\includegraphics[width=\linewidth]{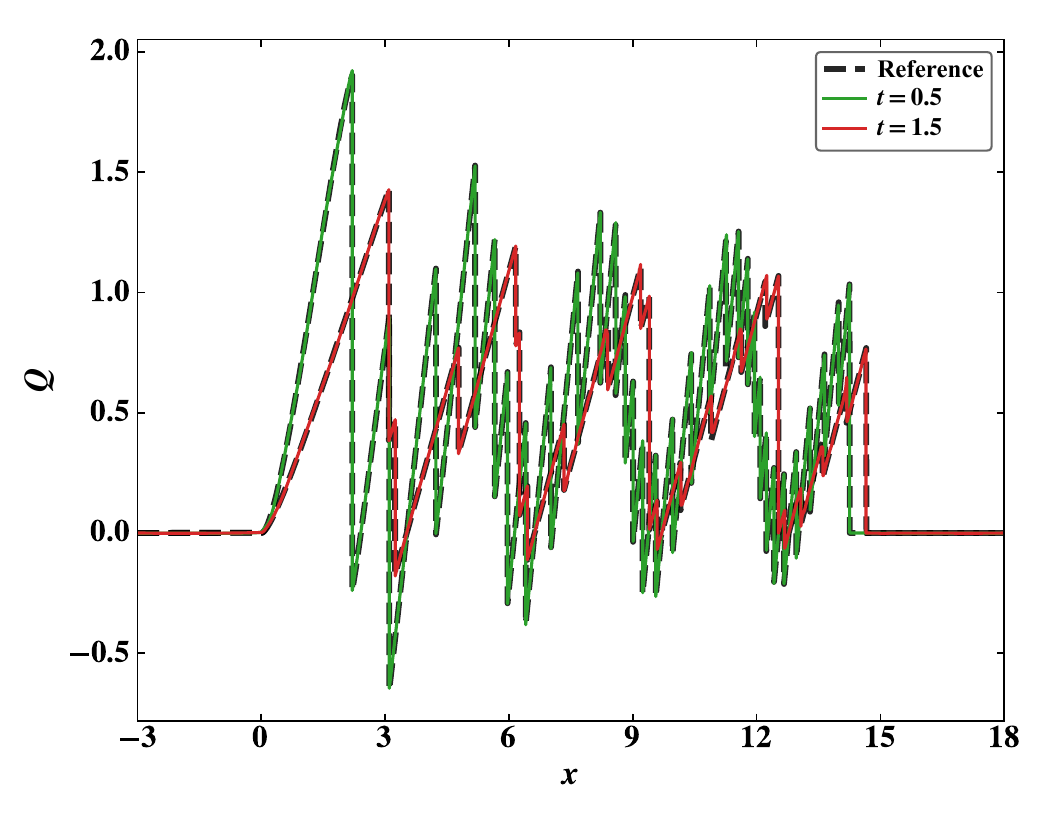}
			\end{minipage}\hfill%
			\begin{minipage}[t]{0.327\linewidth}\centering
				\strut Pointwise error\par
				\includegraphics[width=\linewidth]{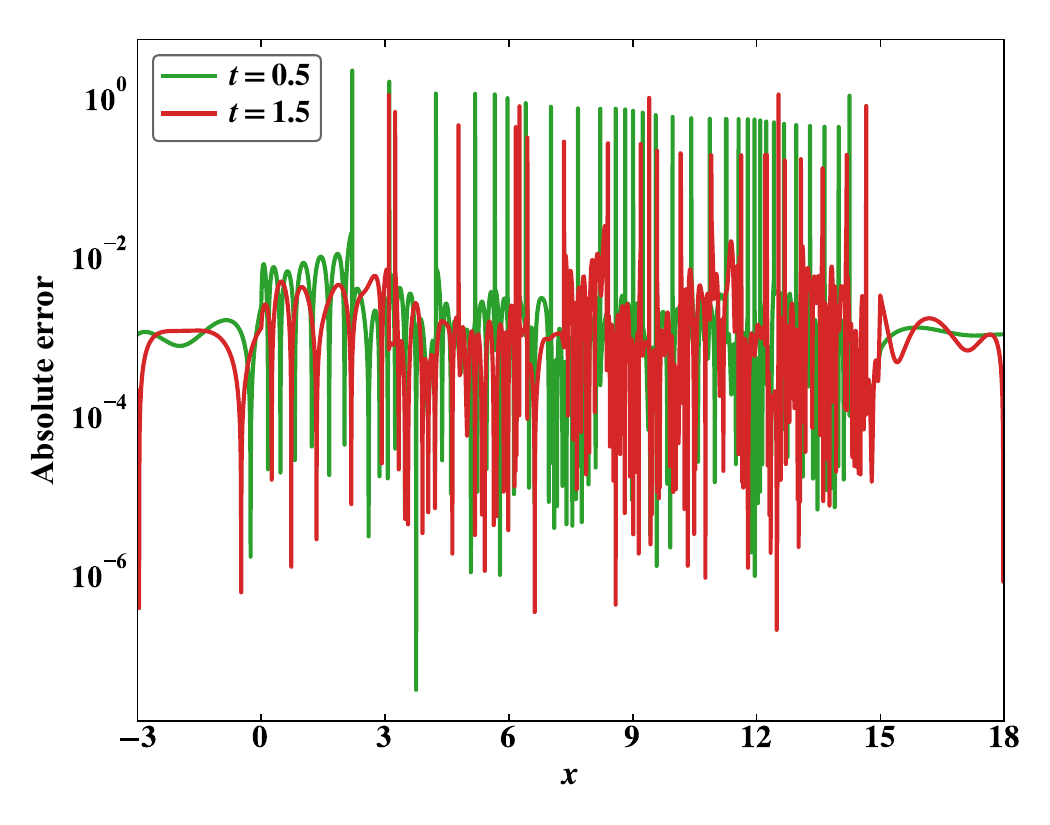}
			\end{minipage}\hfill%
			\begin{minipage}[t]{0.327\linewidth}\centering
				\strut Interface trajectories\par
				\includegraphics[width=\linewidth]{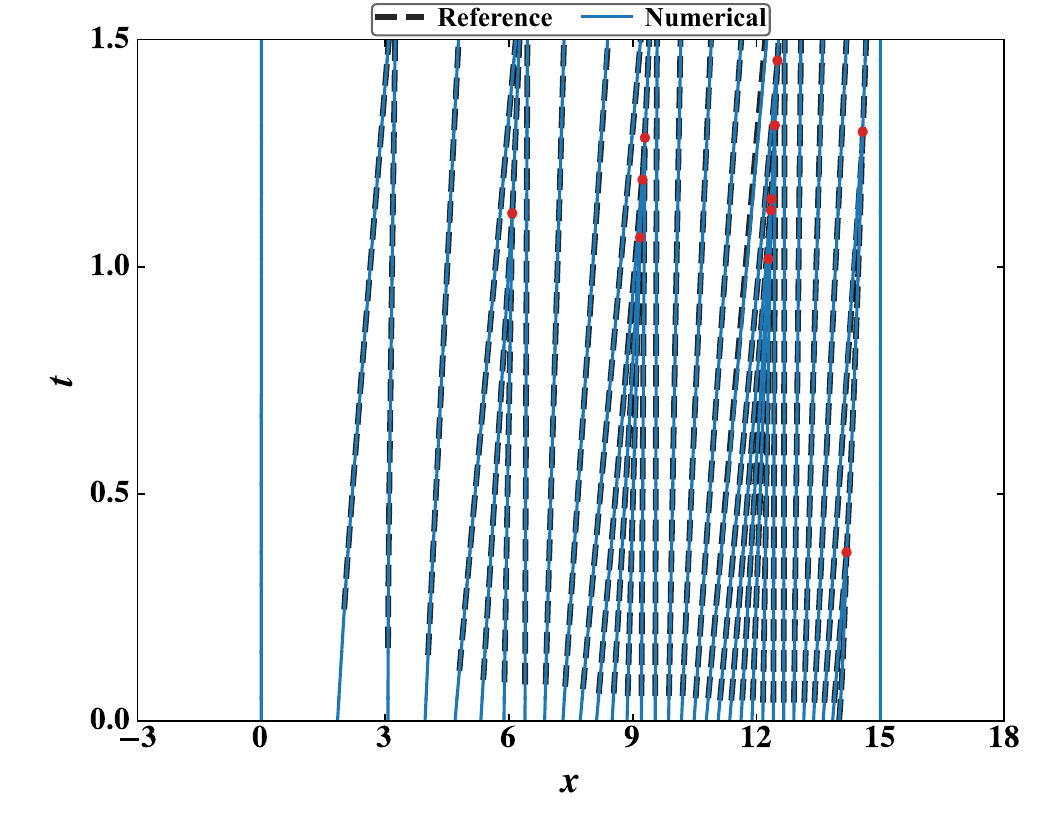}
			\end{minipage}%
		}
		\caption{Case~\thesubsection{}c. Chirp initial data. Red dots mark numerical collisions.}
		\label{fig:burgers_chirp_results}
	\end{figure}

	Figure~\ref{fig:burgers_chirp_results} compares the numerical profiles at $t=0.5$ and $t=1.5$ and the tracked shock trajectories with the Hopf--Lax reference solution.
	The errors are $E_1=3.59\times10^{-3}$ ($E_{2,\mathrm{rel}}=6.10\times10^{-2}$) at $t=0.5$ and $E_1=3.31\times10^{-3}$ ($E_{2,\mathrm{rel}}=5.09\times10^{-2}$) at $t=1.5$, with the largest pointwise errors concentrated near moving shocks.
	In the right panel, the blue curves include the zero-state characteristics issuing from $x=0$ and $15$, the black dashed curves trace the reference shocks, and red markers indicate the $11$ computed collisions. For the rightmost shock $s_\ell^N$, we obtain $|e_\ell^s(1.5)|=5.69\times10^{-3}$.
	
	Table~\ref{tab:burgers_mass} compares solutions trained with and without the common mass correction $C(t)$.
	We use $20$ Gauss--Legendre nodes per subdomain for $C(t)$ and the discrete mass, and $1024$ for the independent continuous mass estimate.
	For the constrained solutions in Cases~\thesubsection{}b and~\thesubsection{}c, we compute the $20$-point Gauss mass of the reconstructed field and add the remaining mass deficit divided by $|\Omega|$ to every branch before evaluating both mass errors.
	At the sampled times, the largest pointwise changes from this shift are $7.72\times10^{-12}$ and $3.18\times10^{-10}$, respectively.
	The correction brings $E_{2,\mathrm{rel},\mathrm{d}}^B$ close to machine precision and reduces $E_{2,\mathrm{rel},\mathrm{c}}^B$ by at least six orders of magnitude in all three cases.
	
	\begin{table}[htb!]
		\centering
		\caption{Relative $L^2$-in-time mass errors for the Burgers problems.}
		\label{tab:burgers_mass}
		\small
		\setlength{\tabcolsep}{6pt}
		\begin{tabular}{lrrrrr}
			\toprule
			& & \multicolumn{2}{c}{Discrete mass error $E_{2,\mathrm{rel},\mathrm{d}}^B$}
			& \multicolumn{2}{c}{Continuous mass error $E_{2,\mathrm{rel},\mathrm{c}}^B$} \\
			\cmidrule(lr){3-4}\cmidrule(l){5-6}
			Case & $T$ & Without $C(t)$ & With $C(t)$ & Without $C(t)$ & With $C(t)$ \\
			\midrule
			\thesubsection{}a & $5$    & $1.36\times10^{-7}$ & $8.86\times10^{-17}$ & $1.36\times10^{-7}$ & $1.26\times10^{-14}$ \\
			\thesubsection{}b & $0.08$ & $3.62\times10^{-3}$ & $1.76\times10^{-16}$ & $3.62\times10^{-3}$ & $1.52\times10^{-12}$ \\
			\thesubsection{}c & $1.5$  & $3.65\times10^{-4}$ & $1.42\times10^{-16}$ & $3.65\times10^{-4}$ & $2.40\times10^{-10}$ \\
			\bottomrule
		\end{tabular}
	\end{table}
	
\begin{figure}[htb!]
		\centering
		\includegraphics[width=0.248\linewidth]{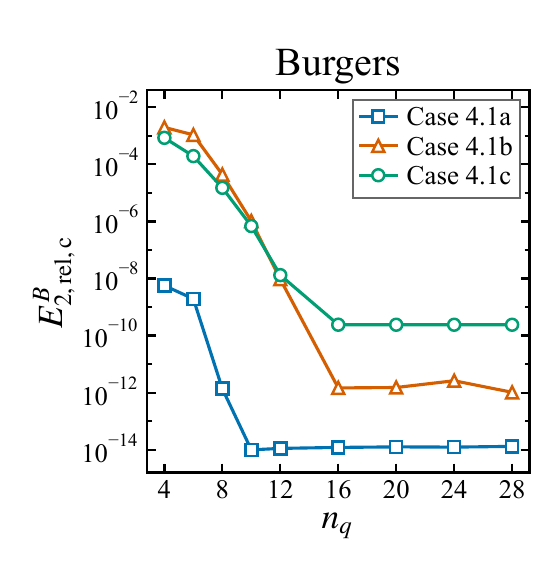}\hfill%
		\includegraphics[width=0.248\linewidth]{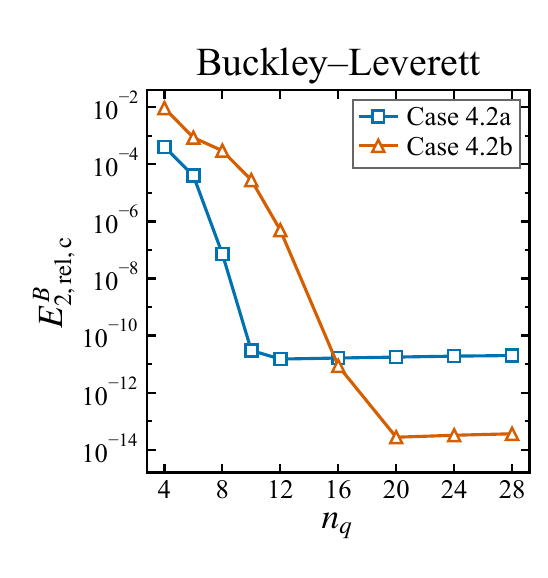}\hfill%
		\includegraphics[width=0.248\linewidth]{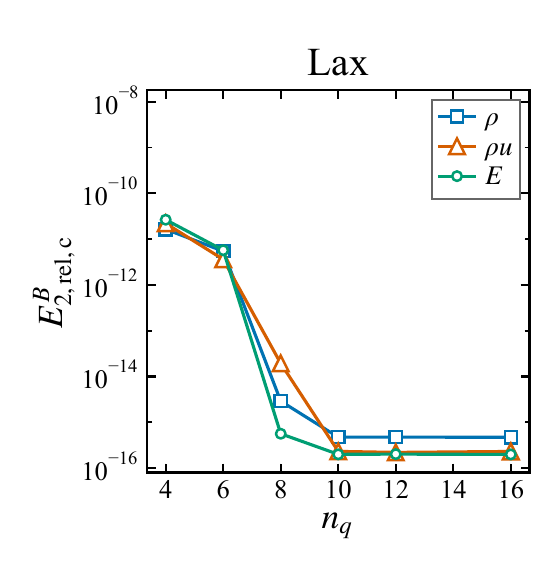}\hfill%
		\includegraphics[width=0.248\linewidth]{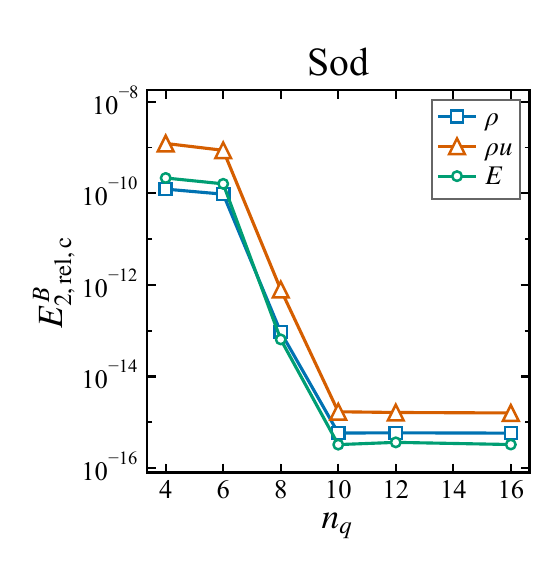}
		\caption{Relative balance errors under quadrature refinement.}
		\label{fig:burgers_mass_refinement}
	\end{figure}

	Figure~\ref{fig:burgers_mass_refinement} examines how the quadrature used for the common correction affects the global balances.
	For each run, we fix the fitted coefficients and interface trajectories and recompute only the correction with $n_q$ Gauss--Legendre nodes per subdomain.
	We evaluate the balances independently with $1024$ Gauss nodes per subdomain. The scalar panels report $E_{2,\mathrm{rel},\mathrm{c}}^B$ for $B=M$. For Lax and Sod, $\rho$, $\rho u$, and $E$ denote the densities of mass, momentum, and total energy, respectively.
	The Burgers values at $n_q=20$ reproduce the last column of Table~\ref{tab:burgers_mass}.
	For the scalar problems, \eqref{eq:continuous_mass_quadrature} relates the continuous mass error to the signed quadrature errors on the moving subdomains.
	
	For the three Burgers cases, the discrete error $E_{2,\mathrm{rel},\mathrm{d}}^B$ stays below $1.83\times10^{-16}$ for all nine rules.
	At $n_q=10$, $E_{2,\mathrm{rel},\mathrm{c}}^B$ is $9.94\times10^{-15}$ for the square wave and about $10^{-6}$ for both cases with oscillatory branches.
	At $n_q=16$, it falls to $1.47\times10^{-12}$ for the pulses and sinusoids and $2.40\times10^{-10}$ for the chirp.
	
	For the chirp, the error plateau is largely due to differences between
	the partitions used for the correction and the independent quadrature
	near four collisions. At $n_q=20$, the affected time samples account
	for $99.4\%$ of the trapezoidal sum of squared mass errors.
	Using the physical partition for both rules at these samples alone reduces $E_{2,\mathrm{rel},\mathrm{c}}^B$ from $2.40\times10^{-10}$ to $1.85\times10^{-11}$.
	
	\FloatBarrier
	\subsection{Buckley--Leverett equation}
	\label{sec:buckley_leverett}
	
	We consider the Buckley--Leverett equation with nonconvex flux,
	\[
	\partial_t Q+\partial_x f(Q)=0, \qquad
	f(Q)=\frac{Q^2}{Q^2+\mu(1-Q)^2}, \qquad \mu=0.25 .
	\]
	We evolve a square wave~\cite{gu2026weno} and a smooth profile~\cite{krzysik2025pint}
	on the periodic interval $[-1,1)$ up to $T=2$.
	Both cases use the default one-dimensional parameterization described at the
	beginning of Section~\ref{sec:experiments}.
	
	\subsubsection*{Case~\thesubsection{}a. Square-wave initial data}
	
	We test whether AMI-RFM can resolve the compound waves generated by a nonconvex flux and accurately track the sonic shocks as they enter neighboring rarefaction fans.
	We take the piecewise-constant initial condition
	\[
	Q(x,0)=\mathbf{1}_{(-0.5,\,0)}(x),\qquad Q(-1,t)=Q(1,t).
	\]
	Each jump generates a centered rarefaction with a stationary left edge
	and a sonic shock at its right edge (Figure~\ref{fig:wave_structures}(c)).
	We track these pairs of interfaces as $(s_1^N,s_2^N)$ and $(s_3^N,s_4^N)$
	for the jumps at $x=-0.5$ and $x=0$, respectively.
	
\begin{figure}[htb!]
		\centering
		\makebox[\linewidth][c]{%
			\begin{minipage}[t]{0.327\linewidth}\centering
				\strut Solution profiles\par
				\includegraphics[width=\linewidth]{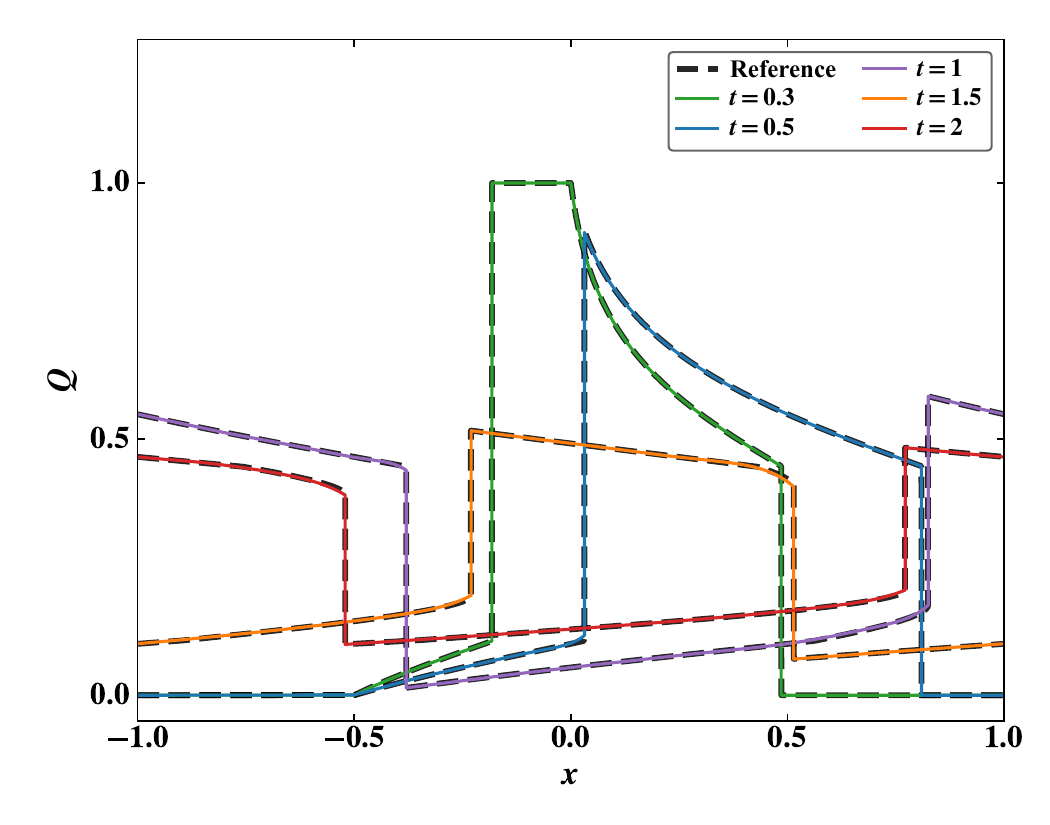}
			\end{minipage}\hfill%
			\begin{minipage}[t]{0.327\linewidth}\centering
				\strut Pointwise error\par
				\includegraphics[width=\linewidth]{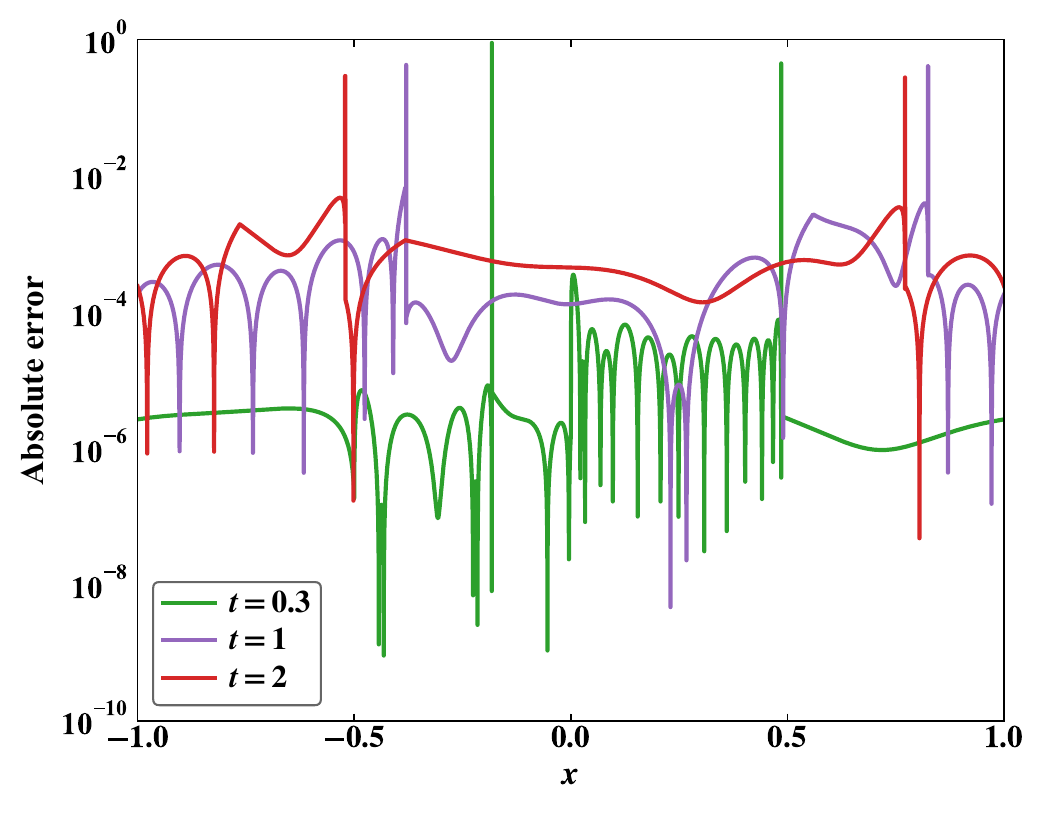}
			\end{minipage}\hfill%
			\begin{minipage}[t]{0.327\linewidth}\centering
				\strut Interface trajectories\par
				\includegraphics[width=\linewidth]{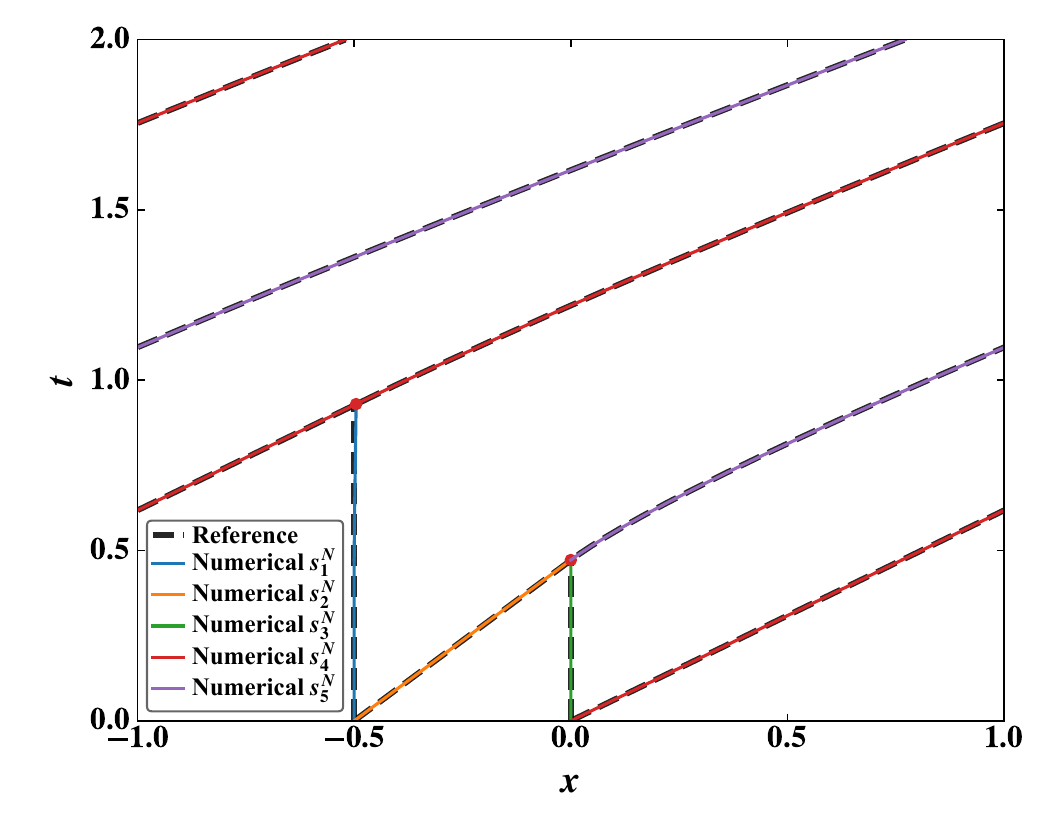}
			\end{minipage}%
		}
		\caption{Case~\thesubsection{}a. Buckley--Leverett square wave. Red dots mark numerical collisions.}
		\label{fig:bl_hat}
	\end{figure}

	The right panel of Figure~\ref{fig:bl_hat} shows the two collisions.
	At $T_1^*$, $s_2^N$ reaches $s_3^N$. The $Q=1$ plateau disappears
	and the outgoing shock $s_5^N$ enters the second rarefaction.
	At $T_2^*$, $s_4^N$ reaches the periodic image of $s_1^N$.
	The $Q=0$ plateau then disappears, leaving two rarefaction regions
	separated by $s_4^N$ and $s_5^N$.
	
	For the semi-analytical reference solution, we solve the two initial
	Riemann problems and use the characteristic construction
	in~\cite[pp.~2254--2255]{andreianov2017attainable}
	to trace each sonic shock through the adjacent rarefaction fan.
	The numerical and reference profiles nearly coincide, with the largest
	pointwise errors confined to narrow intervals between the numerical
	and exact shock positions
	(Figure~\ref{fig:bl_hat}, left and middle).
	Table~\ref{tab:bl_hat_errors} reports $E_1(t)$ and $E_2(t)$ for cell averages
	on $20{,}000$ uniform cells and the timing errors relative to the exact collision times.
	Using $4001$ equally spaced times on each common interval of existence,
	we obtain $E_2^s=2.41\times10^{-6}$, $E_4^s=5.98\times10^{-4}$, and $E_5^s=6.87\times10^{-4}$.
	With $128$ Gauss--Legendre nodes per subdomain, the maximum continuous
	mass error over all three stages is $E_{\infty,\mathrm{c}}^B=3.90\times10^{-11}$.
	
	\begin{table}[htb!]
		\centering
		\caption{Case~\thesubsection{}a. Solution errors and collision timing errors.}
		\label{tab:bl_hat_errors}
		\small
		\setlength{\tabcolsep}{6pt}
		\begin{tabular*}{0.70\linewidth}{@{\extracolsep{\fill}\hspace{\tabcolsep}}lrr}
			\toprule
			$t$ & $E_1(t)$ & $E_2(t)$ \\
			\midrule
			$0.3$ & $1.17\times10^{-5}$ & $1.48\times10^{-4}$ \\
			$1$   & $6.32\times10^{-4}$ & $7.11\times10^{-3}$ \\
			$2$   & $8.45\times10^{-4}$ & $6.33\times10^{-3}$ \\
		\end{tabular*}\par\nointerlineskip
		\begin{tabular*}{0.70\linewidth}{@{\extracolsep{\fill}\hspace{\tabcolsep}}lrrrr}
			\midrule
			Collision & $T^*$ & $T_{\mathrm{ref}}^*$ & $e_{T^*}$ & $e_{T^*,\mathrm{rel}}$ \\
			\midrule
			First ($s_2^N$ with $s_3^N$)  & $0.472133354$ & $0.472135955$ & $2.60\times10^{-6}$ & $5.51\times10^{-6}$ \\
			Second ($s_4^N$ with $s_1^N$) & $0.929899393$ & $0.927050983$ & $2.85\times10^{-3}$ & $3.07\times10^{-3}$ \\
			\bottomrule
		\end{tabular*}
	\end{table}
	
	\subsubsection*{Case~\thesubsection{}b. Smooth periodic initial data}
	
	Starting from smooth initial data, we examine whether a single interface velocity law can capture the formation and subsequent merger of a rising and a falling shock without prescribing their formation times.
	We take
	\[
	Q(x,0)=0.5+0.4\cos(\pi x)+0.1\sin(3\pi x),\qquad Q(-1,t)=Q(1,t).
	\]
	We initialize $s_1^N$ and $s_2^N$ in the compression intervals containing the leftmost and rightmost negative local minima of $\partial_x f'(Q(x,0))$, respectively.
	Throughout the entire computation, we use the velocity law $\dot{s}_\ell^N=\mathcal{V}(Q_\ell^{N,-},Q_\ell^{N,+})$ in~\eqref{eq:unified_interface_speed} for every interface, without imposing sonic-tangency or trace-continuity constraints or changing the interface equation at shock formation.
	
\begin{figure}[htb!]
		\centering
		\makebox[\linewidth][c]{%
			\begin{minipage}[t]{0.327\linewidth}\centering
				\strut Solution profiles\par
				\includegraphics[width=\linewidth]{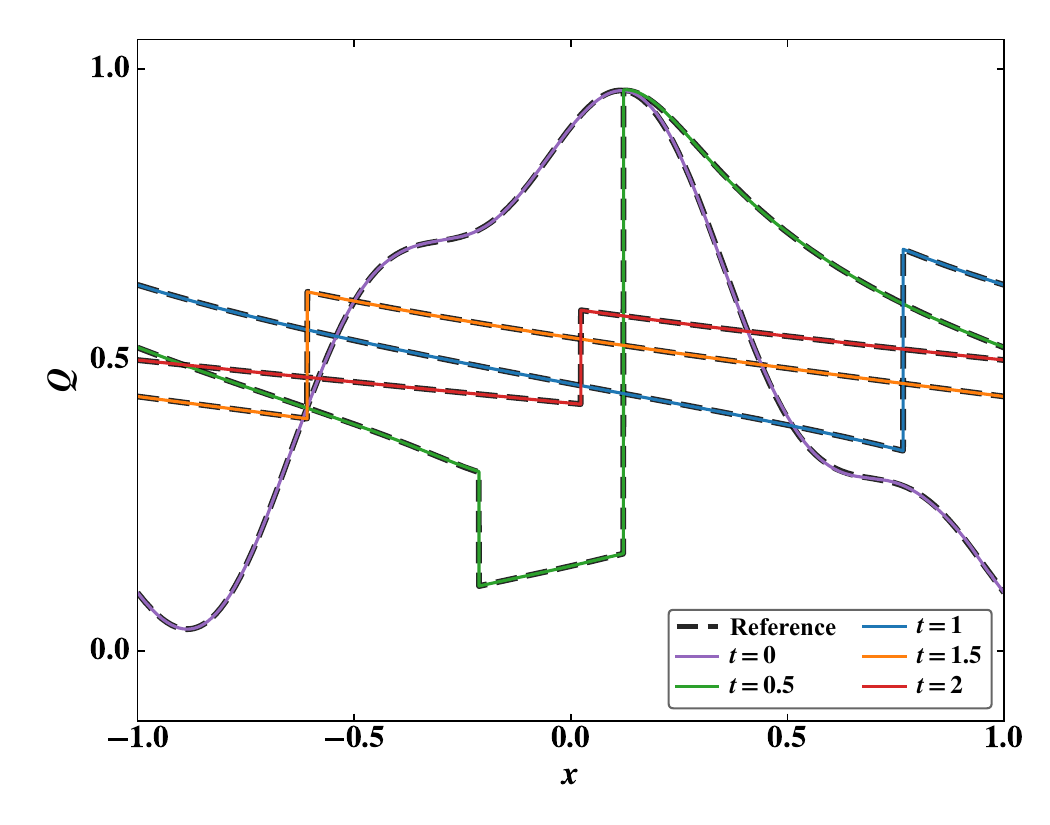}
			\end{minipage}\hfill%
			\begin{minipage}[t]{0.327\linewidth}\centering
				\strut Pointwise error\par
				\includegraphics[width=\linewidth]{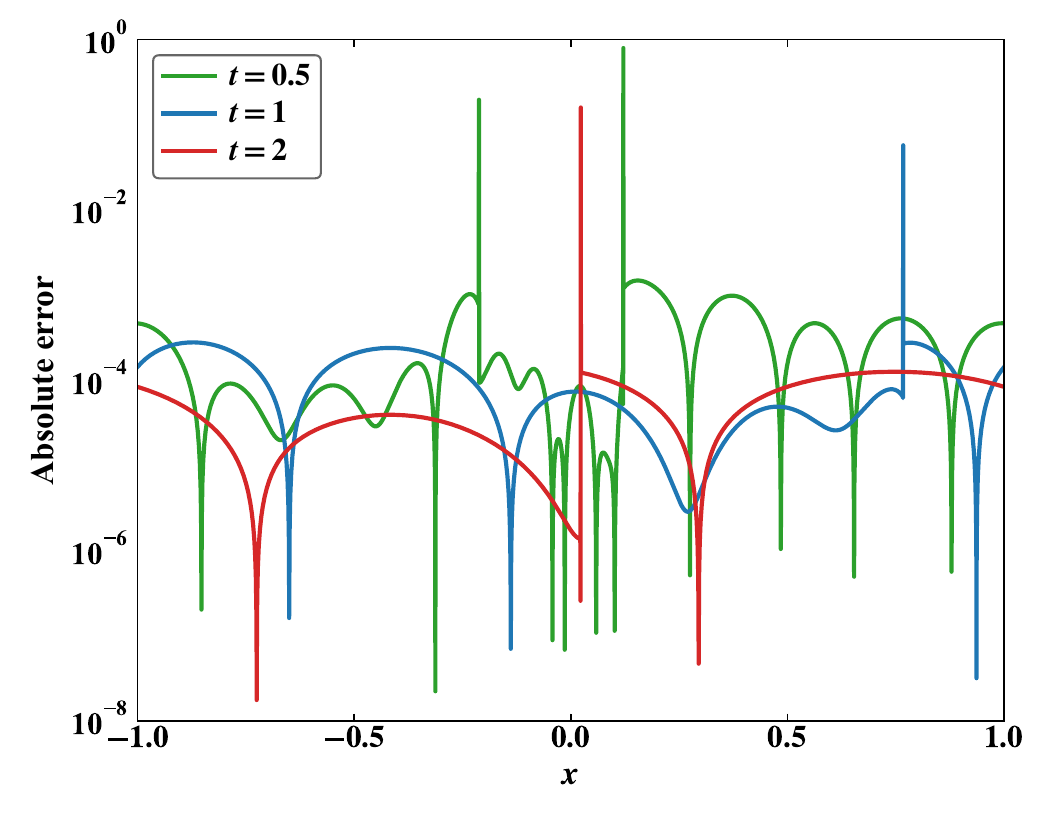}
			\end{minipage}\hfill%
			\begin{minipage}[t]{0.327\linewidth}\centering
				\strut Interface trajectories\par
				\includegraphics[width=\linewidth]{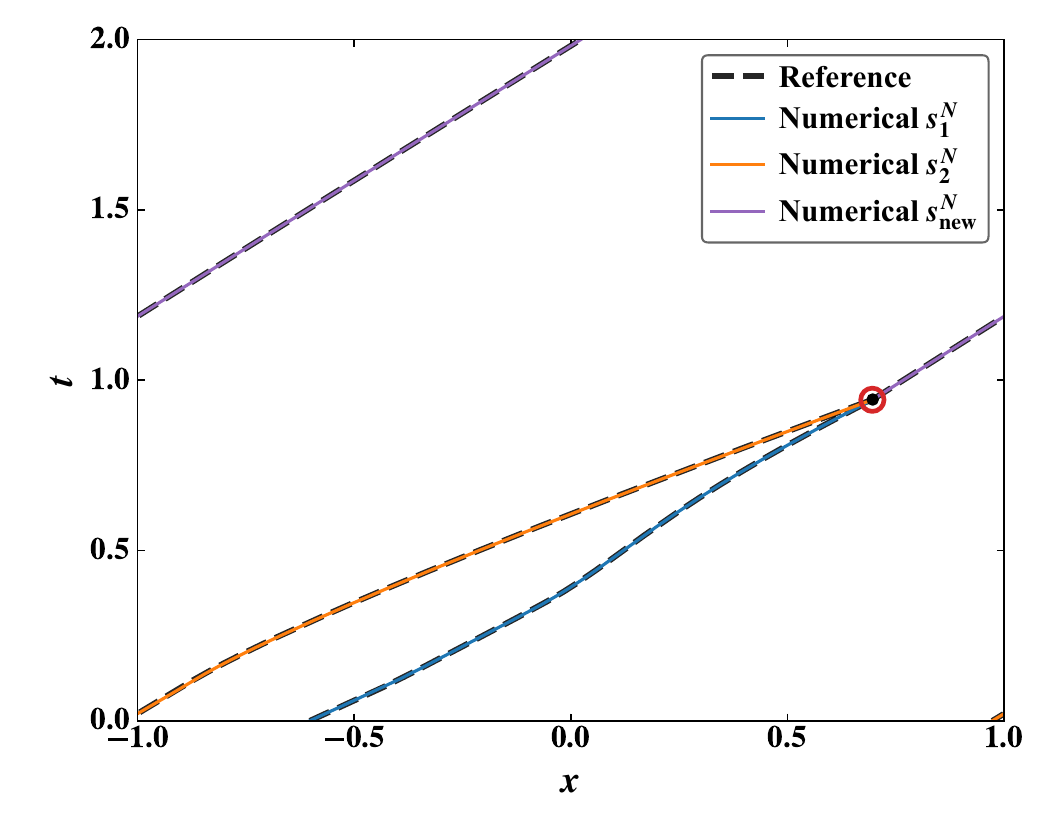}
			\end{minipage}%
		}
		\caption{Case~\thesubsection{}b. Smooth Buckley--Leverett data. The red circle marks the AMI-RFM collision and the black dot the extrapolated WENO-Z collision.}
		\label{fig:bl_smooth_results}
	\end{figure}

	Figure~\ref{fig:bl_smooth_results} compares the numerical and WENO-Z reference profiles at $t=0,0.5,1,1.5,2$ and displays the pointwise absolute errors for $t=0.5,1,2$.
	By $t=0.5$, the two interfaces have developed into a rising and a falling shock.
	We compare cell averages on the $20{,}000$ WENO-Z cells, splitting each cell at any numerical interface before integration.
	At $t=0.5$, we obtain $E_1=4.46\times10^{-4}$, $E_2=8.92\times10^{-3}$, and $E_{2,\mathrm{rel}}=1.62\times10^{-2}$.
	The shocks merge into $s_{\mathrm{new}}^N$ at $(x,T^*)\approx(0.69586,0.94255)$.
	Extrapolating the separation of the WENO-Z shocks to zero gives $(x_{\mathrm{ref}},T_{\mathrm{ref}}^*)\approx(0.69696,0.94346)$.
	The collision position differs by $1.11\times10^{-3}$ and $e_{T^*}=9.10\times10^{-4}$.
	At $t=1$, we obtain $E_1=1.13\times10^{-4}$, $E_2=5.95\times10^{-4}$, and $E_{2,\mathrm{rel}}=1.17\times10^{-3}$.
	At $t=2$, these errors are $7.59\times10^{-5}$, $1.58\times10^{-3}$, and $3.16\times10^{-3}$, respectively.
	
	With $4001$ equally spaced times on each common interval of existence, we obtain
	$E_1^s=1.97\times10^{-3}$, $E_2^s=3.06\times10^{-3}$, and $E_{\mathrm{new}}^s=2.56\times10^{-4}$.
	We compare the incoming trajectories up to $\min\{T^*,T_{\mathrm{ref}}^*\}$ and the outgoing trajectory from $\max\{T^*,T_{\mathrm{ref}}^*\}$ onward.
	With $64$ Gauss nodes per subdomain, the maximum continuous mass error over $[0,2]$ is $E_{\infty,\mathrm{c}}^B=1.94\times10^{-12}$.
	
	For the smooth initial data, increasing $n_q$ from $10$ to $20$ reduces $E_{2,\mathrm{rel},\mathrm{c}}^B$ from $2.81\times10^{-5}$ to $2.75\times10^{-14}$ (Figure~\ref{fig:burgers_mass_refinement}).
	For the square wave, $E_{2,\mathrm{rel},\mathrm{c}}^B$ is already $3.00\times10^{-11}$ at $n_q=10$ and remains of order $10^{-11}$ under further refinement.
	
	\subsection{Nonlocal Lighthill--Whitham--Richards equation}
	\label{sec:nonlocal_lwr}
	
	This example examines the behavior of generalized moving interfaces in the absence of shocks.
	We assess how accurately the interfaces follow the reference characteristics and how closely the two density traces agree across each interface when continuity is not explicitly imposed.
	On the periodic interval $[0,1)$, we solve the nonlocal LWR equation
	\[
	\partial_t Q+\partial_x\!\left[Q(1-R)\right]=0, \qquad
	R(x,t)=\int_0^\eta \frac{2z}{\eta^2}\,Q(x+z,t)\,\mathrm{d}z,
	\qquad \eta=0.05.
	\]
	For the initial perturbation in~\cite{chalons2018nonlocal},
	\[
	Q(x,0)=0.35-(x-0.5)\exp\!\left[-2000(x-0.5)^2\right],\qquad Q(0,t)=Q(1,t),
	\]
	the reference solution develops a train of narrow peaks without forming a shock up to $T=0.35$.
	
	Since the downstream average $R$ is continuous across a density jump, the flux on both sides has the same linear form $q\mapsto q[1-R(s(t),t)]$.
	The consistent velocity law~\eqref{eq:unified_interface_speed} gives $1-R(s(t),t)$ for both the Rankine--Hugoniot speed at a jump and the characteristic speed in a smooth region.
	Writing $R^N$ for the downstream average of $Q^N$, we solve jointly for the density and the interface trajectories with the sole interface condition
	\[
	\dot{s}_\ell^N(t)=1-R^N\bigl(s_\ell^N(t),t\bigr).
	\]
	We impose no matching conditions on $Q^N$ or $\partial_x Q^N$.
	The common mass correction $C(t)$ leaves the difference between the two density traces unchanged.
	
	To cover both steep and nearly uniform regions, we set $s_\ell^N(0)=(\ell-1)/32$, $\ell=1,\ldots,32$.
	We integrate the sinusoidal features analytically in $R^N$ and use $24$ Gauss--Legendre nodes per subdomain for $C(t)$.
	
\begin{figure}[htb!]
		\centering
		\begin{minipage}[t]{0.327\linewidth}\centering
			\strut Solution profiles\par
			\includegraphics[width=\linewidth]{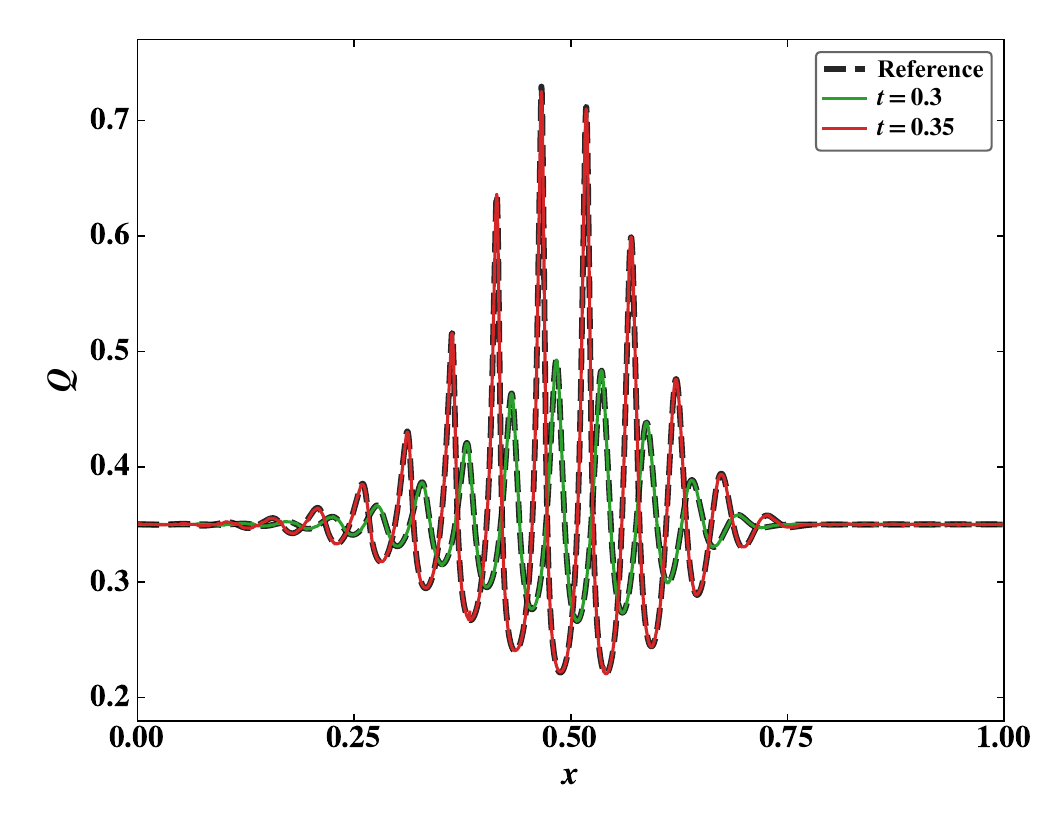}
		\end{minipage}\hfill%
		\begin{minipage}[t]{0.327\linewidth}\centering
			\strut Pointwise error\par
			\includegraphics[width=\linewidth]{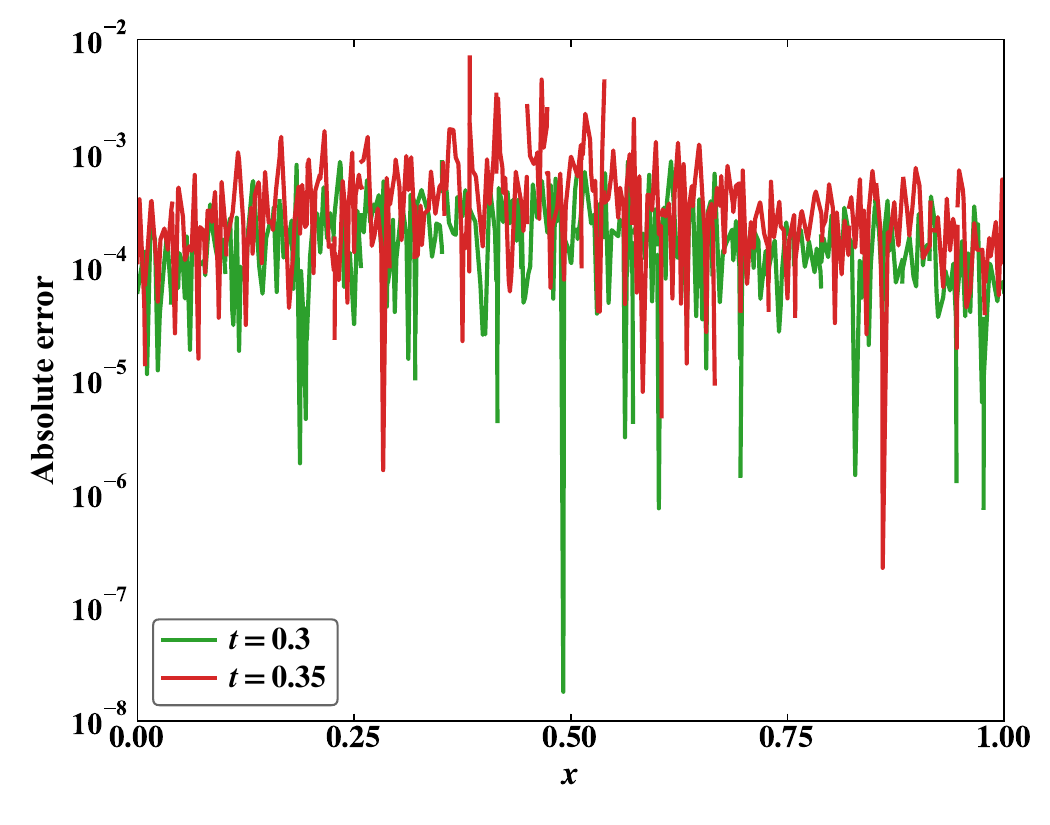}
		\end{minipage}\hfill%
		\begin{minipage}[t]{0.327\linewidth}\centering
			\strut Interface trajectories\par
			\includegraphics[width=\linewidth]{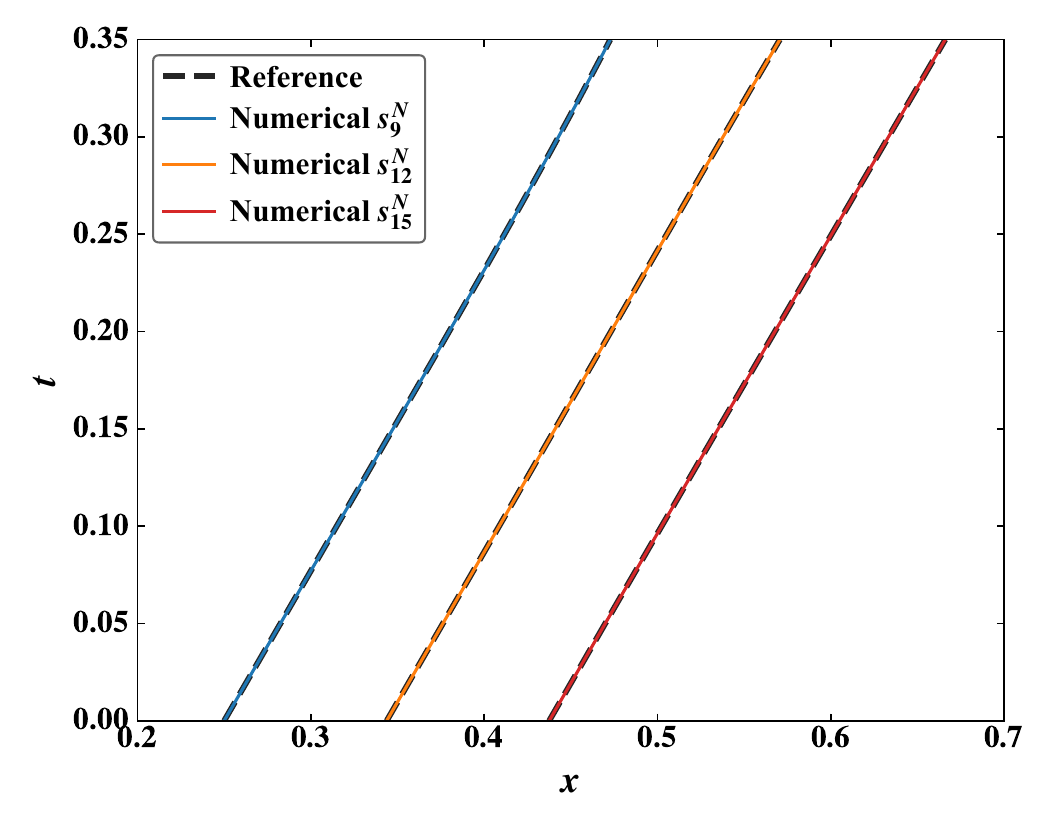}
		\end{minipage}
		\caption{Nonlocal LWR equation. The reference density and characteristics come from WENO-Z.}
		\label{fig:lwr_test1b_results}
	\end{figure}

	We compare cell averages on the $10{,}000$-cell WENO-Z mesh, splitting cells at numerical interfaces before integration.
	For pointwise comparisons, we reconstruct the reference density from five neighboring cell averages using a centered quartic polynomial.
	To obtain $s_{\ell,\mathrm{ref}}=X_\ell$, we independently integrate $\dot X_\ell=1-R_{\mathrm{ref}}(X_\ell,t)$ from $X_\ell(0)=s_\ell^N(0)$ using the WENO-Z velocity field and the same third-order Runge--Kutta scheme.
	Figure~\ref{fig:lwr_test1b_results} compares $s_9^N$, $s_{12}^N$, and $s_{15}^N$ with characteristics from the same initial positions. Sampling at $4001$ equally spaced times on $[0,0.35]$, we obtain $\max_{1\leq\ell\leq32} E_\ell^s=5.12\times10^{-5}$.
	With no continuity constraint on $Q^N$, the maximum absolute difference between the two density traces over the same $32$ interfaces and $4001$ sample times is $5.34\times10^{-3}$.
	
	As the peaks steepen from $t=0.30$ to $0.35$, the relative cell-average error $E_{2,\mathrm{rel}}$ increases from $6.16\times10^{-4}$ to $1.39\times10^{-3}$.
	At $T=0.35$, the numerical and reference maxima occur in the same cell, with densities $0.72517$ and $0.72951$, respectively.
	At a minimum peak prominence of $10^{-3}$, we count $20$ peaks in the numerical cell averages and $14$ in the reference profile.
	
	\FloatBarrier
	\subsection{One-dimensional Euler equations}
	\label{sec:exp_euler}
	
	We use the Sod and Lax problems to assess how accurately AMI-RFM tracks rarefaction edges, contact discontinuities, and shocks while enforcing the global balances of mass, momentum, and total energy.
	The Lax problem also tests how well the method resolves a larger density jump across the contact.
	In the Shu--Osher problem, we examine whether AMI-RFM resolves the closely spaced density peaks behind a strong shock.
	
	We consider the one-dimensional compressible Euler equations on $\Omega=(x_a,x_b)$,
	\begin{equation}
		\partial_t\mathbf{U}+\partial_x\mathbf{F}(\mathbf{U})=\mathbf{0},
		\qquad
		\mathbf{U}=
		\begin{pmatrix}
			\rho\\
			\rho u\\
			E
		\end{pmatrix},
		\qquad
		\mathbf{F}(\mathbf{U})=
		\begin{pmatrix}
			\rho u\\
			\rho u^2+p\\
			u(E+p)
		\end{pmatrix},
		\label{eq:euler1d}
	\end{equation}
	where $\rho$, $u$, and $p$ denote density, velocity, and pressure, respectively, and $E=p/(\gamma-1)+\tfrac12\rho u^2$ is the total energy density for an ideal gas with adiabatic index $\gamma=1.4$.
	
	On each moving subdomain $\Omega_k^N(t)$, let $\mathbf W_k^N=(\rho_k^N,u_k^N,p_k^N)^\top$ denote the numerical primitive state. We evaluate the conservative residual $\partial_t\mathbf U(\mathbf W_k^N)+\partial_x\mathbf F(\mathbf U(\mathbf W_k^N))$.
	At a shock we impose the vector Rankine--Hugoniot condition $\dot s_\ell^N(\mathbf U^- -\mathbf U^+)=\mathbf F^- -\mathbf F^+$ on the numerical traces.
	At a contact discontinuity, velocity and pressure are continuous and $\dot s_\ell^N=(u^-+u^+)/2$.
	At the edges of a centered $1$- or $3$-rarefaction, all three primitive variables are continuous and $\dot s_\ell^N=u\mp c$, respectively, where $c=\sqrt{\gamma p/\rho}$.
	
	\paragraph{Global balances for the Sod and Lax problems.}
	No wave reaches either boundary by $T=0.2$ for Sod or $T=0.16$ for Lax.
	Over these intervals the boundary fluxes remain at their initial values $\mathbf F_L$ and $\mathbf F_R$.
	Integrating~\eqref{eq:euler1d} therefore determines the target mass, momentum, and total energy independently of the unknown solution,
	\begin{equation}
		\mathbf B_{\mathrm{tar}}(t)
		:=(M_{\mathrm{tar}},P_{\mathrm{tar}},\mathcal E_{\mathrm{tar}})^\top
		=\int_\Omega \mathbf U(x,0)\,\mathrm{d}x+t(\mathbf F_L-\mathbf F_R).
		\label{eq:euler_targets}
	\end{equation}
	With $\mathcal Q^t[v]=\sum_{k=1}^5\mathcal Q_k^t[v_k]$, we extend~\eqref{eq:discrete_mass_correction} to all five branches by setting
	$\mathbf W_k^N=(\widetilde\rho_k,\widetilde u_k,\widetilde p_k)^\top+\mathbf C(t)$, where $\mathbf C(t)=(C_\rho,C_u,C_p)^\top$ is given by
	\begin{equation}
		\begin{aligned}
			C_\rho &= \frac{M_{\mathrm{tar}}-\mathcal Q^t[\widetilde\rho]}{|\Omega|},
			\qquad C_u = \frac{P_{\mathrm{tar}}-\mathcal Q^t[\rho^N\widetilde u]}{M_{\mathrm{tar}}},\\
			C_p &= \frac{(\gamma-1)\bigl(\mathcal E_{\mathrm{tar}}-\tfrac12\mathcal Q^t[\rho^N(u^N)^2]\bigr)
				-\mathcal Q^t[\widetilde p]}{|\Omega|}.
		\end{aligned}
		\label{eq:euler_common_correction}
	\end{equation}
	With the same quadrature rule, the corrected states satisfy $\mathcal Q^t[\mathbf U(\mathbf W^N)]=\mathbf B_{\mathrm{tar}}(t)$.
	
	\paragraph{Boundary conditions and discretization.}
	Let $S=p/\rho^\gamma$, and use subscripts $a,b$ for the numerical boundary traces and $L,R$ for the initial exterior states.
	At each subsonic boundary, one acoustic characteristic enters the domain, with speed $u_a+c_a$ on the left and $u_b-c_b$ on the right. We impose
	\begin{align}
		u_a+\frac{2c_a}{\gamma-1}&=u_L+\frac{2c_L}{\gamma-1},
		&\max\{u_a,0\}\log(S_a/S_L)&=0, \label{eq:euler_bc_left}\\
		u_b-\frac{2c_b}{\gamma-1}&=u_R-\frac{2c_R}{\gamma-1},
		&\max\{-u_b,0\}\log(S_b/S_R)&=0. \label{eq:euler_bc_right}
	\end{align}
	The entropy relation supplies a second condition only at inflow ($u_a>0$ or $u_b<0$, respectively).
	At outflow or zero velocity, only the incoming acoustic condition remains.
	
	For both problems, the four interfaces $s_1^N,\ldots,s_4^N$ start at the initial jump $x_0$ and track the rarefaction head, rarefaction tail, contact discontinuity, and shock, respectively.
	The three primitive variables share $50$ sinusoidal features per subdomain with separate output coefficients.
	We use $20$ temporal features per interface and $20$ Gauss--Legendre nodes per subdomain in~\eqref{eq:euler_common_correction}.
	The collocation set consists of $1{,}000$ fixed space--time points, $100$ initial points on each side of $x_0$, and $100$ times shared by the interfaces and boundaries.
	
	Figure~\ref{fig:burgers_mass_refinement} uses these same fits and varies only the quadrature order in \eqref{eq:euler_common_correction}.
	At $n_q=10$, $12$, and $16$, all three errors $E_{2,\mathrm{rel},\mathrm{c}}^B$ evaluated over $2001$ equally spaced times are below $2\times10^{-15}$ in both cases.
	The time norm in the denominator accommodates the zero initial momentum in the Sod problem.
	
	\subsubsection*{Case~\thesubsection{}a. Sod problem}
	
\begin{figure}[htb!]
		\centering
		\makebox[\linewidth][c]{%
			\begin{minipage}[t]{0.327\linewidth}\centering
				\strut Density\par
				\includegraphics[width=\linewidth]{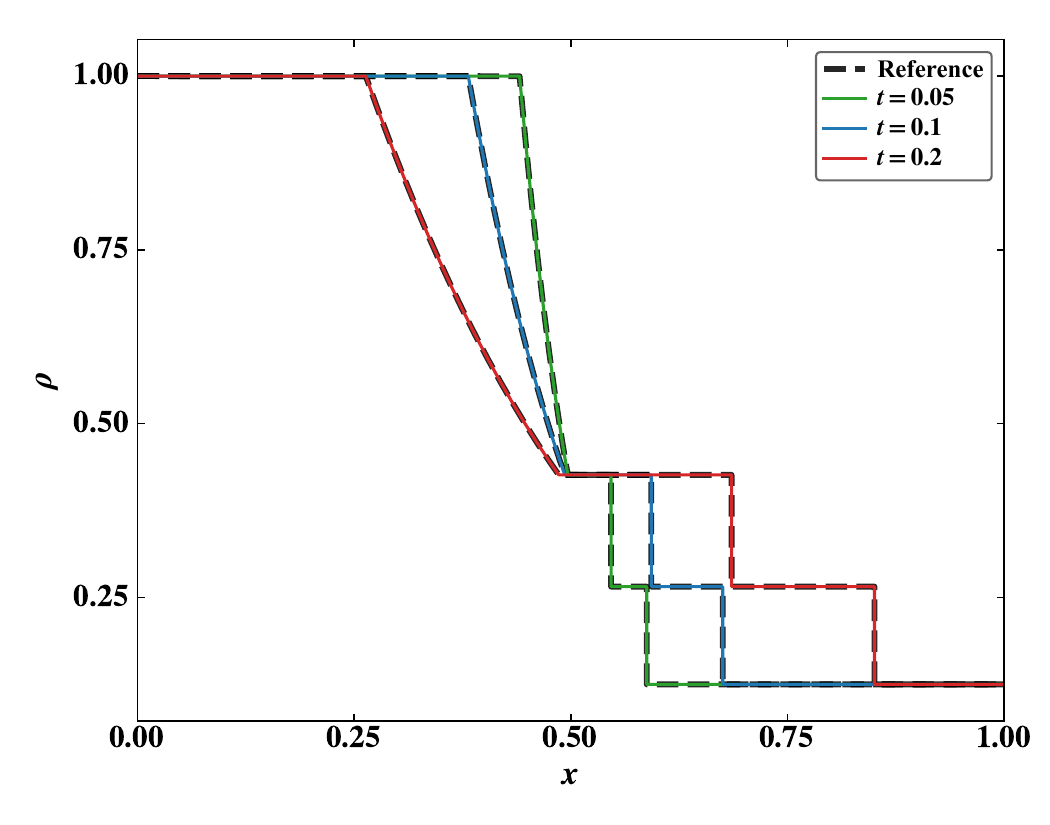}
			\end{minipage}\hfill%
			\begin{minipage}[t]{0.327\linewidth}\centering
				\strut Velocity\par
				\includegraphics[width=\linewidth]{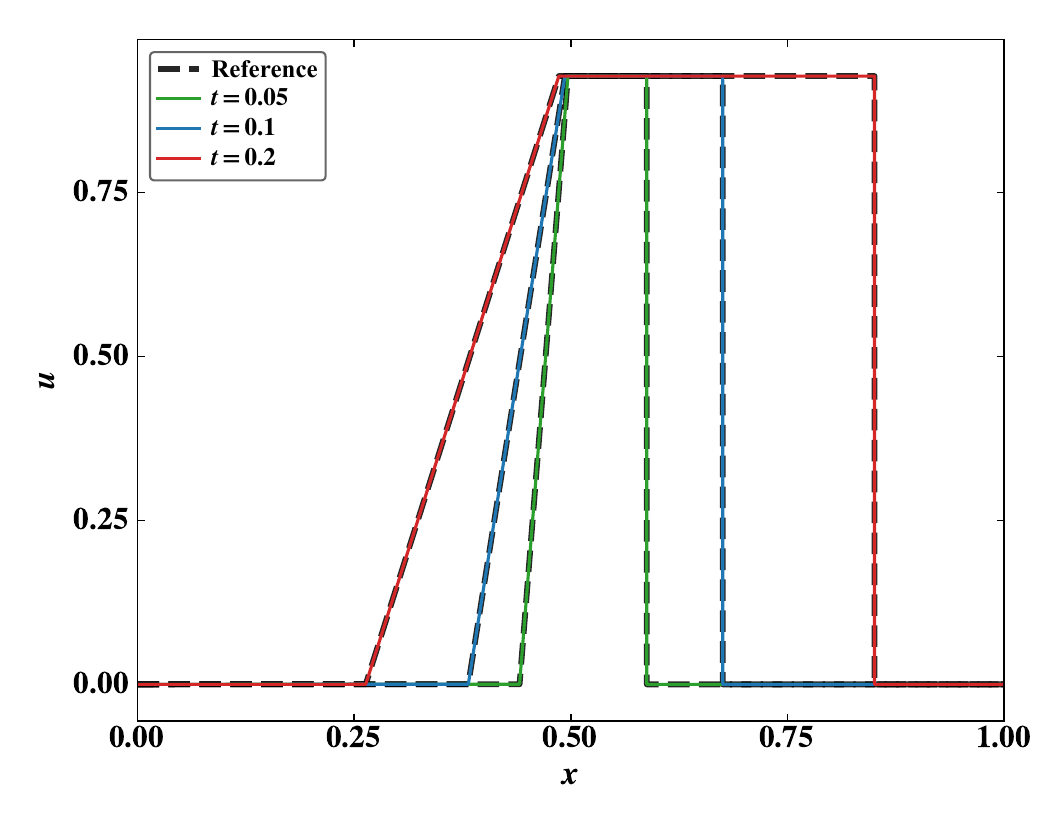}
			\end{minipage}\hfill%
			\begin{minipage}[t]{0.327\linewidth}\centering
				\strut Pressure\par
				\includegraphics[width=\linewidth]{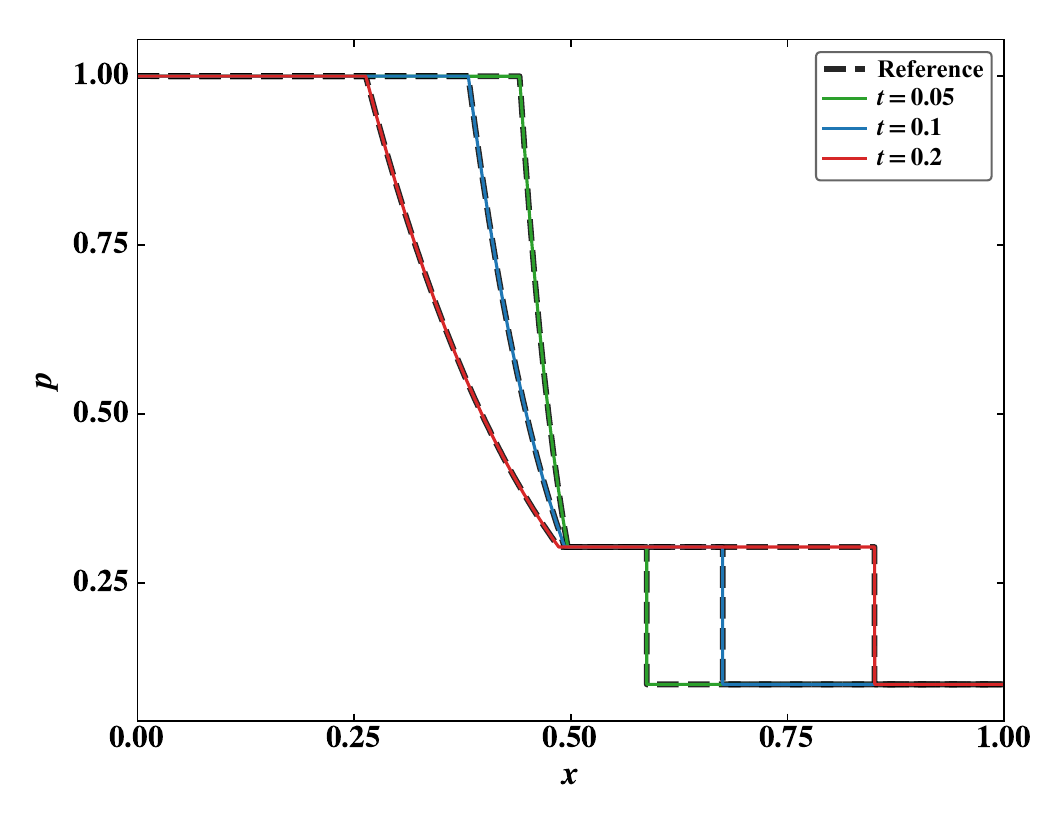}
			\end{minipage}%
		}
		\caption{Case~\thesubsection{}a. Numerical and exact solutions of the Sod problem.}
		\label{fig:SOD_profiles}
	\end{figure}

\begin{figure}[htb!]
		\centering
		\makebox[\linewidth][c]{%
			\begin{minipage}[t]{0.327\linewidth}\centering
				\strut Density\par
				\includegraphics[width=\linewidth]{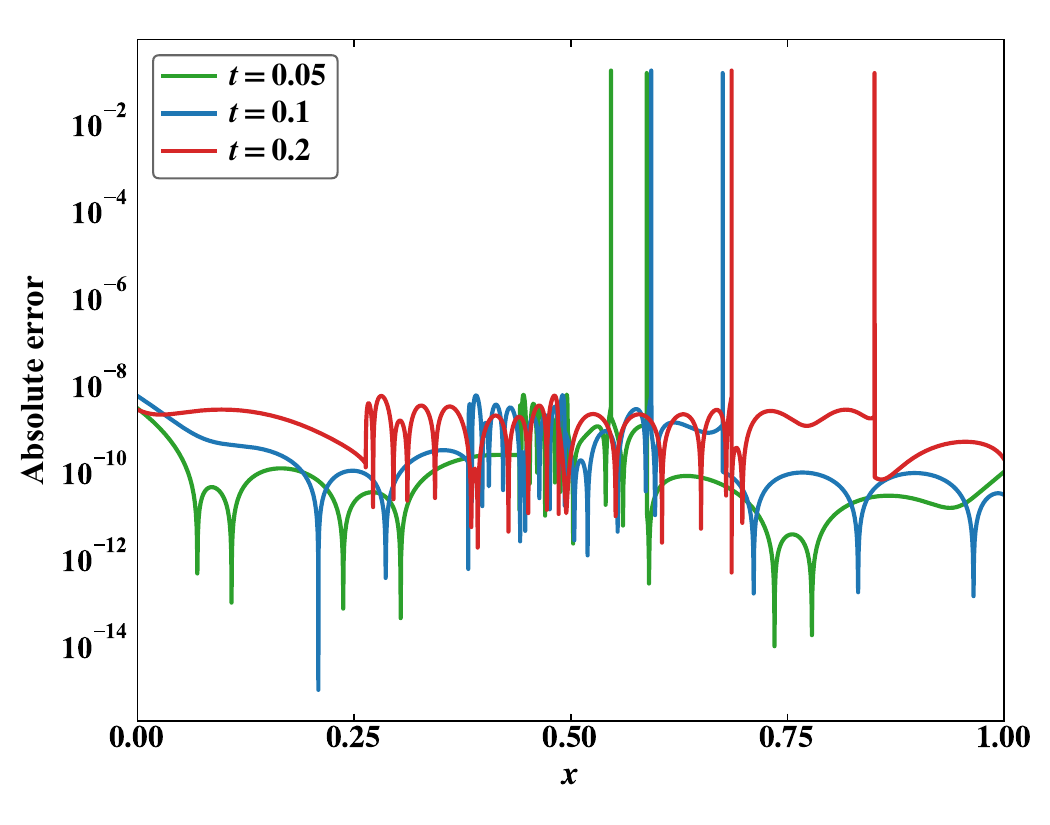}
			\end{minipage}\hfill%
			\begin{minipage}[t]{0.327\linewidth}\centering
				\strut Velocity\par
				\includegraphics[width=\linewidth]{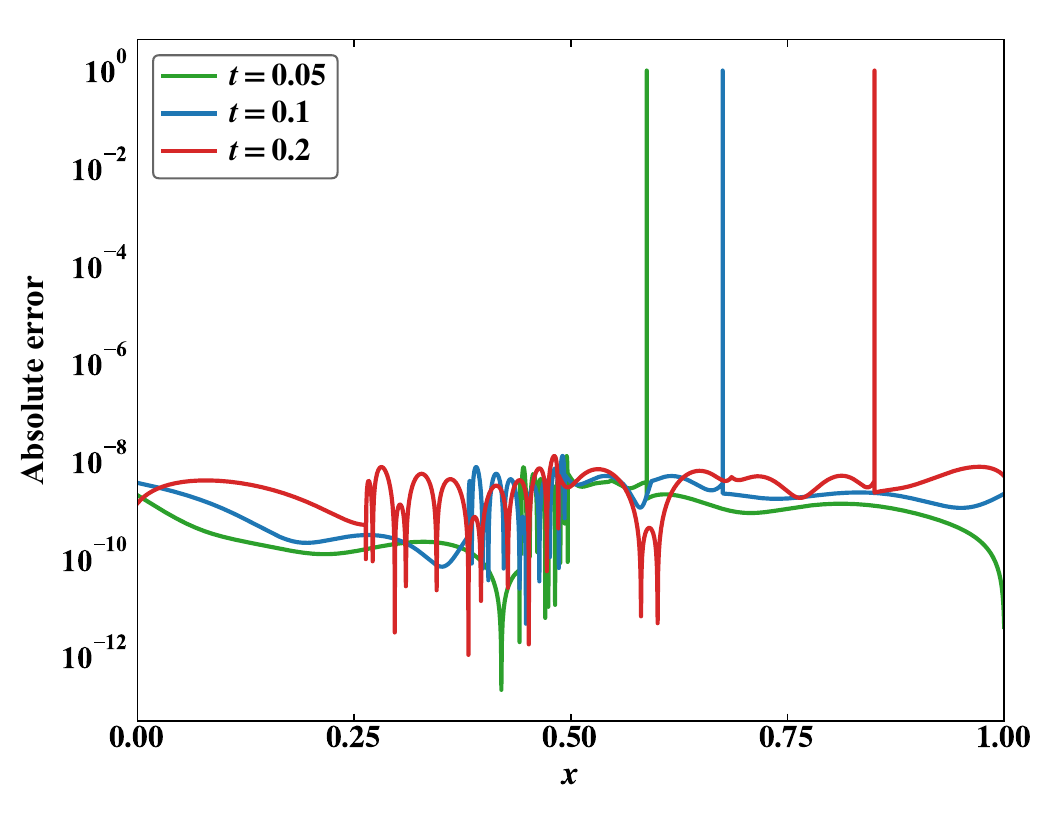}
			\end{minipage}\hfill%
			\begin{minipage}[t]{0.327\linewidth}\centering
				\strut Pressure\par
				\includegraphics[width=\linewidth]{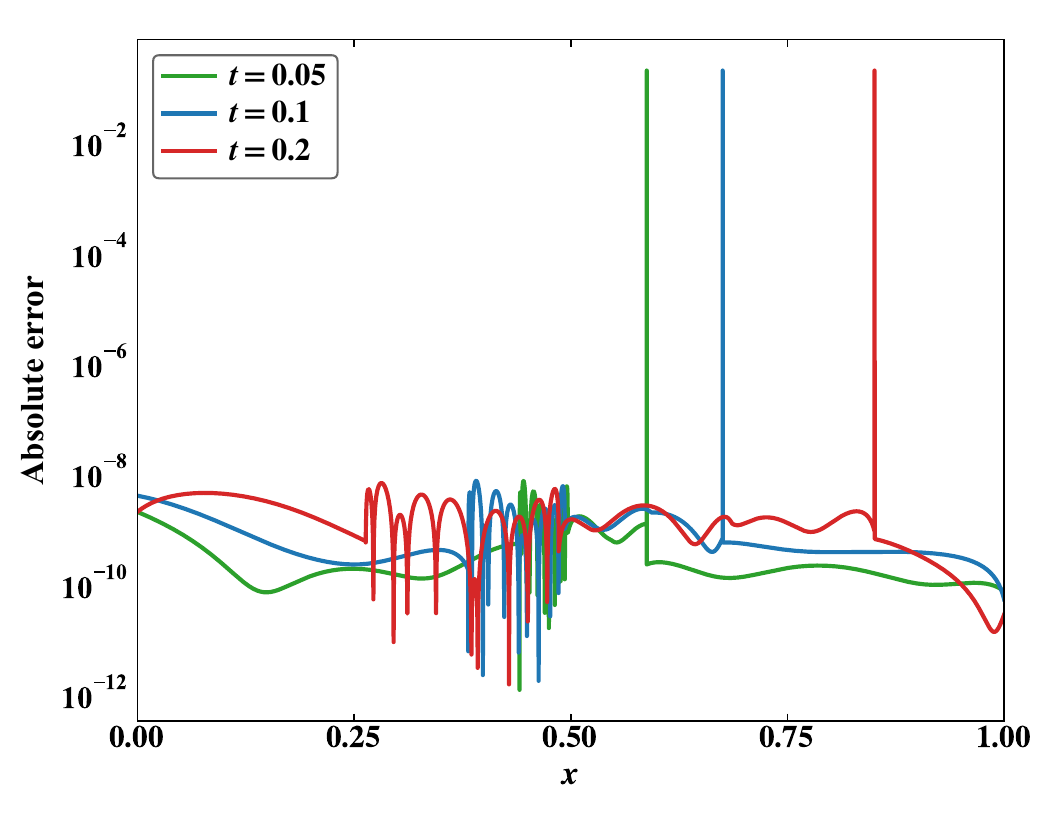}
			\end{minipage}%
		}
		\caption{Case~\thesubsection{}a. Pointwise absolute errors for the Sod problem.}
		\label{fig:SOD_error}
	\end{figure}

	For the Sod shock-tube benchmark~\cite{SOD1978} on $(x,t)\in(0,1)\times(0,0.2]$, the initial data are
	\begin{equation}
		(\rho,u,p)(x,0)=
		\begin{cases}
			(1,\;0,\;1), & x<0.5,\\
			(0.125,\;0,\;0.1), & x>0.5.
		\end{cases}
		\label{eq:sod_ic}
	\end{equation}
	Figures~\ref{fig:SOD_profiles} and~\ref{fig:SOD_error} compare the three primitive variables with the exact Riemann solution.
	For both Sod and Lax, we evaluate $E_1(t)$ and $E_2(t)$ by $240$-point Gauss--Legendre quadrature on each interval delimited by numerical and exact fronts.
	We sample the trajectories at $201$ equally spaced times.
	Among the three components, $E_1(0.2)$ is largest for velocity ($3.30\times10^{-9}$) (Table~\ref{tab:euler_errors}).
	The maximum position errors $E_\ell^s$ in Figure~\ref{fig:euler_trajectories} for the fan head, fan tail, contact, and shock are $3.26\times10^{-11}$, $5.49\times10^{-10}$, $7.84\times10^{-10}$, and $2.03\times10^{-10}$, respectively.
	
	\subsubsection*{Case~\thesubsection{}b. Lax problem}
	
\begin{figure}[htb!]
		\captionsetup{skip=4pt}
		\centering
		\makebox[\linewidth][c]{%
			\begin{minipage}[t]{0.327\linewidth}\centering
				\strut Density\par
				\includegraphics[width=\linewidth]{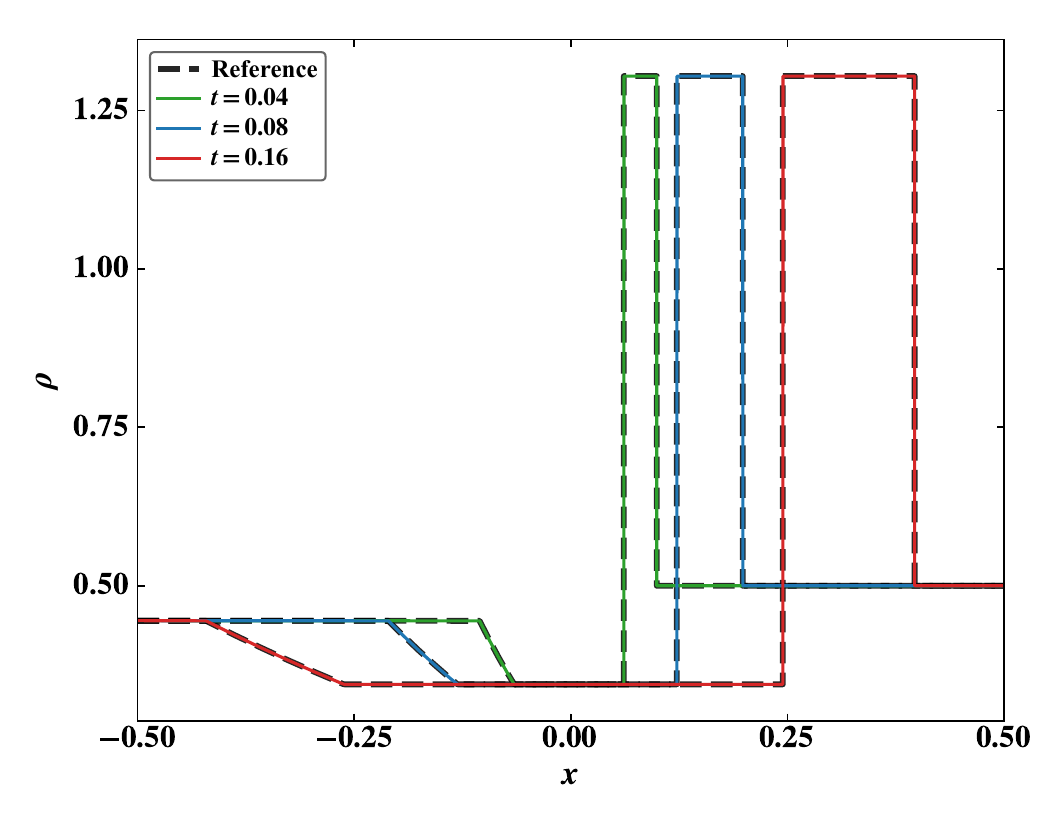}
			\end{minipage}\hfill%
			\begin{minipage}[t]{0.327\linewidth}\centering
				\strut Velocity\par
				\includegraphics[width=\linewidth]{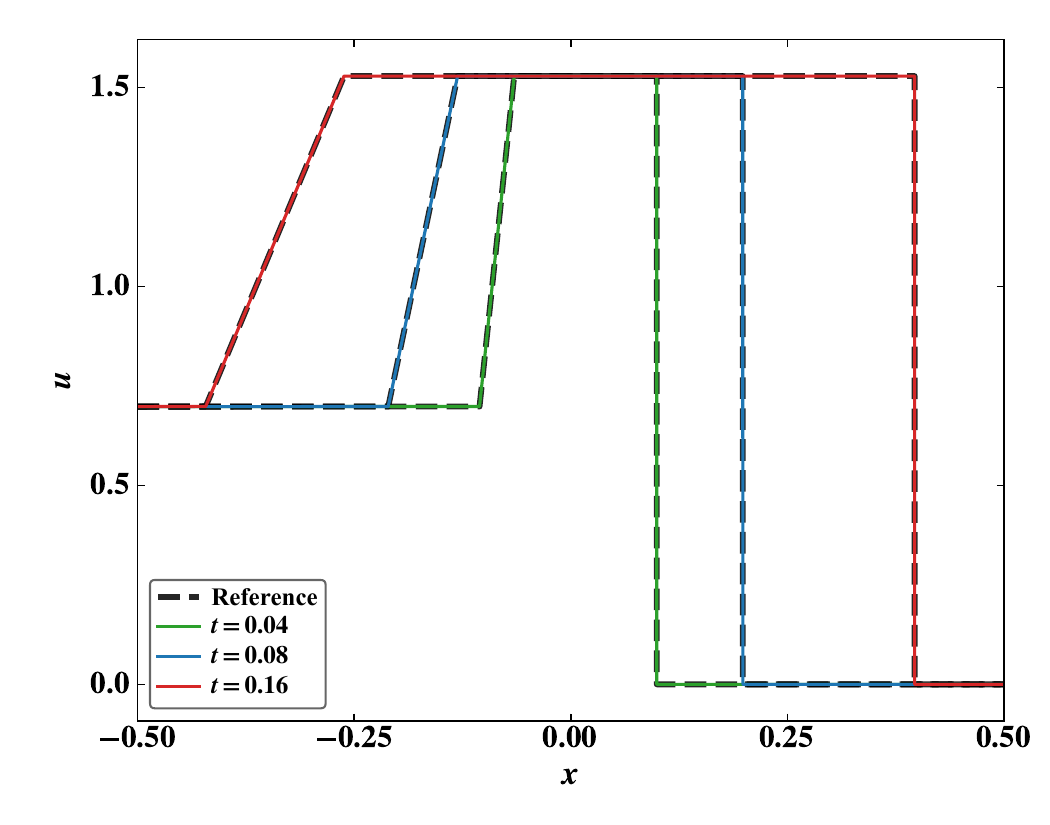}
			\end{minipage}\hfill%
			\begin{minipage}[t]{0.327\linewidth}\centering
				\strut Pressure\par
				\includegraphics[width=\linewidth]{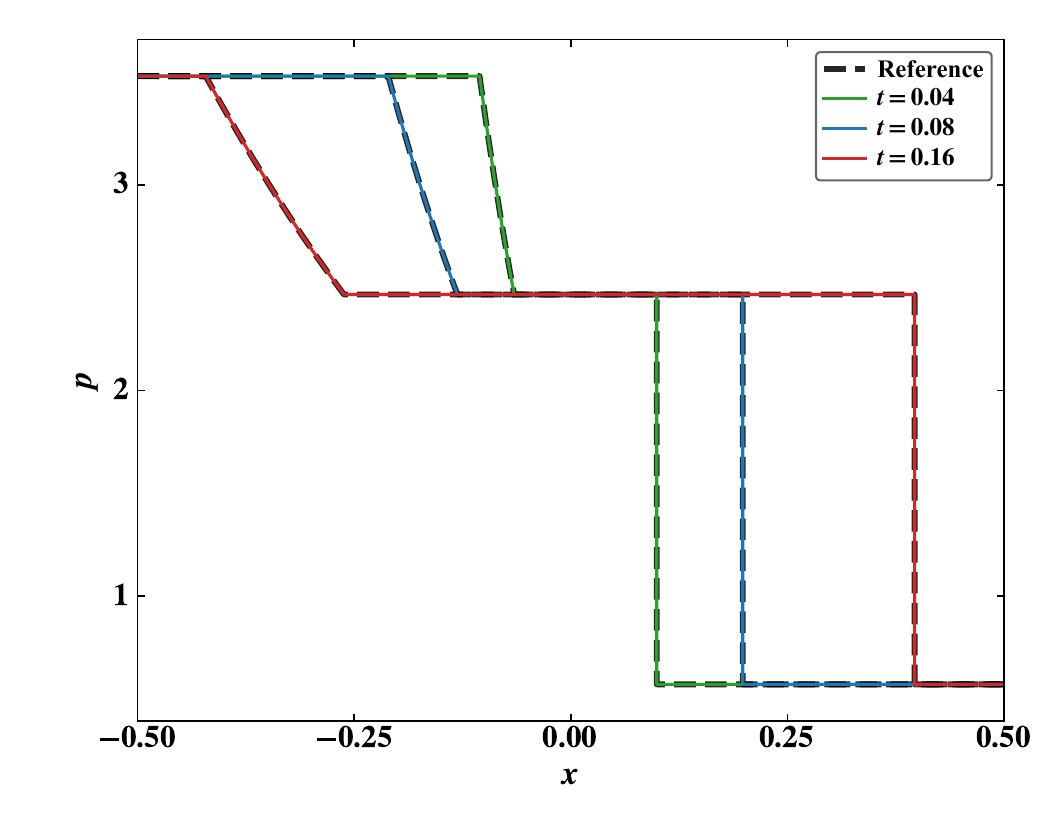}
			\end{minipage}%
		}
		\caption{Case~\thesubsection{}b. Numerical and exact solutions of the Lax problem.}
		\label{fig:LAX_profiles}
	\end{figure}

\begin{figure}[htb!]
		\captionsetup{skip=4pt}
		\centering
		\makebox[\linewidth][c]{%
			\begin{minipage}[t]{0.327\linewidth}\centering
				\strut Density\par
				\includegraphics[width=\linewidth]{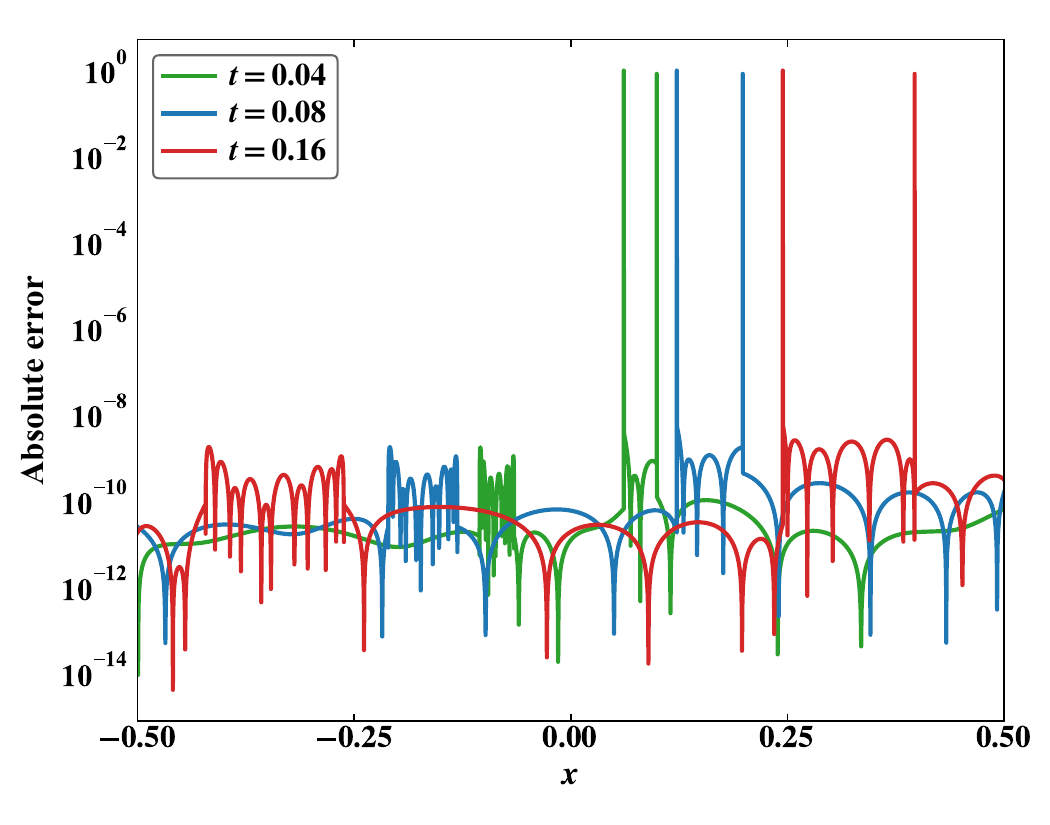}
			\end{minipage}\hfill%
			\begin{minipage}[t]{0.327\linewidth}\centering
				\strut Velocity\par
				\includegraphics[width=\linewidth]{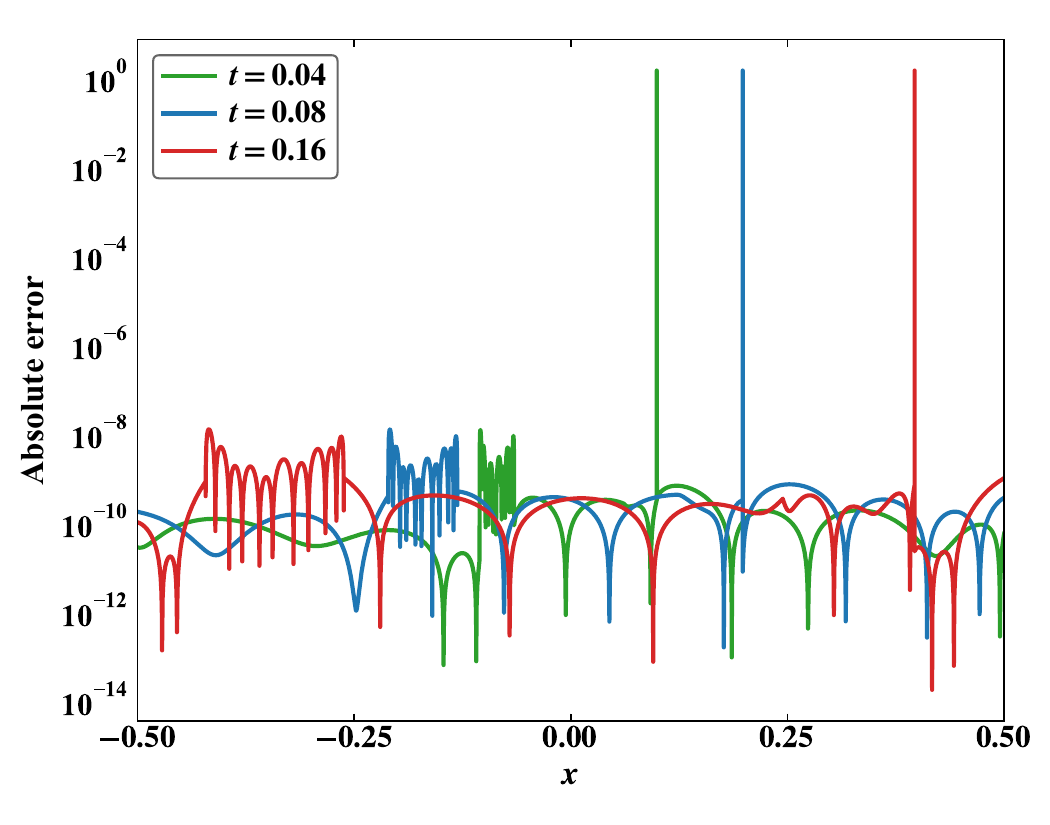}
			\end{minipage}\hfill%
			\begin{minipage}[t]{0.327\linewidth}\centering
				\strut Pressure\par
				\includegraphics[width=\linewidth]{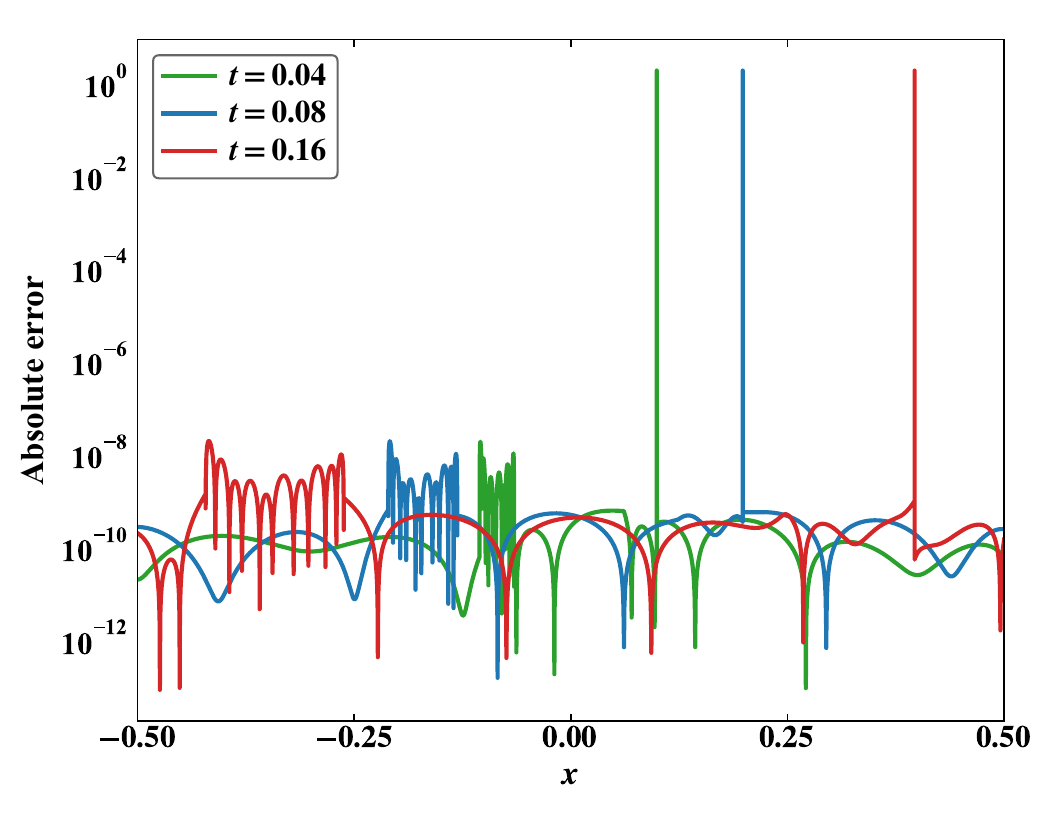}
			\end{minipage}%
		}
		\caption{Case~\thesubsection{}b. Pointwise absolute errors for the Lax problem.}
		\label{fig:LAX_error}
	\end{figure}

	For the Lax Riemann problem on $(x,t)\in(-0.5,0.5)\times(0,0.16]$, the initial data are
	\begin{equation}
		(\rho,u,p)(x,0)=
		\begin{cases}
			(0.445,\;0.698,\;3.528), & x<0,\\
			(0.5,\;0,\;0.571), & x>0.
		\end{cases}
		\label{eq:lax_ic}
	\end{equation}
	Figures~\ref{fig:LAX_profiles} and~\ref{fig:LAX_error} show the larger density jump at the contact and the associated error peaks.
	Among the three components, $E_1(0.16)$ is largest for pressure ($8.01\times10^{-10}$) (Table~\ref{tab:euler_errors}).
	For $\ell=1,\ldots,4$, the maximum position errors $E_\ell^s$ are $9.23\times10^{-11}$, $1.06\times10^{-10}$, $1.79\times10^{-11}$, and $3.21\times10^{-11}$ (Figure~\ref{fig:euler_trajectories}).
	
	\begingroup
	\setlength{\intextsep}{7pt plus 6pt minus 1pt}
	\begin{figure}[htb!]
		\captionsetup{skip=4pt}
		\centering
		\begin{minipage}[t]{0.247\linewidth}\centering
			\strut Sod trajectories\par
			\includegraphics[width=\linewidth]{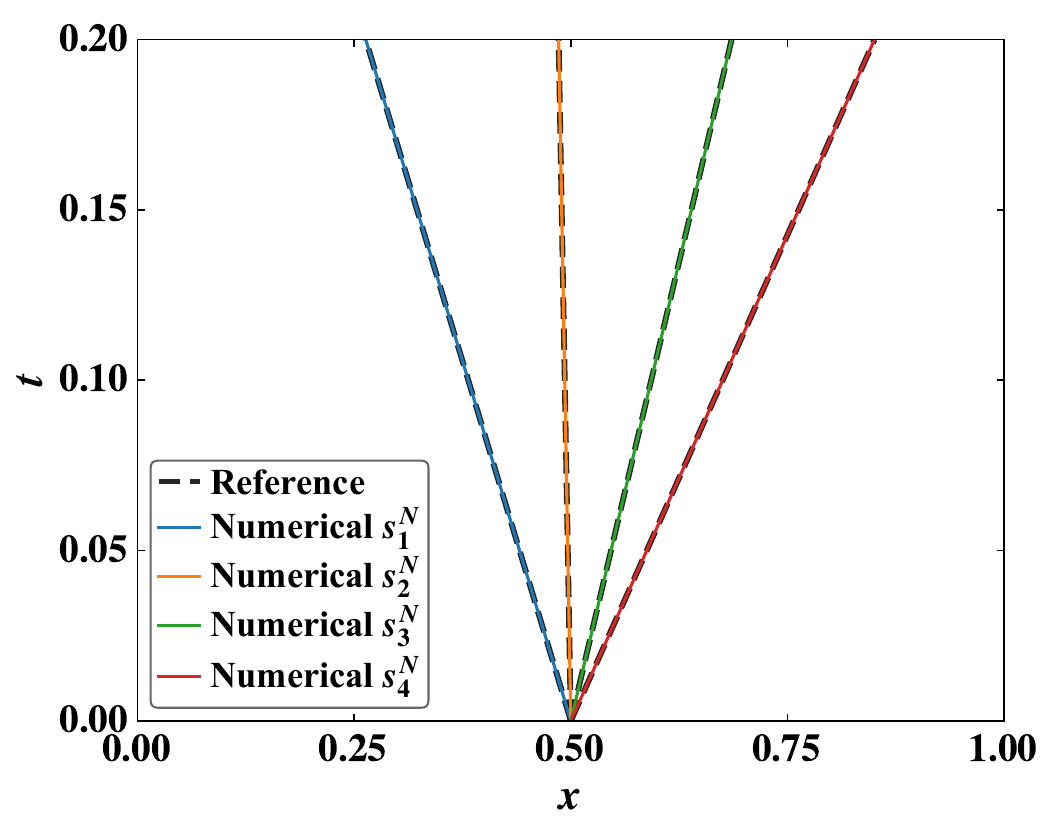}
		\end{minipage}\hfill%
		\begin{minipage}[t]{0.247\linewidth}\centering
			\strut Sod position errors\par
			\includegraphics[width=\linewidth]{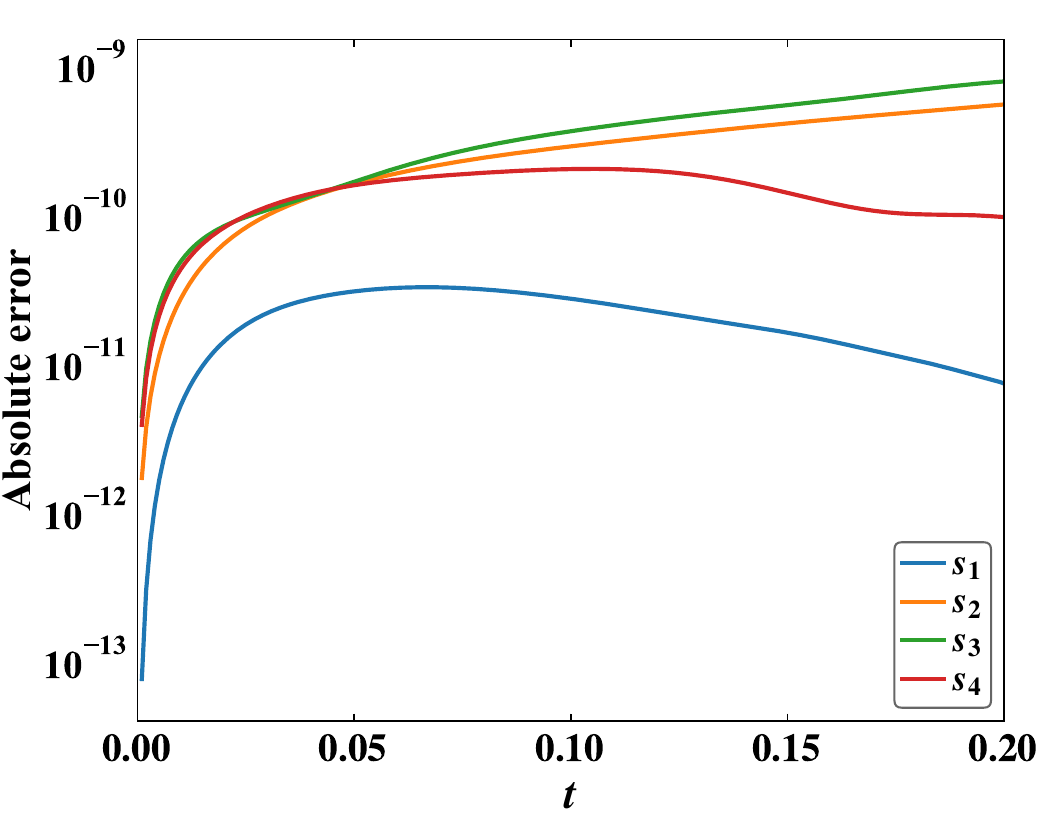}
		\end{minipage}\hfill%
		\begin{minipage}[t]{0.247\linewidth}\centering
			\strut Lax trajectories\par
			\includegraphics[width=\linewidth]{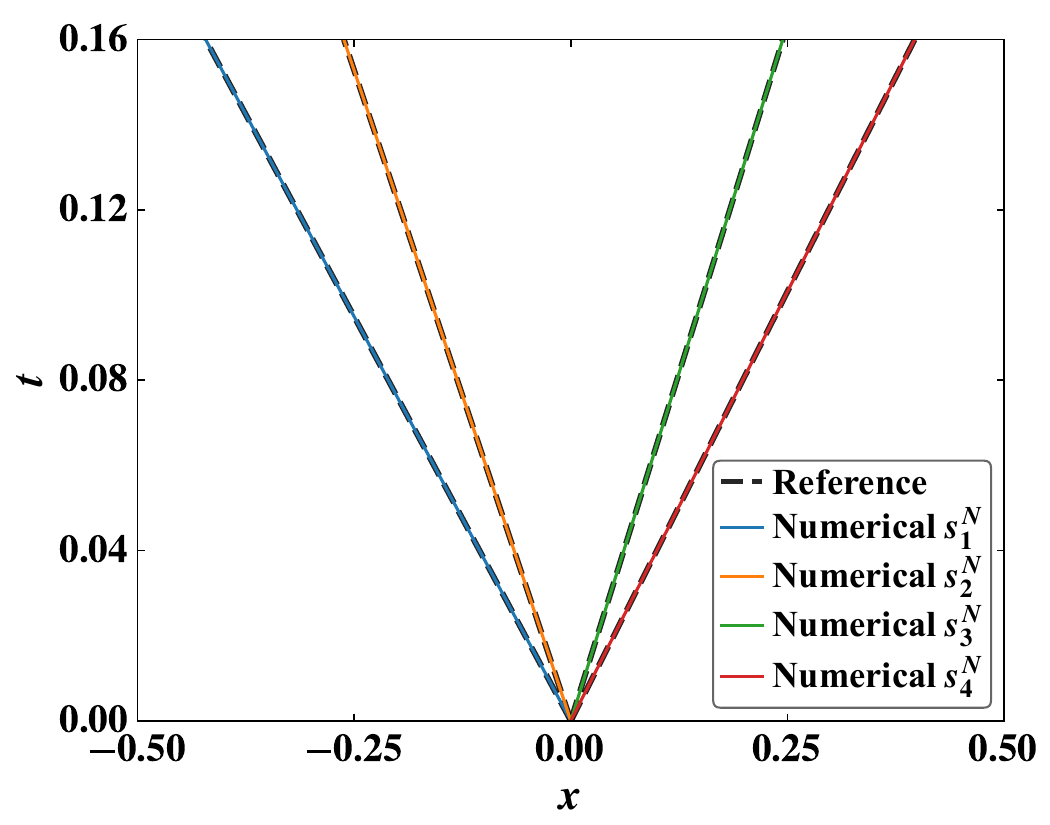}
		\end{minipage}\hfill%
		\begin{minipage}[t]{0.247\linewidth}\centering
			\strut Lax position errors\par
			\includegraphics[width=\linewidth]{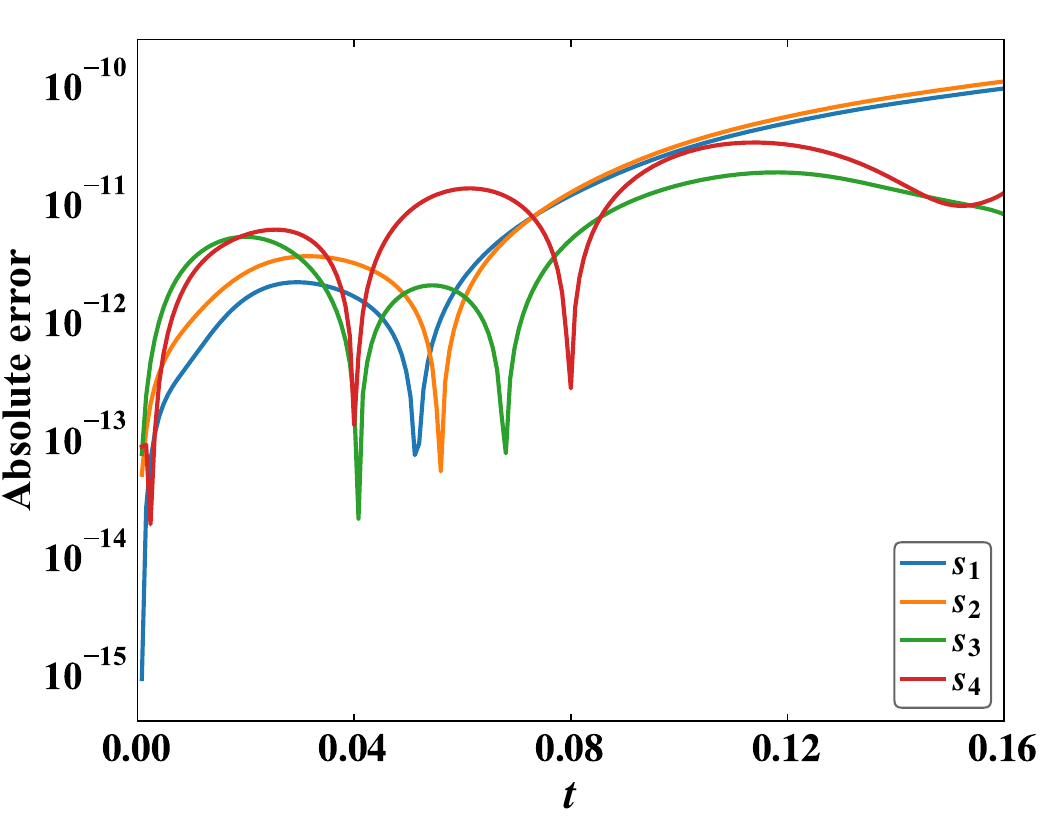}
		\end{minipage}
		\caption{Cases~\thesubsection{}a--b. Interface trajectories and absolute position errors.}
		\label{fig:euler_trajectories}
	\end{figure}
	
	\begin{table}[htb!]
		\centering
		\caption{Cases~\thesubsection{}a--b. Solution errors for the Sod and Lax problems.}
		\label{tab:euler_errors}
		\small
		\setlength{\tabcolsep}{6pt}
		\begin{tabular}{llrrrrrr}
			\toprule
			& & \multicolumn{2}{c}{Density $\rho$} & \multicolumn{2}{c}{Velocity $u$} & \multicolumn{2}{c}{Pressure $p$} \\
			\cmidrule(lr){3-4}\cmidrule(lr){5-6}\cmidrule(l){7-8}
			Case & $t$ & $E_1(t)$ & $E_2(t)$ & $E_1(t)$ & $E_2(t)$ & $E_1(t)$ & $E_2(t)$ \\
			\midrule
			\thesubsection{}a (Sod) & $0.05$ & $3.13\times10^{-10}$ & $2.72\times10^{-6}$ & $1.12\times10^{-9}$ & $1.16\times10^{-5}$ & $4.74\times10^{-10}$ & $2.55\times10^{-6}$ \\
			& $0.1$ & $6.73\times10^{-10}$ & $3.66\times10^{-6}$ & $1.95\times10^{-9}$ & $1.32\times10^{-5}$ & $1.03\times10^{-9}$ & $2.89\times10^{-6}$ \\
			& $0.2$ & $1.53\times10^{-9}$ & $4.71\times10^{-6}$ & $3.30\times10^{-9}$ & $9.10\times10^{-6}$ & $1.84\times10^{-9}$ & $1.99\times10^{-6}$ \\
			\midrule
			\thesubsection{}b (Lax) & $0.04$ & $5.99\times10^{-11}$ & $5.17\times10^{-7}$ & $2.45\times10^{-10}$ & $5.46\times10^{-7}$ & $2.92\times10^{-10}$ & $6.77\times10^{-7}$ \\
			& $0.08$ & $1.57\times10^{-10}$ & $2.14\times10^{-6}$ & $4.18\times10^{-10}$ & $7.82\times10^{-7}$ & $4.95\times10^{-10}$ & $9.70\times10^{-7}$ \\
			& $0.16$ & $3.17\times10^{-10}$ & $3.87\times10^{-6}$ & $6.47\times10^{-10}$ & $5.29\times10^{-6}$ & $8.01\times10^{-10}$ & $6.55\times10^{-6}$ \\
			\bottomrule
		\end{tabular}
	\end{table}

	\begin{table}[htb!]
		\centering
		\caption{Cases~\thesubsection{}a--b. Global balance errors for the Sod and Lax problems.}
		\label{tab:euler_balances}
		\small
		\setlength{\tabcolsep}{5pt}
		\begin{tabular}{llrrrrrr}
			\toprule
			& & \multicolumn{3}{c}{Discrete error $E_{2,\mathrm{rel},\mathrm{d}}^B$}
			& \multicolumn{3}{c}{Continuous error $E_{2,\mathrm{rel},\mathrm{c}}^B$} \\
			\cmidrule(lr){3-5}\cmidrule(l){6-8}
			Case & $T$ & Mass $M$ & Momentum $P$ & Total energy $\mathcal E$ & Mass $M$ & Momentum $P$ & Total energy $\mathcal E$ \\
			\midrule
			\thesubsection{}a (Sod) & $0.2$  & $1.54\times10^{-16}$ & $1.39\times10^{-16}$ & $1.63\times10^{-16}$ & $5.82\times10^{-16}$ & $1.69\times10^{-15}$ & $3.42\times10^{-16}$ \\
			\thesubsection{}b (Lax) & $0.16$ & $1.21\times10^{-16}$ & $1.79\times10^{-16}$ & $1.38\times10^{-16}$ & $4.73\times10^{-16}$ & $2.27\times10^{-16}$ & $1.99\times10^{-16}$ \\
			\bottomrule
		\end{tabular}
	\end{table}
	\FloatBarrier
	\endgroup

	All three discrete balances hold to roundoff in both problems (Table~\ref{tab:euler_balances}).
	The tracked shock, contact discontinuity, and rarefaction edges lie at subdomain boundaries.
	The conserved densities are smooth within each subdomain, so the $20$-point Gauss--Legendre rule already integrates them accurately.
	With the interfaces and $\mathbf C(t)$ fixed, independent $1024$-point quadrature on each subdomain gives $E_{2,\mathrm{rel},\mathrm{c}}^B<2\times10^{-15}$.
	
	\subsubsection*{Case~\thesubsection{}c. Shu--Osher problem}
	
	As a further test, we consider the Shu--Osher problem~\cite{SHU198932}, in which a shock propagates through a sinusoidal entropy wave.
	On $(x,t)\in(-5,5)\times(0,1.8]$, the initial data are
	\begin{equation}
		(\rho,u,p)(x,0)=
		\begin{cases}
			(3.857143,\;2.629369,\;10.33333), & x<-4,\\
			(1+0.2\sin(5x),\;0,\;1), & x\ge-4.
		\end{cases}
		\label{eq:shu_osher_ic}
	\end{equation}
	We prescribe the left state at the supersonic inlet $x=-5$.
	At $x=5$, AMI-RFM uses the initial boundary trace $(1+0.2\sin(25),0,1)$ from~\eqref{eq:shu_osher_ic} as the exterior state in~\eqref{eq:euler_bc_right}.
	
	We initialize four interfaces at $x=-4$ to track the two edges of the $1$-rarefaction, the contact discontinuity, and the main $3$-shock.
	
\begin{figure}[htb!]
		\centering
		\makebox[\linewidth][c]{%
			\begin{minipage}[t]{0.327\linewidth}\centering
				\strut Density\par
				\includegraphics[width=\linewidth]{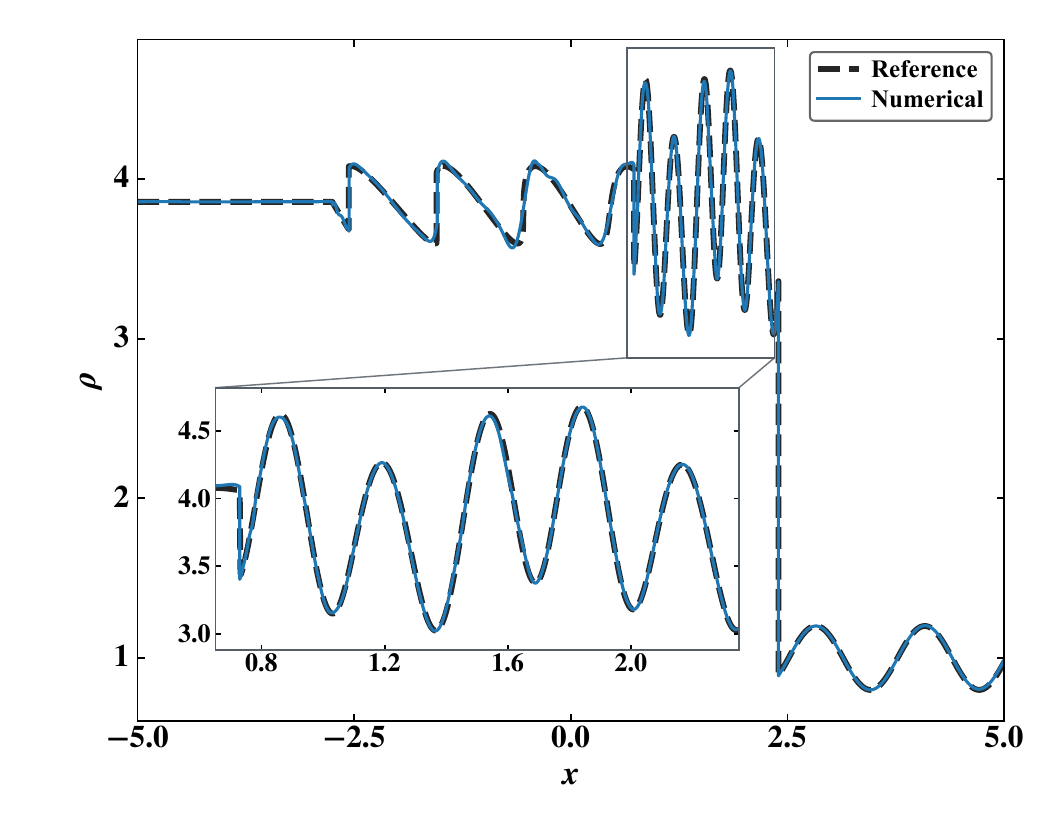}
			\end{minipage}\hfill%
			\begin{minipage}[t]{0.327\linewidth}\centering
				\strut Velocity\par
				\includegraphics[width=\linewidth]{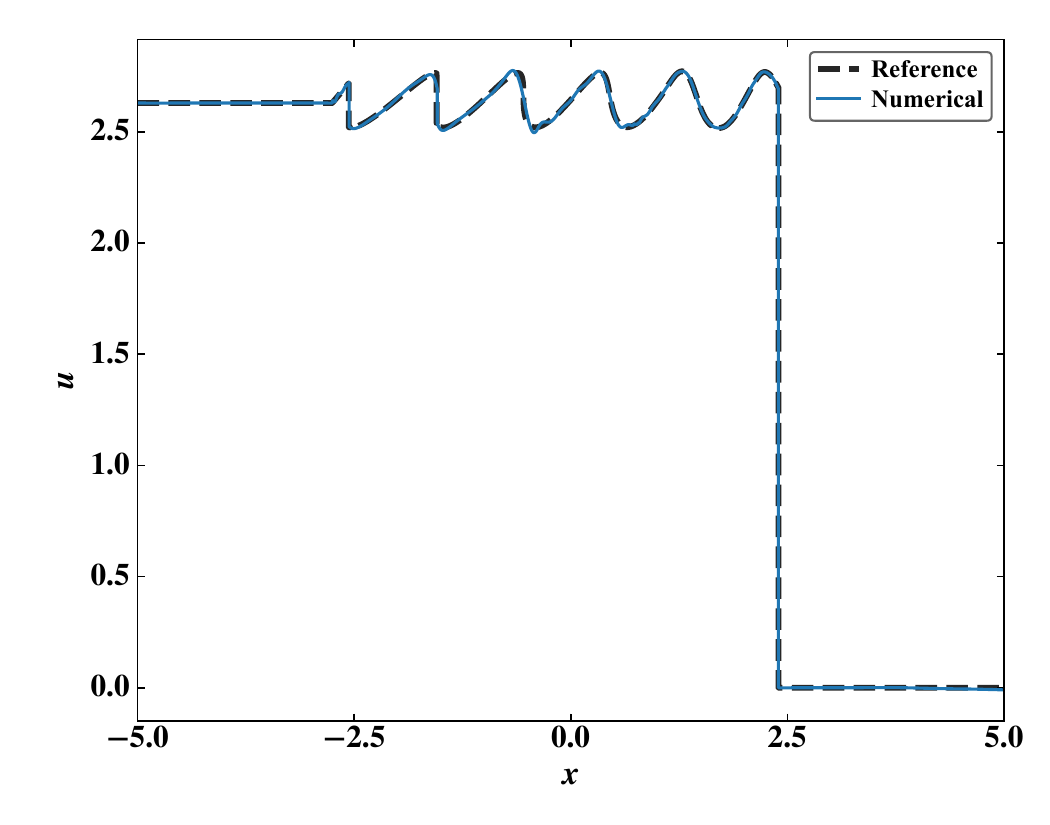}
			\end{minipage}\hfill%
			\begin{minipage}[t]{0.327\linewidth}\centering
				\strut Pressure\par
				\includegraphics[width=\linewidth]{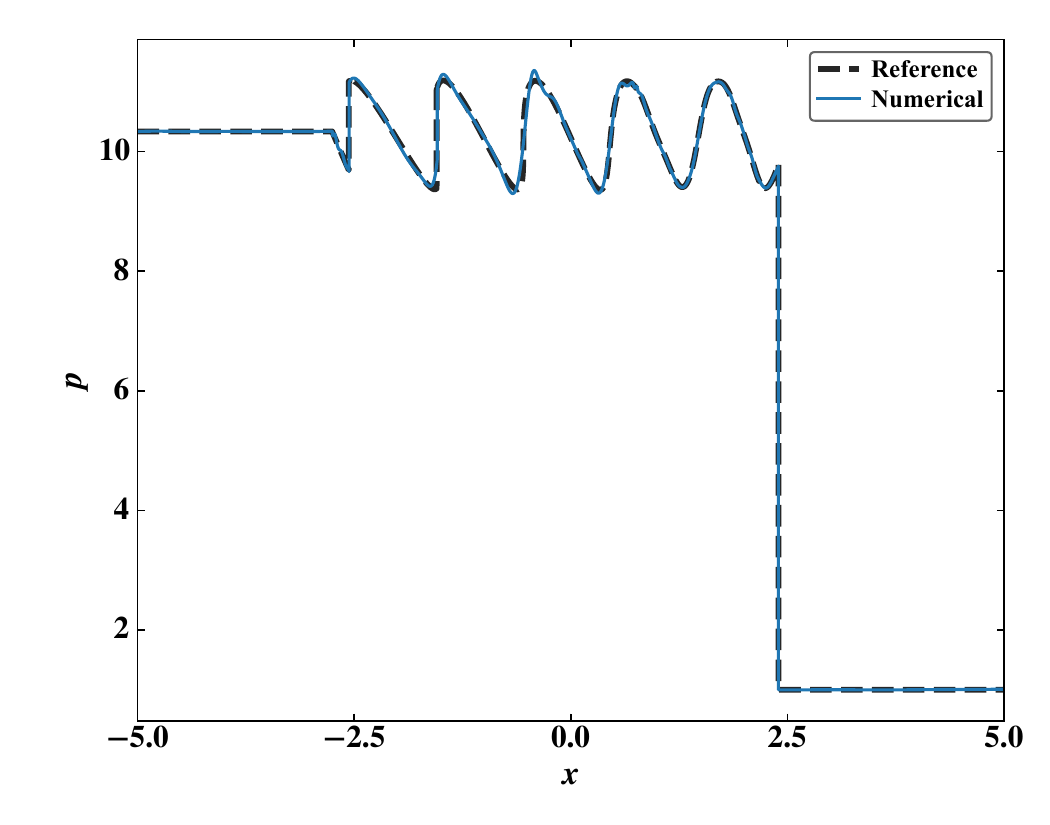}
			\end{minipage}%
		}
		\caption{Case~\thesubsection{}c. Shu--Osher profiles at $T=1.8$ compared with the WENO-Z reference.}
		\label{fig:SHU_density}
	\end{figure}

	Figure~\ref{fig:SHU_density} compares the AMI-RFM and WENO-Z profiles at $T=1.8$.
	The density inset shows that AMI-RFM resolves all five peaks between the contact and the main shock.
	Near $x=-0.55$, the velocity drop and pressure rise are more gradual in the AMI-RFM solution.
	
	\FloatBarrier
	\subsection{Two-dimensional Burgers Extensions}
	\label{sec:2D extension}
	
	In the four-quadrant Riemann problem, we examine how accurately AMI-RFM captures the bending of two shocks as they cross rarefaction fans and the motion of the corner where they meet.
	For smooth initial data, we test whether an open generalized interface can follow a curved shock while extending beyond both shock tips into smooth regions.
	
	We apply AMI-RFM to the two-dimensional Burgers' equation
	\begin{equation}
		\partial_t Q+\partial_x\!\left(\frac{Q^2}{2}\right)
		+\partial_y\!\left(\frac{Q^2}{2}\right)=0,
		\qquad (x,y,t)\in\Omega\times(0,T].
		\label{eq:burgers_2d_riemann}
	\end{equation}
	
	Let $\bm{n}=(n_x,n_y)$ be a unit spatial normal to a generalized interface and let $q^\pm$ denote the one-sided traces of $Q^N$.
	For the flux $\bm{F}(q)=\tfrac{1}{2}q^2(1,1)$, the two-dimensional form of the consistent velocity law~\eqref{eq:unified_interface_speed} gives the normal speed
	\[
	V_n=\int_0^1 \bm{F}'\bigl((1-\xi)q^-+\xi q^+\bigr)\cdot\bm{n}\,\mathrm{d}\xi
	=\mathcal{V}(q^-,q^+)(n_x+n_y)
	=\frac{q^-+q^+}{2}(n_x+n_y).
	\]
	For distinct traces, $V_n$ is the Rankine--Hugoniot speed. For coincident traces, it is the normal component of the characteristic velocity.

	\subsubsection*{Case~\thesubsection{}a. Four-quadrant Riemann problem}
	
	On $\Omega=(-0.5,0.5)^2$, we solve~\eqref{eq:burgers_2d_riemann} up to $T=0.1$ with piecewise-constant initial data
	\begin{equation*}
		Q(x,y,0)=
		\begin{cases}
			1, & x>0,\quad y>0,\\
			3, & x<0,\quad y>0,\\
			2, & x<0,\quad y<0,\\
			4, & x>0,\quad y<0.
		\end{cases}
	\end{equation*}
	Values along the initial coordinate axes do not affect the entropy solution.
	Since $1\leq Q\leq4$, the characteristic velocity $(Q,Q)$ points into $\Omega$ along the left and bottom edges. For $0<t\leq0.1$, we prescribe only the inflow traces
	\begin{equation*}
		Q(-0.5,y,t)=\min\{3,\max\{2,y/t\}\},\qquad
		Q(x,-0.5,t)=\min\{4,\max\{2,x/t\}\}.
	\end{equation*}
	The top and right edges carry no boundary residuals. The positions where the shocks meet these edges are unknowns.
	
\begin{figure}[htb!]
		\centering
		\makebox[\linewidth][c]{%
			\begin{minipage}[t]{0.327\linewidth}\centering
				\strut $t=0$\par
				\includegraphics[width=\linewidth]{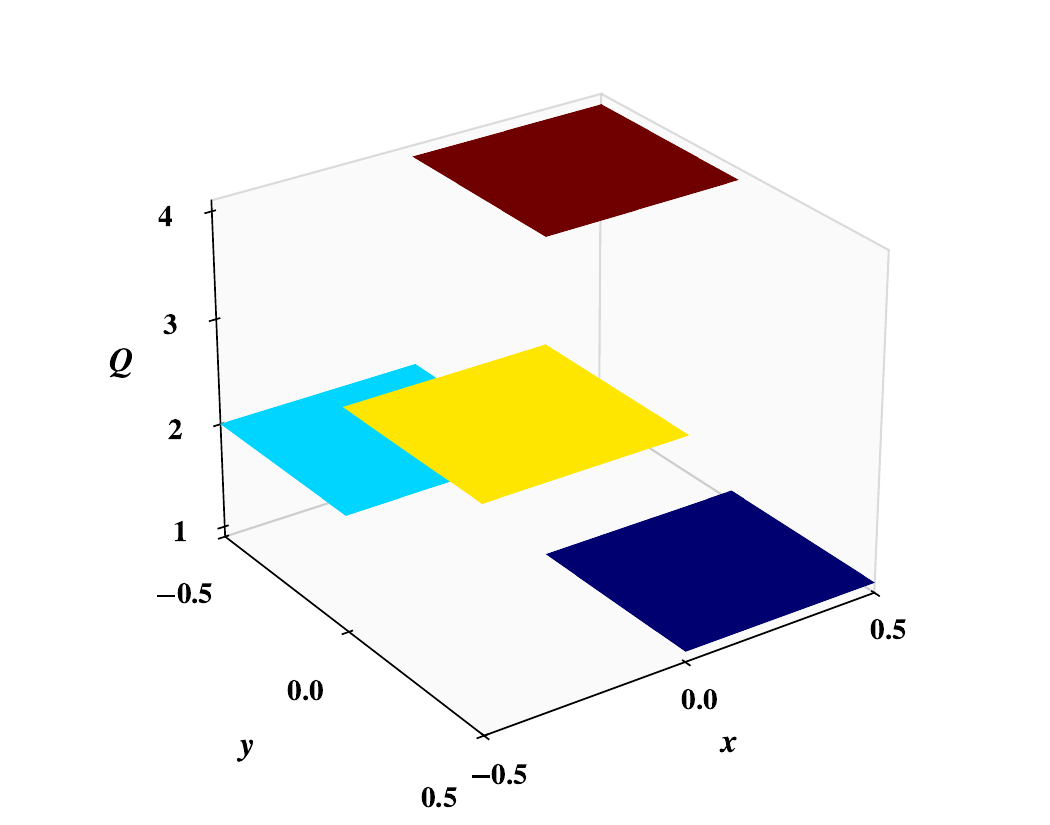}
			\end{minipage}\hfill%
			\begin{minipage}[t]{0.327\linewidth}\centering
				\strut $t=0.05$\par
				\includegraphics[width=\linewidth]{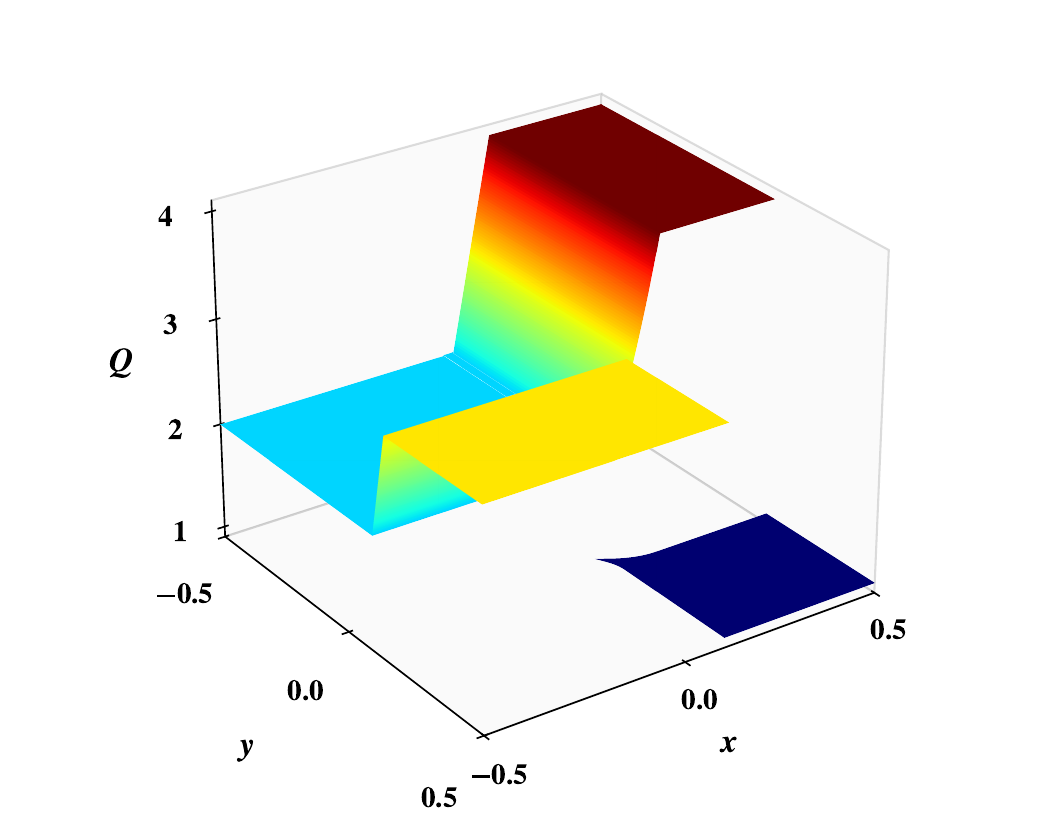}
			\end{minipage}\hfill%
			\begin{minipage}[t]{0.327\linewidth}\centering
				\strut $t=0.1$\par
				\includegraphics[width=\linewidth]{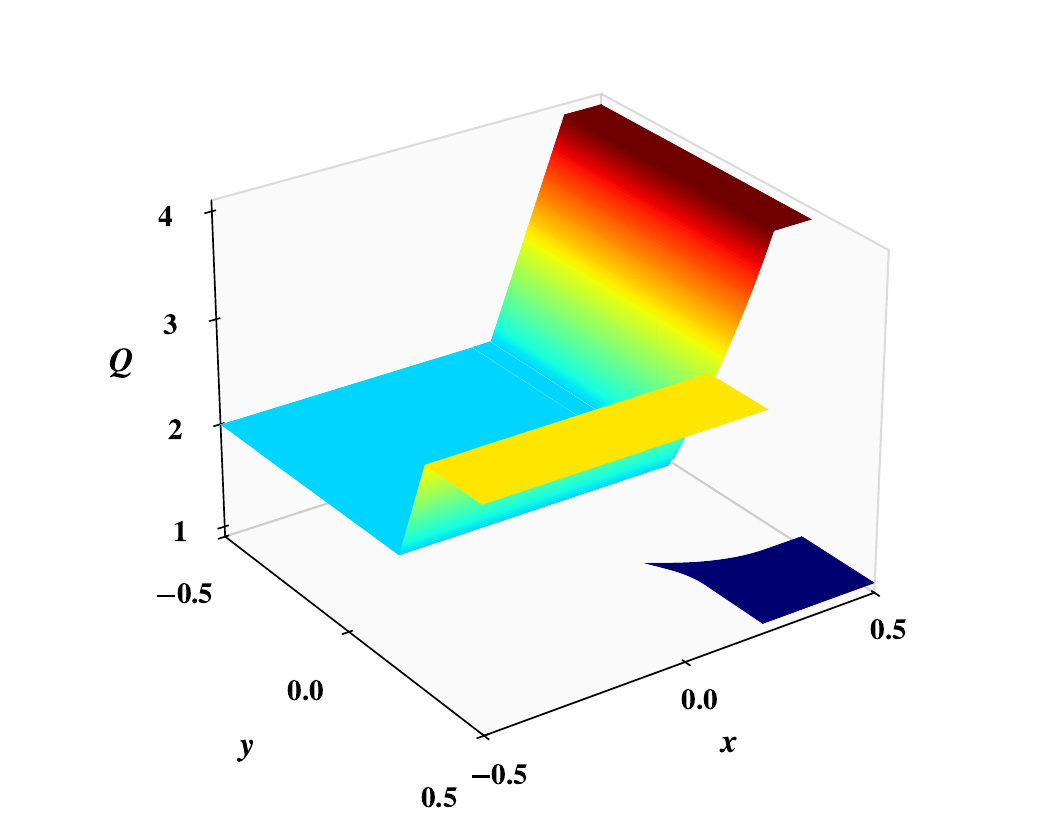}
			\end{minipage}%
		}
		\caption{Case~\thesubsection{}a. Four-quadrant Burgers solution $Q^N$ with inflow data on the left and bottom edges.}
		\label{fig:burgers_2d_riemann_results}
	\end{figure}

\begin{figure}[htb!]
		\centering
		\makebox[\linewidth][c]{%
			\begin{minipage}[t]{0.327\linewidth}\centering
				\strut Interfaces\par
				\includegraphics[width=\linewidth]{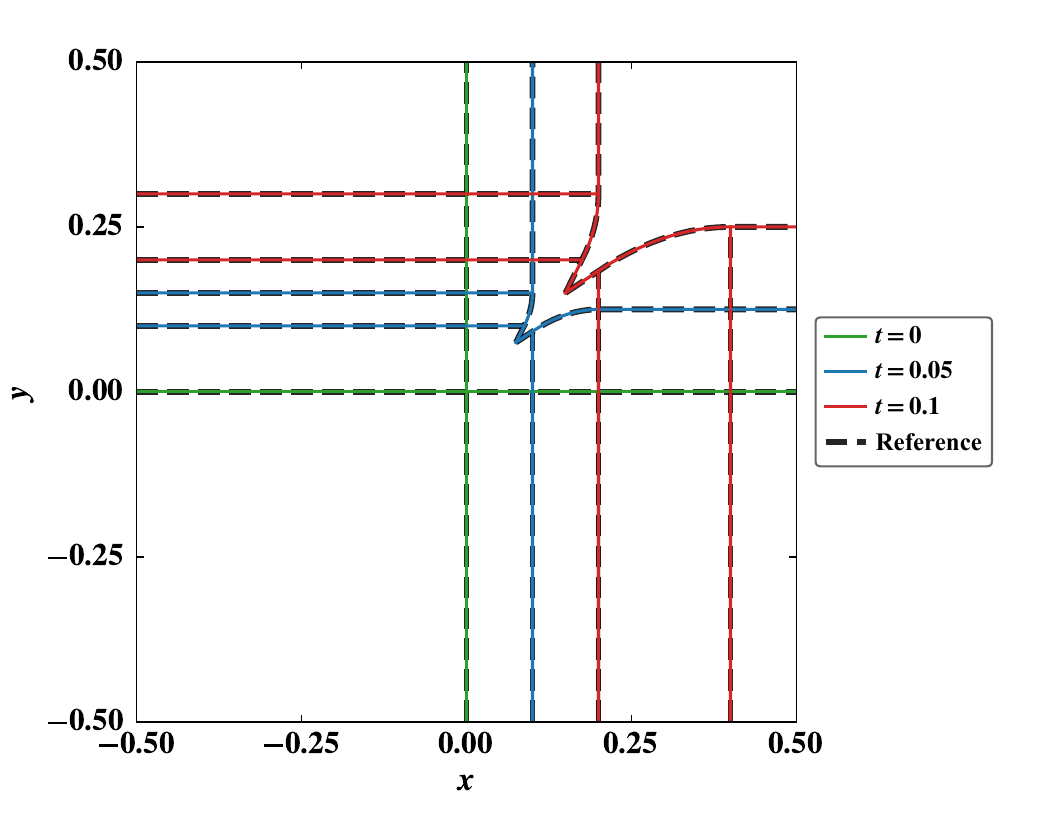}
			\end{minipage}\hfill%
			\begin{minipage}[t]{0.327\linewidth}\centering
				\strut Pointwise error ($t=0.05$)\par
				\includegraphics[width=\linewidth]{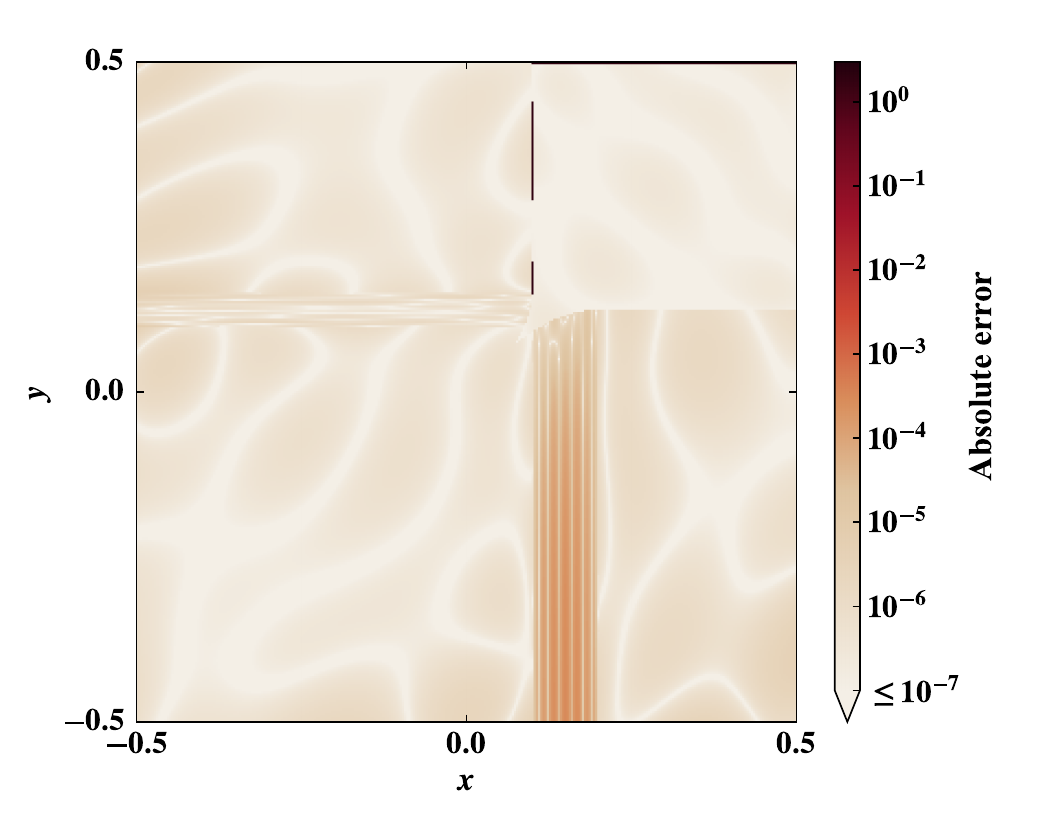}
			\end{minipage}\hfill%
			\begin{minipage}[t]{0.327\linewidth}\centering
				\strut Pointwise error ($t=0.1$)\par
				\includegraphics[width=\linewidth]{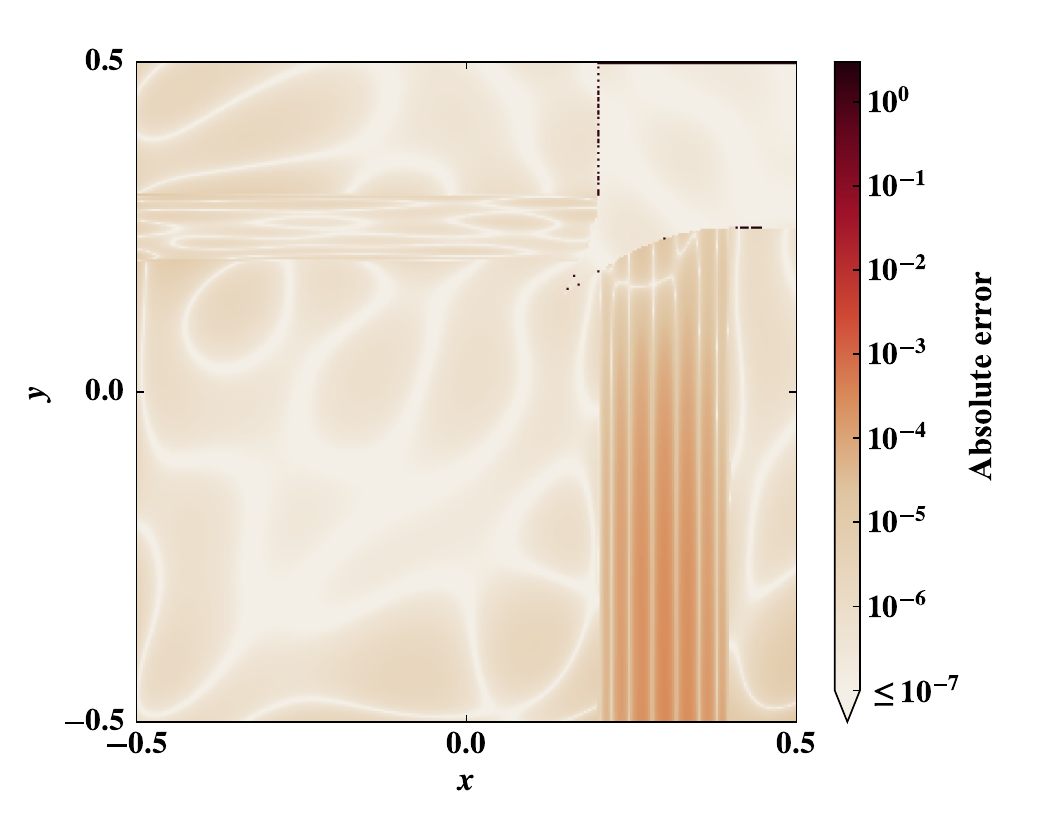}
			\end{minipage}%
		}
		\caption{Case~\thesubsection{}a. Exact jumps, shocks, and fan edges are dashed. Absolute errors against the Hopf--Lax solution use a $301\times301$ grid and a logarithmic color scale with a display floor of $10^{-7}$.}
		\label{fig:burgers_2d_riemann_errors}
	\end{figure}

	The jumps along the positive coordinate axes generate two shocks that meet at a moving corner.
	The jumps along the negative axes generate two centered rarefaction fans.
	Figure~\ref{fig:burgers_2d_riemann_results} shows how the two fans spread between the four plateaus. Each shock bends where it crosses a fan (Figure~\ref{fig:burgers_2d_riemann_errors}).

	The uniform plotting grid cannot resolve the widths of the narrow strips between numerical and exact shocks. We therefore integrate the error against the Hopf--Lax solution by $128$-point composite Gauss--Legendre quadrature, partitioning the domain along both sets of fronts.
	At $t=0.1$, we obtain $E_1=1.04\times10^{-5}$, $E_2=2.46\times10^{-4}$ and $E_{2,\mathrm{rel}}=9.80\times10^{-5}$. The strips have a combined area of $1.52\times10^{-8}$ and account for $97.8\%$ of the squared $L^2$ error and $0.277\%$ of the $L^1$ error.
	
	\FloatBarrier
	\subsubsection*{Case~\thesubsection{}b. Periodic smooth initial data with open generalized interfaces}
	
	On the doubly periodic square $\Omega=[0,2)^2$, we solve~\eqref{eq:burgers_2d_riemann} up to $T=1.5$ with smooth initial data~\cite{arbogast2020iweno}
	\begin{equation*}
		Q(x,y,0)=\sin^2(\pi x)\sin^2(\pi y),
		\qquad
		Q(x+2,y,t)=Q(x,y+2,t)=Q(x,y,t).
	\end{equation*}
	The four wave packets steepen along $(1,1)$ and form curved \emph{open} shock fronts.
	We impose the normal velocity law along the full length of each generalized interface without prescribing when shocks form or where their tips lie.

\begin{figure}[htb!]
		\centering
		\makebox[\linewidth][c]{%
			\begin{minipage}[t]{0.327\linewidth}\centering
				\strut $t=0$\par
				\includegraphics[width=\linewidth]{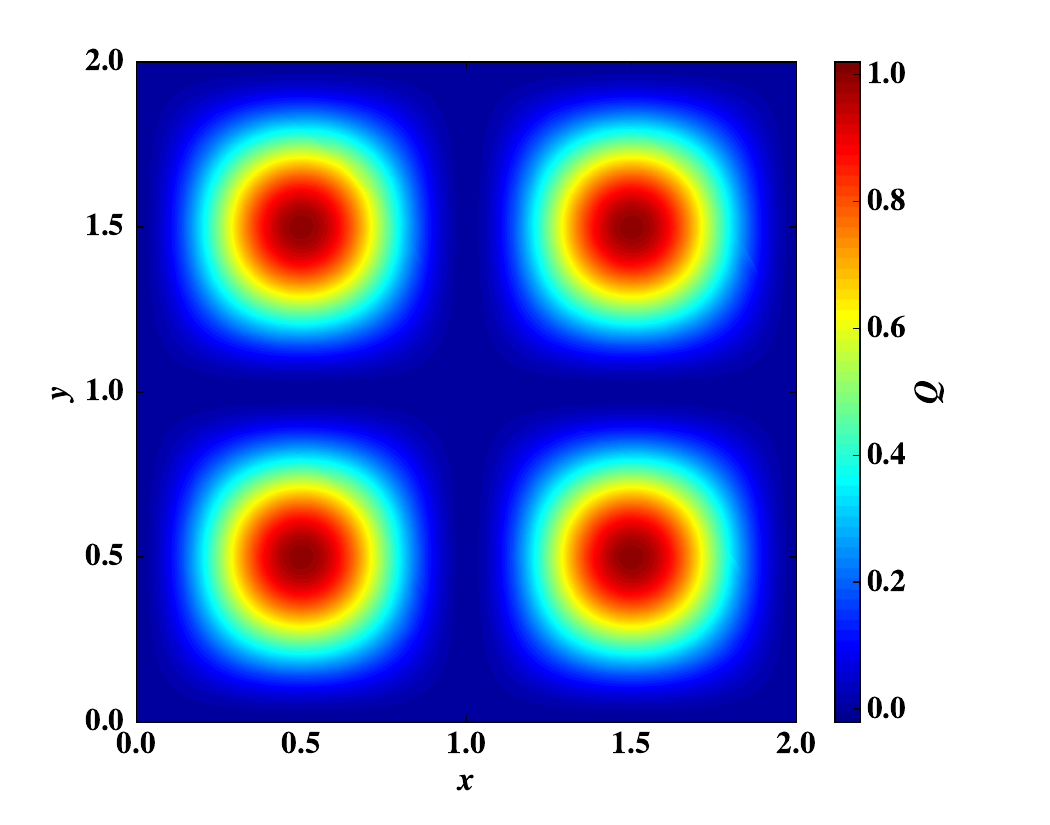}
			\end{minipage}\hfill%
			\begin{minipage}[t]{0.327\linewidth}\centering
				\strut $t=0.75$\par
				\includegraphics[width=\linewidth]{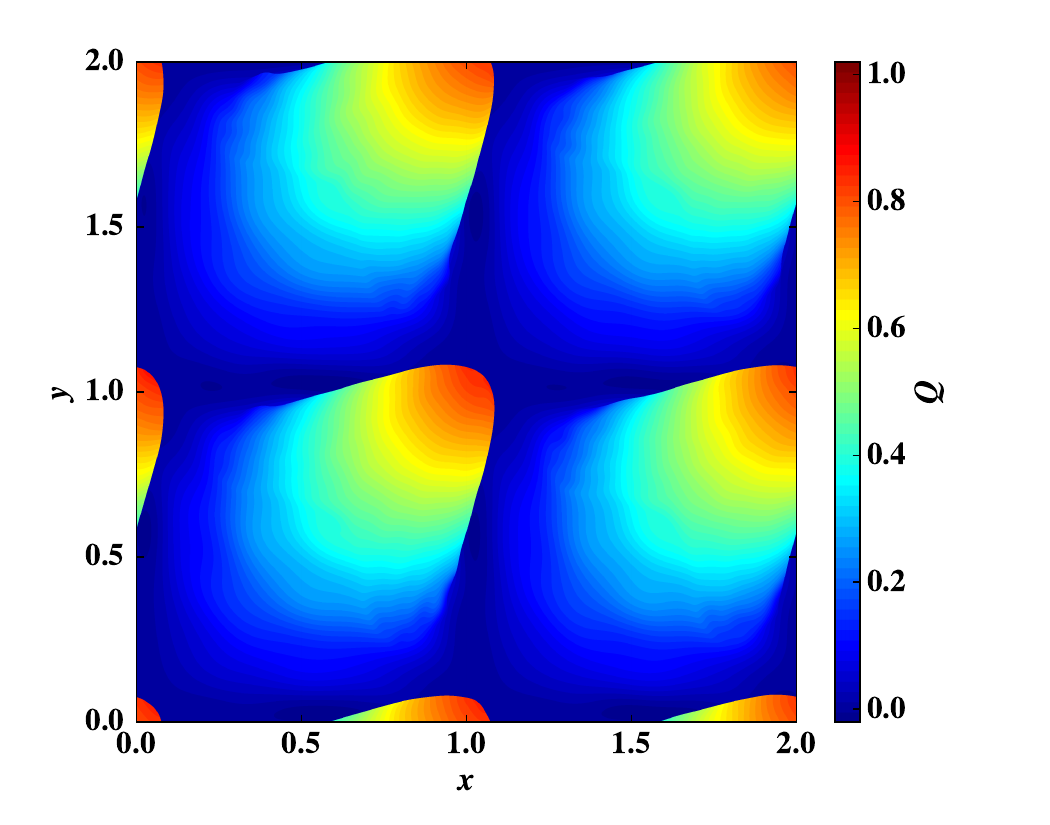}
			\end{minipage}\hfill%
			\begin{minipage}[t]{0.327\linewidth}\centering
				\strut $t=1.5$\par
				\includegraphics[width=\linewidth]{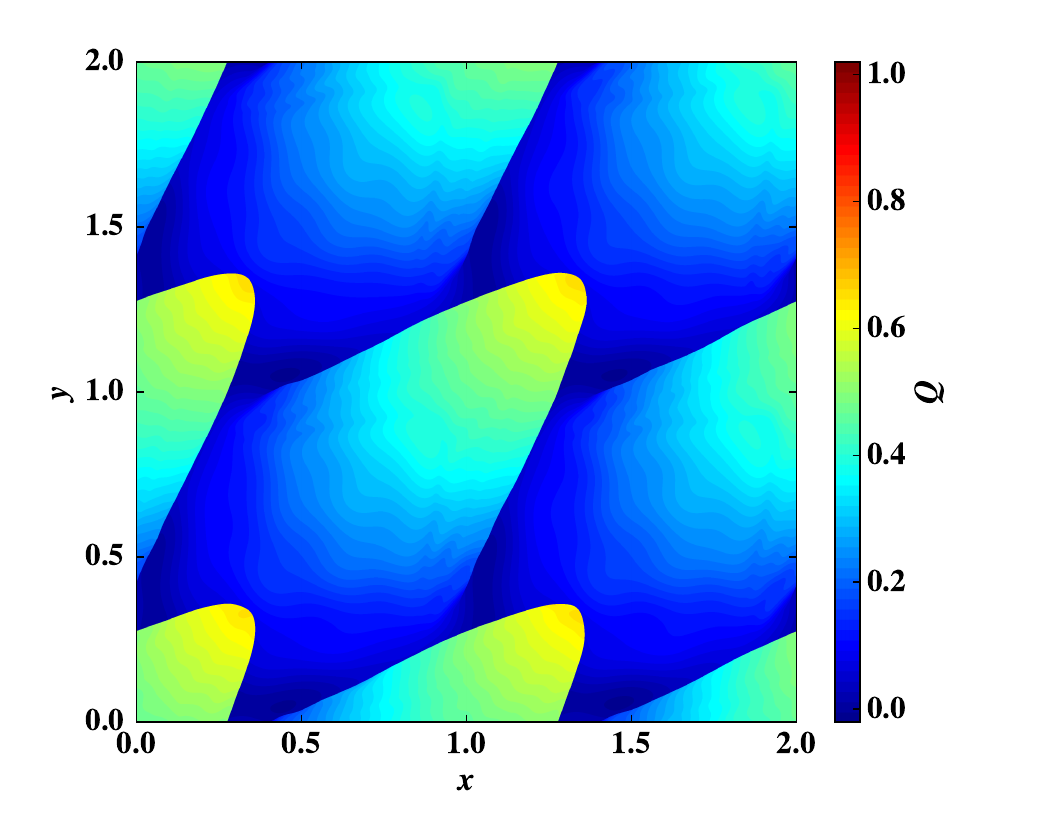}
			\end{minipage}%
		}
		\caption{Case~\thesubsection{}b. Numerical solutions of the periodic two-dimensional Burgers' equation.}
		\label{fig:burgers_2d_periodic_fields}
		
		\medskip
		\captionsetup{type=figure}
		\makebox[\linewidth][c]{%
			\begin{minipage}[t]{0.327\linewidth}\centering
				\strut Interfaces\par
				\includegraphics[width=\linewidth]{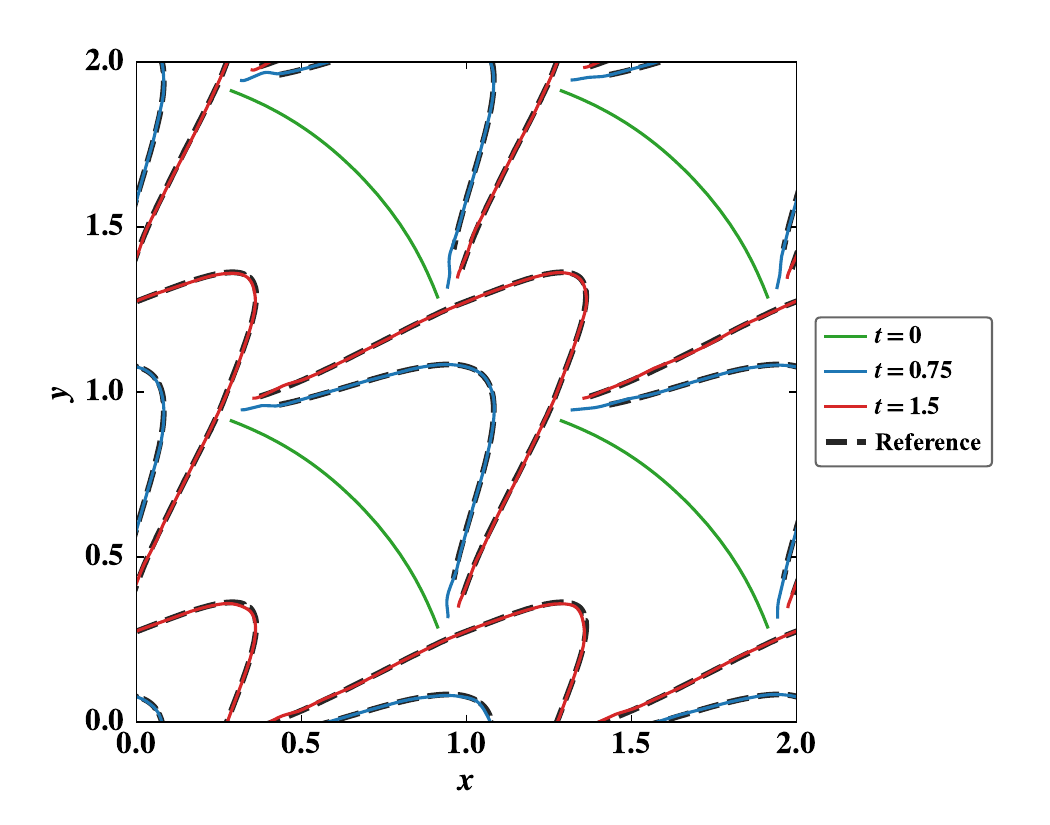}
			\end{minipage}\hfill%
			\begin{minipage}[t]{0.327\linewidth}\centering
				\strut Pointwise error ($t=0.75$)\par
				\includegraphics[width=\linewidth]{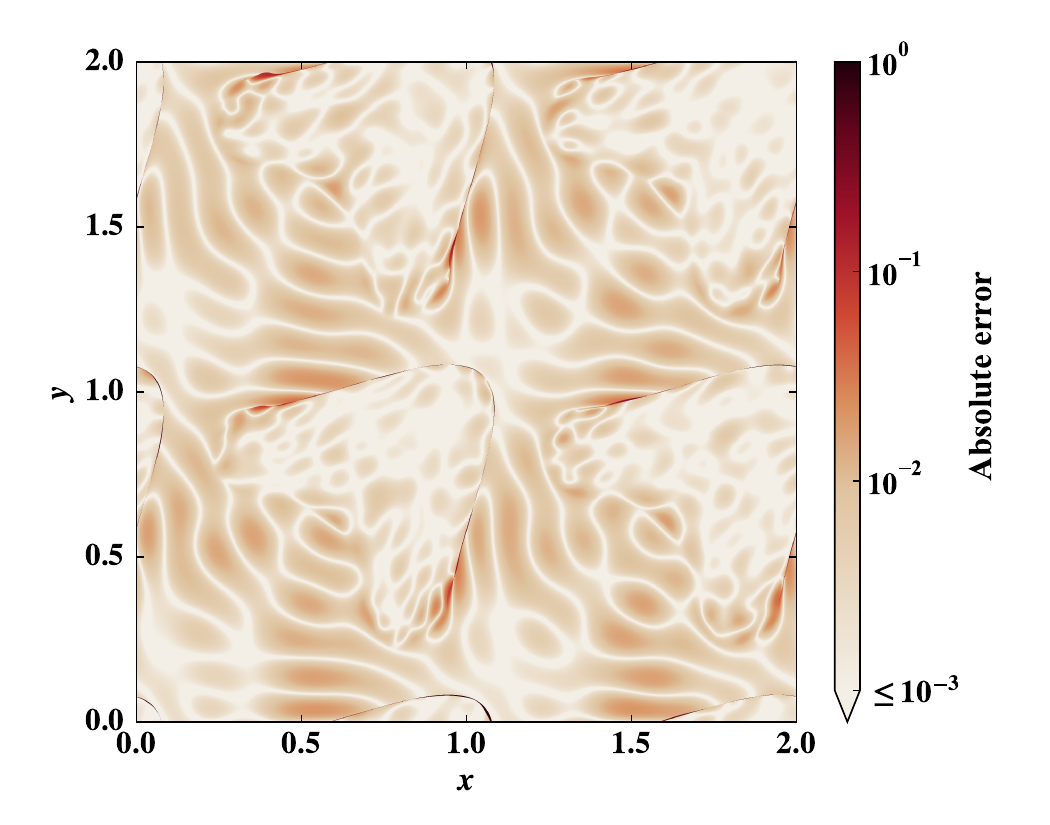}
			\end{minipage}\hfill%
			\begin{minipage}[t]{0.327\linewidth}\centering
				\strut Pointwise error ($t=1.5$)\par
				\includegraphics[width=\linewidth]{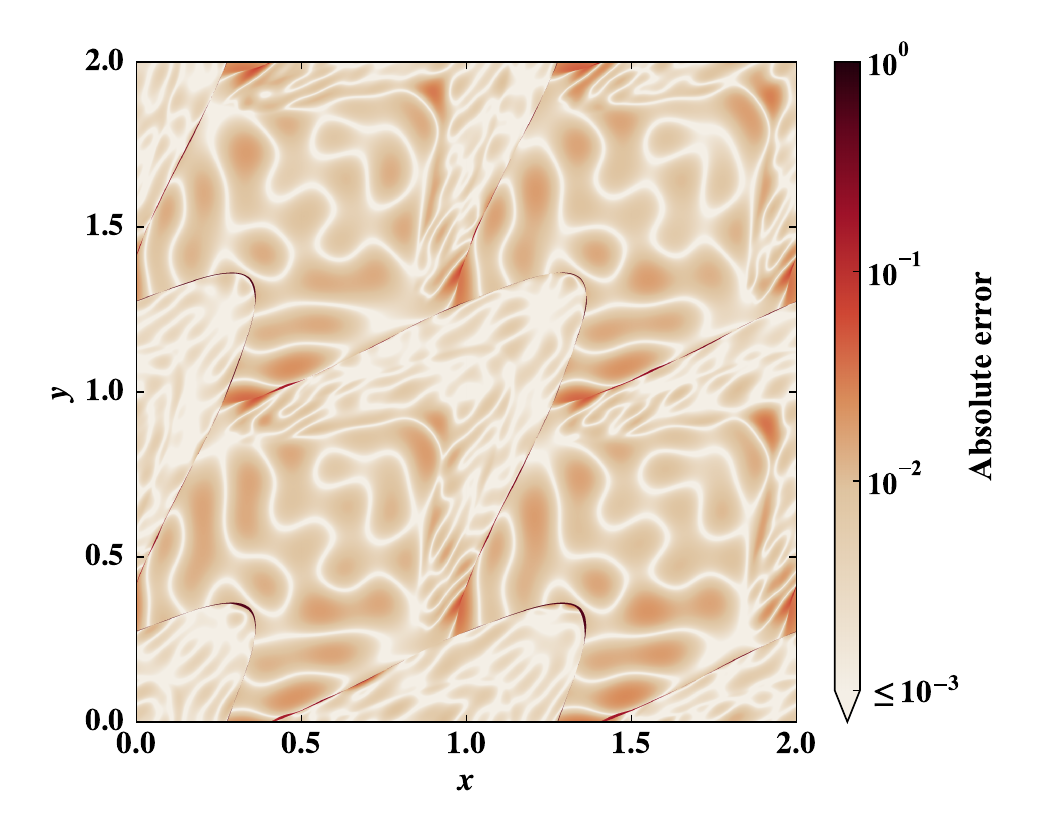}
			\end{minipage}%
		}
		\caption{Case~\thesubsection{}b. Dashed curves show Hopf--Lax shocks at $t=0.75$ and $1.5$. Absolute errors use a logarithmic color scale with a display floor of $10^{-3}$.}
		\label{fig:burgers_2d_periodic_errors}
	\end{figure}

	The crescent-shaped shocks visible at $t=0.75$ extend across the periodic boundaries by $t=1.5$ (Figure~\ref{fig:burgers_2d_periodic_fields}).
	At both times, the central part of each generalized interface (Section~\ref{sec:augmented_interface}) closely follows the corresponding Hopf--Lax shock, while its ends extend beyond the shock tips into smooth regions (Figure~\ref{fig:burgers_2d_periodic_errors}, left).
	Pointwise errors relative to the independent Hopf--Lax entropy solution peak near the fronts, where the shock positions differ slightly (Figure~\ref{fig:burgers_2d_periodic_errors}, middle and right).
	
	\FloatBarrier

	\section{Conclusion}
	\label{sec:conclusion}
	
	We have developed AMI-RFM by exploiting the piecewise-smooth structure of solutions to hyperbolic conservation laws.
	The central idea is that a generalized moving interface can extend beyond the discontinuity it carries, both in space and in time.
	The solution has a jump precisely on the part of the interface where its two one-sided traces differ.
	This interpretation guides the construction of our trial space, in which we treat the unknown interface geometry as part of the solution and incorporate the global conservation constraints determined by the problem data directly into the representation.
	We approximate the smooth solution branches and interface trajectories jointly using random features.
	For scalar conservation laws, a consistent velocity law continuously connects characteristic propagation with Rankine--Hugoniot shock motion, allowing the solution to lose smoothness within an existing partition without prescribing the breaking time.
	When a collision eliminates a subdomain, we further augment the unknowns with the collision time to determine when the partition must change.
	In two dimensions, the same geometric interpretation allows open interfaces to extend beyond the shock tips into the surrounding smooth regions.
	The conservation-preserving representation enforces discrete global mass conservation while preserving interface jumps and extends naturally to the global balances of mass, momentum, and total energy for the one-dimensional Euler equations when the boundary fluxes are known.
	
	The numerical experiments illustrate how generalized moving interfaces accommodate solutions of varying regularity.
	For the Buckley--Leverett equation with smooth initial data, two interfaces initialized in compression regions develop into a rising and a falling shock and subsequently merge.
	In the nonlocal LWR problem, the interfaces closely follow the reference characteristics, providing an evolving partition for the local approximation of steep density profiles even in the absence of shocks.
	The two-dimensional Burgers Riemann problem illustrates the sensitivity of the global $L^2$ error to shock location.
	The narrow regions between the computed and exact shock fronts dominate the squared $L^2$ error while contributing little to the $L^1$ error.
	This observation highlights the importance of accurately resolving the interface geometry in high-accuracy approximations of discontinuous solutions.
	The explicit piecewise-smooth representation also allows us to examine the integral conservation properties of the computed solution independently of the quadrature used to enforce the discrete global balances.
	Independent high-order quadrature demonstrates that the proposed representation preserves global mass with high accuracy even in the presence of oscillatory solution branches and repeated topology changes.
	For the Sod and Lax problems, the computed totals of mass, momentum, and energy agree with the global balances determined by the initial data and boundary fluxes to near machine precision.
	
	The main limitation of the present AMI-RFM framework is its reliance on prior knowledge of the initial wave structure.
	An important direction for future work is to develop adaptive strategies for constructing and updating generalized moving interfaces based on the initial data and the evolving solution, while distinguishing physical discontinuities from numerical trace discrepancies in smooth regions.
	Further extensions include the development of conservation-preserving representations for problems with solution-dependent boundary fluxes and the generalization of the moving-interface formulation to multidimensional hyperbolic systems with complex wave interactions.
	Finally, rigorous theoretical analysis of the coupled approximation of solution branches and interface geometry is needed to establish the stability and convergence of AMI-RFM to entropy solutions.
	
	\section*{Declarations of competing interests}
	The authors declare no competing interests.
	
	\section*{Code Availability}
	The code used for the numerical experiments will be made publicly available.
	
	\section*{Acknowledgments}
	This work was funded by the National Natural Science Foundation of China (grant No.~12571431).
	
	\appendix
	\section{Effect of the choice of \texorpdfstring{$s_0$}{s0} on AMI-RFM}
	\label{app:initial_interface}
	
	We solve the periodic Burgers equation on $[0,2]$ with $Q_0(x)=\sin(\pi x)+1/2$
	up to $T=1$, using one moving interface to separate the two solution branches.
	Since $Q_0'(x)<0$ on $(0.5,1.5)$, we allow $s_0\in[0.5,1.5]$.
	For each initial guess shown, $s_0^{(0)}=0.6,0.7,\ldots,1.2$, we either fix
	$s_0=s_0^{(0)}$ throughout the solve or update $s_0$ within these bounds.
	All fourteen runs use the same random features and collocation points.
	
\begin{figure}[!htb]
		\centering
		\includegraphics[width=\linewidth]{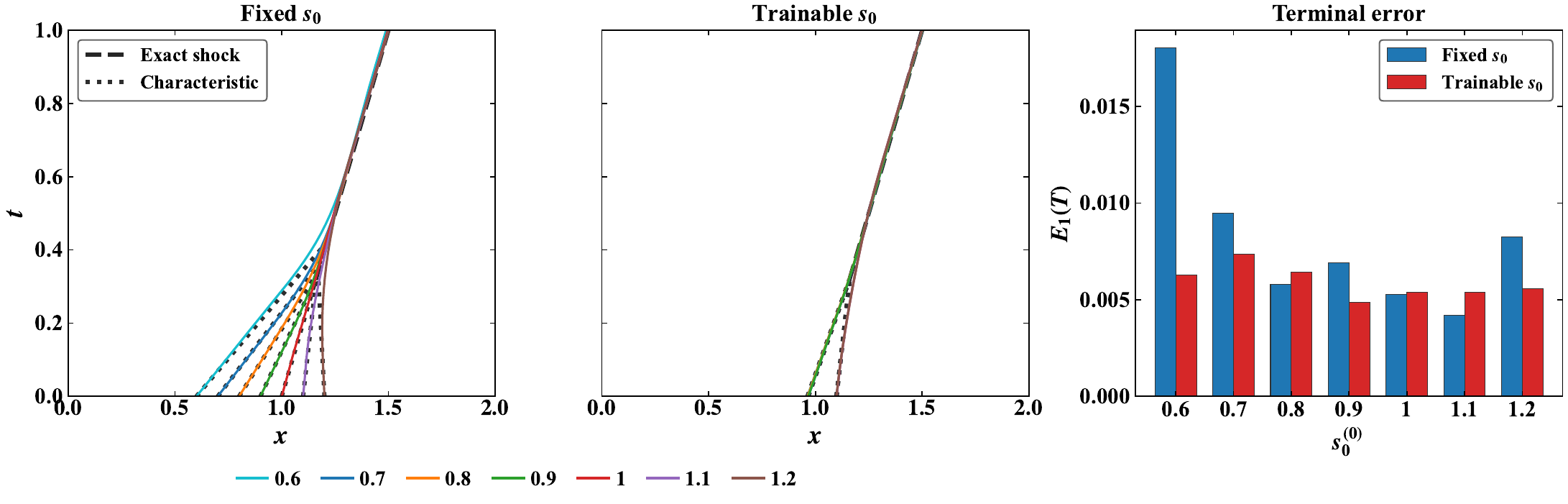}
		\caption{Effect of fitting $s_0$ on trajectories and terminal error. Trajectory colors identify $s_0^{(0)}$.}
		\label{fig:initial_interface_paths}
	\end{figure}

	The exact shock forms at $t_b=1/\pi$ and follows $x=1+t/2$ thereafter.
	For fixed $s_0$, the computed generalized interface $x=s^N(t)$ is a smooth
	approximation to the piecewise linear path formed by the characteristic
	$x=s_0+tQ_0(s_0)$ up to contact and the shock trajectory thereafter
	(Figure~\ref{fig:initial_interface_paths}, left).
	The deviation near contact is most pronounced for $s_0=0.6$, the tested
	position closest to the left boundary of the compression interval.
	
	When $s_0$ is trainable, the seven trajectories cluster along two paths (middle).
	The four initial guesses from $0.6$ to $0.9$ yield $s_0\approx0.965$,
	close to $x=1$ where the initial compression is strongest.
	The three guesses from $1.0$ to $1.2$ yield $s_0\approx1.099$.
	The characteristics traced a posteriori from the fitted positions (dotted lines)
	nearly coincide with the computed interfaces in the smooth region.
	A small gap develops near shock contact for $s_0\approx1.099$.
	
	The right panel compares $E_1(T)$ for fixed and trainable $s_0$.
	We evaluate the error against the exact entropy solution by Gauss--Legendre
	quadrature, splitting the integration interval at the numerical and exact shock locations.
	The largest terminal error occurs for fixed $s_0=0.6$.
	Across the seven guesses, the range of $E_1(T)$ narrows from
	$[4.20\times10^{-3},1.80\times10^{-2}]$ with fixed $s_0$ to $[4.85\times10^{-3},7.37\times10^{-3}]$ with trainable
	$s_0$. Training $s_0$ reduces the error for four of the seven guesses.
	
	\FloatBarrier
	
	\bibliographystyle{siamplain}
	\bibliography{reference}
	
\end{document}